\documentclass[reqno]{amsart}
\usepackage{setspace}
\usepackage{graphicx}
\usepackage{amsmath}
\usepackage{amsfonts}
\usepackage{bm}
\usepackage{amssymb}
\begin{document}

\centerline{\huge \bf On the Lattice Kissing Number of}

\centerline{\huge \bf the Ten-Dimensional Ball}

\bigskip
\centerline{\Large Yiming Li$^a$ and Chuanming Zong$^{a,b,c}$}

\bigskip
\centerline{$^a$Center for Applied Mathematics, Tianjin University, Tianjin 300072, China}

\centerline{$^b$School of Cybersecurity, Tianjin University, Tianjin 300072, China}

\centerline{$^c$Institute of Post-Quantum Science and Technology, Tianjin University of Technology}
\centerline{ Tianjin 300384, China}

\medskip
\centerline{Correspondence: xiaozhuang@tju.edu.cn; cmzong@tju.edu.cn}

{\large
\vspace{0.8cm}
\centerline{\begin{minipage}{12.8cm}
{\bf Abstract.} In this paper, we prove that the lattice kissing number of a ten-dimensional unit ball $B^{10}$ is $336$, and it can be attained if and only if the corresponding lattice is equivalent to the laminated lattice $\sqrt2\Lambda_{10}$. In other words, for a lattice packing of $B^{10}$, $336$ is the maximum number of nonoverlapping lattice translates $B^{10}+{\bf u}$ that can touch $B^{10}$ at its boundary.
\end{minipage}}


\vspace{1cm}
\noindent
{\LARGE\bf 1. Introduction}

\bigskip
\noindent
In 1694, Gregory and Newton discussed the following problem: {\it Can a rigid material ball be brought into contact with thirteen other such balls of the same size}? Gregory believed \lq\lq yes", while Newton thought \lq\lq no". The solution of this problem has a complicated history! Several authors claimed proofs that {\it the largest number of nonoverlapping unit balls which can be brought into contact with a fixed one is twelve} (for instance, see Hoppe \cite{Ho01} and G\"{u}nter \cite{Gu01}). However, the first complete proof was given by Sch\"{u}tte and van der Waerden \cite{Sc01} only in 1953!

Let $B^n$ denote the $n$-dimensional unit ball centered at the origin ${\bf o}$ of $\mathbb{E}^n$. Let $\kappa(B^n)$ and $\kappa^*(B^n)$ denote the translative kissing number and the lattice kissing number of $B^n$, respectively. In other words, $\kappa(B^n)$ is the maximum number of nonoverlapping translates $B^n+{\bf x}$ that can touch $B^n$ at its boundary, and $\kappa^*(B^n)$ is defined similarly, with the restriction that the translates are members of a lattice packing of $B^n$. It is easy to see that
$$\kappa^*(B^n)\leq \kappa(B^n).$$

In 1907,  Minkowski \cite{Mi02} proved that
$$\kappa^*(B^n)\leq 2(2^n-1).$$
Later, this upper bound was improved by many mathematicians, including Rankin \cite{Ra01}, Coxeter \cite{Cox01} and B\"{o}r\"{o}czky \cite{Bo01}. The best currently known upper bound is
$$\kappa^*(B^n)\leq\kappa(B^n)\leq2^{0.401\ldots n(1+o(1))},$$
due to Kabatjanski and Levenshtein \cite{Ka01}.

On the other hand, for $\kappa(B^n)$, we have the following famous lower bound
$$\kappa(B^n)\geq2^{0.2075\ldots n(1+o(1))},$$
due to Shannon \cite{Sh01} and Wyner \cite{Wy01}. For the lower bound of $\kappa^*(B^n)$, many mathematicians have contributed explicit constructions, including Barnes, Conway, Leech, Sloane and Wall (see \cite{Bar02, Co03, Le03, Le04}). Recently, the problem of the lower bound of $\kappa^*(B^n)$ has attracted many cryptographers, since they proved that the lower bound of $\kappa^*(B^n)$ are related to the difficulty of SVP (see \cite{Ag01, Be02, Be03}), which is one of the core problems in lattice-based cryptography (see \cite{Zo25, Zo26}). So far, the best known lower bound is
$$\kappa^*(B^n)\geq 2^{c\sqrt{n}(1+o(1))}$$
for a constant $c>0$, due to Laarhoven and Kominers \cite{La01} and Bennett, Hhan, Li and Stephens-Davidowitz \cite{Be01}.

As with the packing density problem and the covering density problem, the problem of determining the kissing numbers $\kappa^*(B^n)$ and $\kappa(B^n)$ has been studied by many mathematicians. In 1840, by studying positive definite quadratic forms, Gauss \cite{Ga01} already showed that
$$\kappa^*(B^3)=12,$$
and it can be attained if and only if the corresponding lattice is equivalent to $\sqrt2A_3$. In 1877, by classifying all the perfect forms in four and five dimensions, Korkin and Zolotarev \cite{Ko01} showed that
$$\kappa^*(B^4)=24,\quad \kappa^*(B^5)=40,$$
and it can be attained if and only if the corresponding lattices are equivalent to $\sqrt2D_4$ and $\sqrt2D_5$, respectively. In 1957, by classifying all the perfect forms in six dimensions, Barnes \cite{Bar01} showed that
$$\kappa^*(B^6)=72,$$
and it can be attained if and only if the corresponding lattice is equivalent to $\sqrt2E_6$. In 1971, by studying the positive definite quadratic forms and perfect forms, Watson \cite{Wa01} proved that
$$\kappa^*(B^7)=126,\quad \kappa^*(B^8)=240,\quad \kappa^*(B^9)=272,$$
and it can be attained if and only if the corresponding lattices are equivalent to $\sqrt2E_7$, $\sqrt2E_8$ and the laminated lattice $\sqrt2\Lambda_9$, respectively. In 1979, based on the linear programming method developed by Delsarte, Levenshtein \cite{Le01} and Odlyzko and Sloane \cite{Od01} independently proved that
$$\kappa^*(B^8)=\kappa(B^8)=240,\quad \kappa^*(B^{24})=\kappa(B^{24})=196560.$$
Later, Bannai and Sloane \cite{Ba01} proved that these two numbers can be attained if and only if the corresponding lattices are equivalent to $\sqrt2E_8$ and the Leech lattice $\sqrt2\Lambda_{24}$, respectively.

We list all the known exact results for $\kappa^*(B^n)$ and $\kappa(B^n)$ in the following table. For more details, we refer to \cite{Co02, Co01, Mu01, Mu02, Zo01, Zo02}.

\begin{table}[ht]
\newcommand{\AD}[1]{{\begin{tabular}{@{}c@{}}#1\end{tabular}}}
\renewcommand{\arraystretch}{1.3}
\begin{tabular}{|c|c|c|c|c|c|c|c|c|c|c|}
\hline $n$ & $2$ & $3$ & $4$ & $5$ & $6$ & $7$ & $8$ & $9$ & $24$\\
\hline $\kappa^*(B^n)$ & $6$ & $12$ & $24$ & $40$ & $72$ & $126$ & $240$ & $272$ & $196560$\\
\hline $\kappa(B^n)$ & $6$ & $12$ & $24$ & $??$ & $??$ & $??$ & $240$ & $??$ & $196560$\\
\hline
\end{tabular}

\vspace{0.3cm}
\centerline{Table 1. The known exact results for $\kappa^*(B^n)$ and $\kappa(B^n)$.}
%\vspace{-0.5cm}
\end{table}

In this paper, we prove the following theorem.

\medskip
\noindent
{\bf Theorem 1.} {\it For the ten-dimensional unit ball $B^{10}$, we have
$$\kappa^*(B^{10})=336,$$
and it can be attained if and only if the corresponding lattice is equivalent to the laminated lattice $\sqrt2\Lambda_{10}$.}

\medskip
\noindent
{\bf Remark 1.} We use the classification in \cite{Du01}. Throughout this paper, we do not use additional computer-assisted computation or verification.

\vspace{1cm}
\noindent
{\LARGE\bf 2. Preliminaries}

\bigskip
\noindent
In this section, we first give some basic notations and definitions, then prove several lemmas, which will be used in next four sections usually.

\medskip
For an arbitrary vector ${\bf x}\in\mathbb{E}^n$, define 
$$Q({\bf x})=||{\bf x}||^2,$$
where $||{\bf x}||$ denotes the length of ${\bf x}$. For arbitrary two vectors ${\bf x},{\bf y}\in\mathbb{E}^n$, we use $\langle{\bf x},{\bf y}\rangle$ to denote the inner product of ${\bf x}$ and ${\bf y}$. We use $\{{\bf e}_1,\ldots,{\bf e}_n\}$ to denote the orthonormal basis of $\mathbb{E}^n$.

For an $n$-dimensional lattice $\Lambda$, define 
$$m(\Lambda)=\min_{{\bf u}\in\Lambda\setminus\{{\bf o}\}}Q({\bf u}),\quad {\rm Min}(\Lambda)=\{{\bf u}\in \Lambda:\ Q({\bf u})=m(\Lambda)\}$$
and
$$s(\Lambda)=\mbox{$\frac{1}{2}$}{\rm card}\{{\rm Min}(\Lambda)\}.\eqno(2.1)$$
Clearly, we have
$$\kappa^*(B^n)=\max_{{\rm dim}(\Lambda)=n}2s(\Lambda),\eqno(2.2)$$
where ${\rm dim}(\Lambda)$ denotes the dimensions of the lattice $\Lambda$. We say the lattice $\Lambda$ is equivalent to the lattice $\Lambda'$, if there exists an orthogonal transformation that can transform $\Lambda$ to $\Lambda'$.

For a lattice point ${\bf u}\in\Lambda$, let the label $[{\bf u}]_\Lambda$ denote ${\bf u}+2\Lambda$, the congruence class modulo $2\Lambda$ of $\Lambda$ which contains ${\bf u}$. We also use ${\bf o}$ to denote the congruence class modulo $2\Lambda$ of $\Lambda$ which contains the origin. Clearly, for lattice points ${\bf u},{\bf v}\in\Lambda$,
$$[{\bf u}]_\Lambda=[{\bf v}]_\Lambda$$ if and only if 
$$\mbox{$\frac{1}{2}$}({\bf u}\pm{\bf v})\in\Lambda.$$
It is clear that
$$\Lambda/2\Lambda\cong\mathbb{F}_2^n.$$
We use $\oplus$ to denote the sum in $\mathbb{F}_2^n$. For a point ${\bf b}=(b_1,\ldots,b_n)\in\mathbb{F}_2^n$, define
$${\rm wt}({\bf b})={\rm card}\{i:\ b_i=1\}.$$ 
For an integer $z$, we use $\overline{z}$ to denote the unique integer in $\{0,1\}$ that satisfies
$$\overline{z}\equiv z\ \ ({\rm mod}\ 2).$$

For a class $\mathcal{B}\in\Lambda/2\Lambda$, define the class minimum
$$\mu(\mathcal{B})=\min_{{\bf u}\in\mathcal{B}}Q({\bf u}) \eqno(2.3)$$
and the shortest representative set
$$S(\mathcal{B})=\{{\bf u}\in\mathcal{B}:\ Q({\bf u})=\mu(\mathcal{B})\}.$$

For the $n$-dimensional lattice $\Lambda$, we use $V_\Lambda$ to denote the subspace generated by $\Lambda$. If $\Lambda$ lies in the $m$-dimensional space $\mathbb{E}^m$ with $n<m$, then we use $\pi_\Lambda$ to denote the orthogonal projection from $\mathbb{E}^m$ to $V_\Lambda^{\perp}$, the orthogonal complement of $V_\Lambda$.

For the lattice $\Lambda$, define the covering radius 
$$R(\Lambda)=\max_{{\bf x}\in V_\Lambda}||{\bf x}, \Lambda||,$$
where $||{\bf x}, \Lambda||$ denotes the distance from ${\bf x}$ to $\Lambda$. The {\it Voronoi cell} of the lattice $\Lambda$ is defined as the set
$${\rm Vor}(\Lambda)=\big\{{\bf x}\in V_\Lambda:\ ||{\bf x}||\leq||{\bf x}-{\bf u}||,\ {\bf u}\in\Lambda\big\}.$$
It is easy to see that ${\rm Vor}(\Lambda)$ is a centrally symmetric convex polytope and can tile the subspace $V_\Lambda$ by lattice $\Lambda$. Therefore, we have
$$R(\Lambda)=\max\{||{\bf x}||:\ {\bf x}\ {\rm is\ a\ vertex\ of}\ {\rm Vor}(\Lambda)\}.$$
For an arbitrary point ${\bf x}\in V_\Lambda$, define the set of closest lattice points as 
$$N_\Lambda({\bf x})=\{{\bf u}\in \Lambda:\ ||{\bf x}-{\bf u}||=||{\bf x}, \Lambda||\}.$$
If ${\bf x}\in{\rm int}\big({\rm Vor}(\Lambda)\big)$, the interior of ${\rm Vor}(\Lambda)$, then by the definition of ${\rm Vor}(\Lambda)$, we have
$$N_\Lambda({\bf x})=\{{\bf o}\}.$$

We say a sublattice $\Lambda'$ of $\Lambda$ is {\it saturated} in $\Lambda$ if 
$$\Lambda'=\Lambda\cap V_{\Lambda'}.$$ 
If $\Lambda'$ is saturated in $\Lambda$ and 
$$\pi_{\scriptscriptstyle \Lambda'}({\bf u}_0)={\bf p}$$
for a lattice point ${\bf u}_0\in \Lambda$, then clearly we have
$$\{{\bf u}\in \Lambda:\ \pi_{\scriptscriptstyle \Lambda'}({\bf u})={\bf p}\}=\Lambda'+{\bf u}_0.\eqno(2.4)$$

\medskip
Throughout this paper, we use $L$ to denote a ten-dimensional lattice with $m(L)=2$ and use $K$ to denote a special sublattice of $L$ chosen in advance. Now we define some basic concepts that depend on the choice of $K$.

For an arbitrary point ${\bf x}\in\mathbb{E}^{10}$, define
$${\bf x}_{||}={\bf x}-\pi_{\scriptscriptstyle K}({\bf x}).$$
Clearly, we have
$${\bf x}_{||}\in V_K$$
and
$$Q({\bf x})=Q({\bf x}_{||})+Q\big(\pi_{\scriptscriptstyle K}({\bf x})\big),\eqno(2.5)$$
which yields
$$Q({\bf x}_{||}),\ Q\big(\pi_{\scriptscriptstyle K}({\bf x})\big)\leq Q({\bf x}).\eqno(2.6)$$

Define 
$$P_K=\pi_{\scriptscriptstyle K}(L).$$
For a projected point ${\bf p}\in P_K\setminus\{{\bf o}\}$, define
$$F_{\bf p}=\{{\bf u}\in{\rm Min}(L):\ \pi_{\scriptscriptstyle K}({\bf u})={\bf p}\},\quad f({\bf p})={\rm card}\{F_{\bf p}\}.\eqno(2.7)$$
Clearly, we have 
$$F_{-{\bf p}}=-F_{\bf p},\quad f(-{\bf p})=f({\bf p}).$$

For each class $\mathcal{B}\in (P_K/2P_K)\setminus\{{\bf o}\}$, define
$$c_{\scriptscriptstyle \mathcal{B}}=\sum_{\{\pm{\bf p}\}\subset\mathcal{B}}f({\bf p}).\eqno(2.8)$$
In particular, we define
$$c_{\bf o}=\sum_{\{\pm{\bf p}\}\subset2P_K\setminus\{{\bf o}\}}f({\bf p}).$$
If $K$ is saturated in $L$ and $m(K)=2$, then clearly we have
$$s(L)=s(K)+c_{\bf o}+\sum_{\mathcal{B}\in(P_K/2P_K)\setminus\{{\bf o}\}}c_{\scriptscriptstyle \mathcal{B}}.\eqno(2.9)$$
Furthermore, if $m(P_K)>\frac{1}{2}$, then for each projected point ${\bf p}\in2P_K\setminus\{{\bf o}\}$, we have
$$Q({\bf p})\geq4\cdot m(P_K)>2.$$
Combining with (2.6), we have $c_{\bf o}=0$. Thus,
$$s(L)=s(K)+\sum_{\mathcal{B}\in(P_K/2P_K)\setminus\{{\bf o}\}}c_{\scriptscriptstyle \mathcal{B}}.\eqno(2.10)$$

If the sublattice $K$ is saturated in $L$ and $P_K$ is a $k$-dimensional lattice, then for each lattice point ${\bf u}\in L$, we define the {\it core label} of ${\bf u}$ as follows. Choose a basis $\{{\bf p}_1,\ldots,{\bf p}_k\}$ of $P_K$ and choose $\{{\bf u}_1,\ldots,{\bf u}_k\}\subset L$ such that $\pi_{\scriptscriptstyle K}({\bf u}_i)={\bf p}_i$. Define a linear map $\sigma$ from $P_K$ to $L$ as
$$\sigma\Big(\sum_{i=1}^{k}z_i{\bf p}_i\Big)=\sum_{i=1}^{k}z_i{\bf u}_i.\eqno(2.11)$$
Clearly, $\pi_{\scriptscriptstyle K}\sigma$ is an identity map on $P_K$. Therefore, for each lattice point ${\bf u}\in L$, we have
$$\pi_{\scriptscriptstyle K}\big({\bf u}-\sigma\big(\pi_{\scriptscriptstyle K}({\bf u})\big)\big)={\bf o},$$ 
which yields
$${\bf u}-\sigma\big(\pi_{\scriptscriptstyle K}({\bf u})\big)\in K.$$
Define the {\it core label} of ${\bf u}$ as
$$\alpha({\bf u})=\big[{\bf u}-\sigma\big(\pi_{\scriptscriptstyle K}({\bf u})\big)\big]_K.\eqno(2.12)$$
Clearly, $\alpha$ is a linear map on $L$.

For a projected point ${\bf p}\in P_K\setminus\{{\bf o}\}$, suppose there exist two different lattice points ${\bf u},{\bf v}\in F_{\bf p}$. Clearly we have ${\bf u}\neq-{\bf v}$. Thus,
$$Q({\bf u}-{\bf v})<Q({\bf u})+Q({\bf v})+2||{\bf u}||\cdot||{\bf v}||=8,$$
which yields ${\bf u}-{\bf v}\notin2K$. Combining with (2.12), we have
$$\alpha({\bf u})+\alpha({\bf v})=\big[\big({\bf u}-\sigma({\bf p})\big)-\big({\bf v}-\sigma({\bf p})\big)\big]_K=[{\bf u}-{\bf v}]_K\neq{\bf o}.\eqno(2.13)$$

\medskip
\noindent
{\bf Remark 2.1.} Changing the choice of $\{{\bf p}_1,\ldots,{\bf p}_k\}$ and $\{{\bf u}_1,\ldots,{\bf u}_k\}$ may change the map $\sigma$ defined in (2.11). However, throughout this paper, we can choose arbitrary basis $\{{\bf p}_1,\ldots,{\bf p}_k\}$ of $P_K$ and arbitrary lattice points $\{{\bf u}_1,\ldots,{\bf u}_k\}\subset L$ such that $\pi_K({\bf u}_i)={\bf p}_i$ for the definition of the map $\sigma$.

\medskip
\noindent
{\bf Lemma 2.1.} {\it For a lattice point ${\bf u}_0\in L$, suppose $\pi_{\scriptscriptstyle K}({\bf u}_0)={\bf p}$. If $K$ is saturated in $L$, then
$$\min_{{\bf u}\in L,\ \pi_{\scriptscriptstyle K}({\bf u})={\bf p}}Q({\bf u})=||-({\bf u}_0)_{||}, K||^2+Q({\bf p}).\eqno(2.14)$$
Furthermore, for the projected point ${\bf p}\in P_K\setminus\{{\bf o}\}$, $F_{\bf p}\neq\emptyset$ if and only if the minimum in (2.14) is equal to $2$ and
$$F_{\bf p}=-N_K({\bf u}_0)_{||}+{\bf u}_0=-N_K({\bf u}_0)_{||}+({\bf u}_0)_{||}+{\bf p}.$$}
\begin{proof}
By (2.4), we have
$$\{{\bf u}\in L:\ \pi_{\scriptscriptstyle K}({\bf u})={\bf p}\}=K+{\bf u}_0.$$
For each lattice point ${\bf k}\in K$, by (2.5) we have
$$Q({\bf k}+{\bf u}_0)=Q\big({\bf k}+({\bf u}_0)_{||}\big)+Q({\bf p}).$$
Clearly, its minimum is
$$||-({\bf u}_0)_{||},K||^2+Q({\bf p})$$
and this minimum is attained if and only if ${\bf k}\in -N_K({\bf u}_0)_{||}$.

For the projected point ${\bf p}\in P_K\setminus\{{\bf o}\}$, $F_{\bf p}\neq\emptyset$ if and only if there exists a lattice point ${\bf u}\in{\rm Min}(L)$ such that $\pi_{\scriptscriptstyle K}({\bf u})={\bf p}$, which is equivalent to the minimum in (2.14) being equal to
$$\min_{{\bf k}\in K}Q({\bf k}+{\bf u}_0)=Q({\bf u})=2$$
and
$$F_{\bf p}=-N_K({\bf u}_0)_{||}+{\bf u}_0=-N_K({\bf u}_0)_{||}+({\bf u}_0)_{||}+{\bf p}.$$
Lemma 2.1 is proved.
\end{proof}

\medskip
\noindent
{\bf Remark 2.2.} For a lattice point ${\bf u}_0\in L$ such that $\pi_{\scriptscriptstyle K}({\bf u}_0)={\bf p}$, Lemma 2.1 shows that if $K$ is saturated in $L$ and $F_{\bf p}\neq\emptyset$, then $F_{\bf p}$ is a translate of $-N_K({\bf u}_0)_{||}$. Thus, we have
$$f({\bf p})={\rm card}\big\{N_K({\bf u}_0)_{||}\big\}.\eqno(2.15)$$
By analyzing the possible sets of closest lattice points $N_K({\bf x})$ for the point ${\bf x}\in V_K$, we can classify the possible values of $f({\bf p})$. By analyzing the relations between these projected points ${\bf p}\in P_K\setminus\{{\bf o}\}$ and classes $\mathcal{B}\in P_K/2P_K$, we can estimate the values of $c_{\scriptscriptstyle \mathcal{B}}$ and $\sum c_{\scriptscriptstyle \mathcal{B}}$. Combining with (2.8), (2.9) and (2.10), we can give an upper bound of $s(L)$ for the lattice $L$.

In this paper, we mainly use this method to estimate the upper bound of $s(L)$ for the lattice $L$ which contains a sublattice $K\subset L$, where $K=E_n$ or $D_n$.

\medskip
\noindent
{\bf Lemma 2.2.} {\it If $R(K)^2<2$, then $K$ is saturated in $L$, $P_K$ is a lattice of dimension $10-{\rm dim}(K)$ and
$$m(P_K)\geq2-R(K)^2.$$}
\begin{proof}
Suppose $R(K)^2<2$ and there exists a lattice point ${\bf u}\in(L\cap V_K)\setminus K$. Choose 
$${\bf k}\in N_K({\bf u}),$$ 
then ${\bf u}-{\bf k}\in L\setminus\{{\bf o}\}$ satisfies
$$Q({\bf u}-{\bf k})\leq R(K)^2<2,$$
which contradicts $m(L)=2$. Therefore, we have
$$K=L\cap V_K,$$
which means $K$ is saturated in $L$.

Suppose ${\rm dim}(K)=k$. Let $\{{\bf a}_1,\ldots,{\bf a}_k\}$ be a basis of $K$. Since $K$ is saturated in $L$, it can be extended to a basis $\{{\bf a}_1,\ldots,{\bf a}_k,{\bf a}_{k+1},\ldots,{\bf a}_{10}\}$ of $L$. It is clear that the projections
$$\pi_{\scriptscriptstyle K}({\bf a}_{k+1}),\ldots,\pi_{\scriptscriptstyle K}({\bf a}_{10})$$
are linearly independent and generate $P_K$. Therefore, $P_K$ is a lattice of dimension $10-{\rm dim}(K)$.

For an arbitrary projected point ${\bf p}\in P_K\setminus\{{\bf o}\}$, choose a lattice point ${\bf u}\in L$ such that $\pi_{\scriptscriptstyle K}({\bf u})={\bf p}$. Choose ${\bf k}\in N_K({\bf u}_{||})$, then ${\bf u}-{\bf k}\in L\setminus\{{\bf o}\}$. By (2.5), we have
$$2\leq Q({\bf u}-{\bf k})=Q({\bf u}_{||}-{\bf k})+Q({\bf p})\leq R(K)^2+Q({\bf p}),\eqno(2.16)$$
which yields
$$Q({\bf p})\geq2-R(K)^2$$
holds for all ${\bf p}\in P_K\setminus\{{\bf o}\}$. Therefore, we have
$$m(P_K)\geq2-R(K)^2.$$

As a conclusion, Lemma 2.2 is proved.
\end{proof}

\medskip
\noindent
{\bf Lemma 2.3.} {\it If $K$ is saturated in $L$, then for all the lattice points ${\bf u}\in{\rm Min}(L)\setminus K$, we have
$${\bf u}_{||}\in{\rm Vor}(K).$$}
\begin{proof}
For an arbitrary lattice point ${\bf u}\in{\rm Min}(L)\setminus K$, suppose $\pi_{\scriptscriptstyle K}({\bf u})={\bf p}$. Clearly, we have ${\bf p}\neq{\bf o}$. Since
$$\pi_{\scriptscriptstyle K}({\bf u}-{\bf k})={\bf p}$$
holds for all ${\bf k}\in K$, we have
$${\bf u}-{\bf k}\in L\setminus\{{\bf o}\},$$
which yields
$$Q({\bf u}-{\bf k})\geq Q({\bf u}).$$
Combining with (2.5), we have
$$Q({\bf u}_{||}-{\bf k})\geq Q({\bf u}_{||})$$
holds for all ${\bf k}\in K$. By the definition of ${\rm Vor}(K)$, we have
$${\bf u}_{||}\in{\rm Vor}(K)$$
holds for all the lattice points ${\bf u}\in{\rm Min}(L)\setminus K$. Lemma 2.3 is proved.
\end{proof}

\medskip
\noindent
{\bf Lemma 2.4.} {\it Suppose $K$ is saturated in $L$. For $\{{\bf u}_1,\ldots,{\bf u}_r\}\subset{\rm Min}(L)$, suppose $\pi_{\scriptscriptstyle K}({\bf u}_i)={\bf p}_i$ and 
$$[{\bf p}_1]_{P_K}+\ldots+[{\bf p}_r]_{P_K}={\bf o}.$$ 
Then for a lattice point ${\bf k}\in K$,
$${\bf u}_1+\ldots+{\bf u}_r+{\bf k}\in2L$$
if and only if ${\bf k}\in\mathcal{B}=\alpha({\bf u}_1)+\ldots+\alpha({\bf u}_r).$ Furthermore, if
$$\epsilon_1{\bf p}_1+\ldots+\epsilon_r{\bf p}_r\neq{\bf o}$$
holds for all $(\epsilon_1,\ldots,\epsilon_r)\in\{-1,1\}^r,$ then we have
$$\mu(\mathcal{B})\geq8-2r.\eqno(2.17)$$
If the equality in (2.17) holds, then 
$$\{{\bf u}_1,\ldots,{\bf u}_r,{\bf k}\}$$ 
are pairwise orthogonal for all the lattice points ${\bf k}\in S(\mathcal{B})$.}
\begin{proof}
Define 
$${\bf p}=\mbox{$\frac{1}{2}$}({\bf p}_1+\ldots+{\bf p}_r).$$
Clearly, we have ${\bf p}\in P_K$. Thus, there exists a lattice point ${\bf u}\in L$ such that $\pi_{\scriptscriptstyle K}({\bf u})={\bf p}$. Define
$${\bf k}'=2{\bf u}-({\bf u}_1+\ldots+{\bf u}_r).$$
Clearly, we have ${\bf k}'\in L$ and
$${\bf u}_1+\ldots+{\bf u}_r+{\bf k}'=2{\bf u}\in2L.\eqno(2.18)$$
Since
$$\pi_{\scriptscriptstyle K}({\bf k}')=2{\bf p}-({\bf p}_1+\ldots+{\bf p}_r)={\bf o}$$
and $K$ is saturated in $L$, we have ${\bf k}'\in K$. 

By the definition of the core label, we have
$$\mathcal{B}=\alpha({\bf u}_1)+\ldots+\alpha({\bf u}_r)=[{\bf u}_1+\ldots+{\bf u}_r-2\sigma({\bf p})]_K=[2{\bf u}-{\bf k}'-2\sigma({\bf p})]_K.$$
Since $\pi_{\scriptscriptstyle K}\big(\sigma({\bf p})\big)={\bf p}$ and $\pi_{\scriptscriptstyle K}({\bf u})={\bf p}$, by (2.4), there exists a lattice point ${\bf k}''\in K$ such that
$$\sigma({\bf p})={\bf k}''+{\bf u},$$
which yields
$$\mathcal{B}=[{\bf k}'+2{\bf k}'']_K=[{\bf k}']_K.$$
Thus, for each lattice point ${\bf k}\in\mathcal{B}$, we have 
$${\bf k}-{\bf k}'\in2K\subset2L.$$
Combining with (2.18), we have
$${\bf u}_1+\ldots+{\bf u}_r+{\bf k}\in2L.$$
On the other hand, for each lattice point ${\bf k}\in K$ such that ${\bf k}\notin\mathcal{B}$, we have 
$${\bf k}-{\bf k}'\in K\setminus2K.$$ 
Thus, we have ${\bf k}-{\bf k}'\notin2L$. Combining with (2.18), we have
$${\bf u}_1+\ldots+{\bf u}_r+{\bf k}\notin2L.$$

As a conclusion, for a lattice point ${\bf k}\in K$,
$${\bf u}_1+\ldots+{\bf u}_r+{\bf k}\in2L$$
if and only if ${\bf k}\in\mathcal{B}=\alpha({\bf u}_1)+\ldots+\alpha({\bf u}_r).$

For each lattice point ${\bf k}\in\mathcal{B}$, we have
$$\mbox{$\frac{1}{2}$}(\epsilon_1{\bf u}_1+\ldots+\epsilon_r{\bf u}_r+\epsilon_{r+1}{\bf k})\in L$$
holds for all $(\epsilon_1,\ldots,\epsilon_{r+1})\in\{-1,1\}^{r+1}$. Therefore, if
$$\pi_{\scriptscriptstyle K}\Big(\mbox{$\frac{1}{2}$}\big(\epsilon_1{\bf u}_1+\ldots+\epsilon_r{\bf u}_r+\epsilon_{r+1}{\bf k}\big)\Big)=\mbox{$\frac{1}{2}$}(\epsilon_1{\bf p}_1+\ldots+\epsilon_r{\bf p}_r)\neq{\bf o}$$
holds for all $(\epsilon_1,\ldots,\epsilon_{r+1})\in\{-1,1\}^{r+1}$, we have
$$\mbox{$\frac{1}{2}$}(\epsilon_1{\bf u}_1+\ldots+\epsilon_r{\bf u}_r+\epsilon_{r+1}{\bf k})\in L\setminus K$$
holds for all $(\epsilon_1,\ldots,\epsilon_{r+1})\in\{-1,1\}^{r+1}$. By expanding, we have the average
\begin{eqnarray*}
\frac{1}{2^{r+1}}\sum_{(\epsilon_1,\ldots,\epsilon_{r+1})\in\{-1,1\}^{r+1}}Q\Big(\frac{\epsilon_1{\bf u}_1+\ldots+\epsilon_r{\bf u}_r+\epsilon_{r+1}{\bf k}}{2}\Big)\hspace{-0.2cm} &= \hspace{-0.2cm}
&\frac{1}{4}\big(Q({\bf u}_1)+\ldots+Q({\bf u}_r)+Q({\bf k})\big)\\
\hspace{-0.2cm} &= \hspace{-0.2cm}&\mbox{$\frac{1}{4}$}\big(2r+Q({\bf k})\big)
\end{eqnarray*}
is bigger than or equal to $m(L)=2$. Therefore, we have
$$Q({\bf k})\geq8-2r$$
holds for all lattice points ${\bf k}\in\mathcal{B}$, which yields
$$\mu(\mathcal{B})\geq8-2r.$$

If $\mu(\mathcal{B})=8-2r$, then there exists a lattice point ${\bf k}\in\mathcal{B}$ such that $Q({\bf k})=8-2r$, which yields
$$Q\Big(\frac{\epsilon_1{\bf u}_1+\ldots+\epsilon_r{\bf u}_r+\epsilon_{r+1}{\bf k}}{2}\Big)=2$$
holds for this lattice point ${\bf k}$ and all $(\epsilon_1,\ldots,\epsilon_{r+1})\in\{-1,1\}^{r+1}$. On the other hand, for each pair $\{i',j'\}\subset\{1,\ldots,r\}$, we have
$$\sum_{(\epsilon_1,\ldots,\epsilon_{r+1})\in\{-1,1\}^{r+1}}\epsilon_{i'}\epsilon_{j'}=0,\qquad \sum_{(\epsilon_1,\ldots,\epsilon_{r+1})\in\{-1,1\}^{r+1}}\epsilon_{i'}\epsilon_{r+1}=0.$$
Therefore, for each pair of numbers $\{i',j'\}\subset\{1,\ldots,r\}$, we have
$$\scalebox{0.88}{$\displaystyle\sum_{(\epsilon_1,\ldots,\epsilon_{r+1})\in\{-1,1\}^{r+1}}Q\Big(\frac{\epsilon_1{\bf u}_1+\ldots+\epsilon_r{\bf u}_r+\epsilon_{r+1}{\bf k}}{2}\Big)\cdot\epsilon_{i'}\epsilon_{j'}=\sum_{(\epsilon_1,\ldots,\epsilon_{r+1})\in\{-1,1\}^{r+1}}2\epsilon_{i'}\epsilon_{j'}=0$}\eqno(2.19)$$
and
$$\scalebox{0.88}{$\displaystyle\sum_{(\epsilon_1,\ldots,\epsilon_{r+1})\in\{-1,1\}^{r+1}}Q\Big(\frac{\epsilon_1{\bf u}_1+\ldots+\epsilon_r{\bf u}_r+\epsilon_{r+1}{\bf k}}{2}\Big)\cdot\epsilon_{i'}\epsilon_{r+1}=\sum_{(\epsilon_1,\ldots,\epsilon_{r+1})\in\{-1,1\}^{r+1}}2\epsilon_{i'}\epsilon_{r+1}=0.$}\eqno(2.20)$$
 
For each two pairs of numbers $\{i,j\}\subset\{1,\ldots,r+1\}$ and $\{i',j'\}\subset\{1,\ldots,r\}$, since
$$\sum_{(\epsilon_1,\ldots,\epsilon_{r+1})\in\{-1,1\}^{r+1}}\epsilon_{i}\epsilon_{j}=0$$
and
$$\sum_{(\epsilon_1,\ldots,\epsilon_{r+1})\in\{-1,1\}^{r+1}}\epsilon_{i}\epsilon_{j}\epsilon_{i'}\epsilon_{j'}\ {=}\left\{
\begin{aligned}
&2^{r+1},  \hspace{-0.8cm}&{\rm if}&\ \{i,j\}=\{i',j'\},\\
&0, \hspace{-0.8cm} & \text{\hphantom{otherwise}\llap{\rlap{otherwise,}\hphantom{if}}}&\\
\end{aligned}
\right.$$
by expanding (2.19), we have
$$\langle{\bf u}_{i'},{\bf u}_{j'}\rangle=0$$
holds for all $\{i',j'\}\subset\{1,\ldots,r\}$. By expanding (2.20), we have
$$\langle{\bf u}_{i'},{\bf k}\rangle=0$$
holds for all $i'\in\{1,\ldots,r\}$.

As a conclusion, if the equality in (2.17) holds, then 
$$\{{\bf u}_1,\ldots,{\bf u}_r,{\bf k}\}$$ 
are pairwise orthogonal for all the lattice points ${\bf k}\in S(\mathcal{B})$. Lemma 2.4 is proved.
\end{proof}

\medskip
\noindent
{\bf Remark 2.3.} By Lemma 2.4, for two different lattice points ${\bf u},{\bf v}\in{\rm Min}(L)$ such that
$$\pi_{\scriptscriptstyle K}({\bf u})\neq\pm\pi_{\scriptscriptstyle K}({\bf v}),\qquad [\pi_{\scriptscriptstyle K}({\bf u})]_{P_K}=[\pi_{\scriptscriptstyle K}({\bf v})]_{P_K},$$
we have
$$\mu\big(\alpha({\bf u})+\alpha({\bf v})\big)\geq4,$$
which yields
$$\alpha({\bf u})+\alpha({\bf v})\neq{\bf o}.$$

\medskip
\noindent
{\bf Lemma 2.5.} {\it For a lattice $\Lambda$ and a saturated sublattice $K\subset\Lambda$, we have
$$R(\Lambda)^2\leq R(K)^2+R\big(\pi_{\scriptscriptstyle K}(\Lambda)\big)^2.$$}
\begin{proof}
Since $K$ is saturated in $\Lambda$, clearly we have $\pi_{\scriptscriptstyle K}(\Lambda)$ is a lattice. Therefore, for an arbitrary point ${\bf x}\in V_\Lambda$, there exists a projected point ${\bf p}\in \pi_{\scriptscriptstyle K}(\Lambda)$ such that
$$Q\big(\pi_{K}({\bf x})-{\bf p}\big)\leq R\big(\pi_{\scriptscriptstyle K}(\Lambda)\big)^2.$$
Choose a lattice point ${\bf u}\in\Lambda$ such that $\pi_{\scriptscriptstyle K}({\bf u})={\bf p}$. Since ${\bf x}_{||}-{\bf u}_{||}\in V_K$, there exists a lattice point ${\bf k}\in K$ such that
$$Q({\bf x}_{||}-{\bf u}_{||}-{\bf k})\leq R(K)^2.$$
Therefore, for the lattice point ${\bf u}+{\bf k}\in\Lambda$, by (2.5) we have
$$Q\big({\bf x}-({\bf u}+{\bf k})\big)=Q({\bf x}_{||}-{\bf u}_{||}-{\bf k})+Q\big(\pi_{K}({\bf x})-{\bf p}\big)\leq R(K)^2+R\big(\pi_{\scriptscriptstyle K}(\Lambda)\big)^2,$$
which yields
$$R(\Lambda)^2\leq R(K)^2+R\big(\pi_{\scriptscriptstyle K}(\Lambda)\big)^2.$$
Lemma 2.5 is proved.
\end{proof}

\medskip
\noindent
{\bf Lemma 2.6.} {\it For a projected point ${\bf p}\in P_K\setminus\{{\bf o}\}$, if $F_{\bf p}\neq\emptyset$, then we have
$$Q({\bf p})\leq1+\mbox{$\frac{1}{f({\bf p})}$}.$$}
\begin{proof}
Suppose $F_{\bf p}=\{{\bf u}_1,\ldots,{\bf u}_{f({\bf p})}\}$. By (2.5), we have
$$Q\big(({\bf u}_i)_{||}\big)=2-Q({\bf p}).\eqno(2.21)$$
For $i\neq j$, since $({\bf u}_i)_{||}-({\bf u}_j)_{||}={\bf u}_i-{\bf u}_j\in L\setminus\{{\bf o}\}$, we have
$$Q\big(({\bf u}_i)_{||}-({\bf u}_j)_{||}\big)\geq m(L)=2.\eqno(2.22)$$

Let 
$${\bf g}=\frac{1}{f({\bf p})}\sum_{i=1}^{f({\bf p})}({\bf u}_i)_{||}$$
be the centroid of the points $\{({\bf u}_1)_{||},\ldots,({\bf u}_{f({\bf p})})_{||}\}$.
On the one hand, we have
\begin{align}
\sum_{i=1}^{f({\bf p})}Q\big(({\bf u}_i)_{||}-{\bf g}\big)
&=\Big(\sum_{i=1}^{f({\bf p})}Q\big(({\bf u}_i)_{||}\big)\Big)+f({\bf p})Q({\bf g})-2\sum_{i=1}^{f({\bf p})}\big\langle({\bf u}_i)_{||},{\bf g}\big\rangle\notag\\
&=\Big(\sum_{i=1}^{f({\bf p})}Q\big(({\bf u}_i)_{||}\big)\Big)-f({\bf p})Q({\bf g}). \tag{2.23}
\end{align}
On the other hand, we have
\begin{align}
\scalebox{0.88}{$\displaystyle\frac{1}{f({\bf p})}\sum_{i<j}Q\big(({\bf u}_i)_{||}-({\bf u}_j)_{||}\big)$}
&=\scalebox{0.88}{$\displaystyle\frac{1}{f({\bf p})}\sum_{i<j}\Big(Q\big(({\bf u}_i)_{||}\big)+Q\big(({\bf u}_j)_{||}\big)\Big)-\frac{2}{f({\bf p})}\sum_{i<j}\big\langle({\bf u}_i)_{||},({\bf u}_j)_{||}\big\rangle$}\notag\\
&=\scalebox{0.88}{$\displaystyle\frac{f({\bf p})-1}{f({\bf p})}\Big(\sum_{i=1}^{f({\bf p})}Q\big(({\bf u}_i)_{||}\big)\Big)-\frac{1}{f({\bf p})}\Big(Q\Big(\sum_{i=1}^{f({\bf p})}({\bf u}_i)_{||}\Big)-\sum_{i=1}^{f({\bf p})}Q\big(({\bf u}_i)_{||}\big)\Big)$}\notag\\
&=\Big(\sum_{i=1}^{f({\bf p})}Q\big(({\bf u}_i)_{||}\big)\Big)-f({\bf p})Q({\bf g}).\tag{2.24}
\end{align}

Combining (2.21) and (2.23), we have
\begin{eqnarray*}
\sum_{i=1}^{f({\bf p})}Q\big(({\bf u}_i)_{||}-{\bf g}\big)\hspace{-0.2cm} &= \hspace{-0.2cm}
&\sum_{i=1}^{f({\bf p})}\big(2-Q({\bf p})\big)-f({\bf p})Q({\bf g})\\
\hspace{-0.2cm} &= \hspace{-0.2cm}&2f({\bf p})-f({\bf p})Q({\bf p})-f({\bf p})Q({\bf g}).
\end{eqnarray*}
Combining (2.22), (2.23) and (2.24), we have
\begin{eqnarray*}
\sum_{i=1}^{f({\bf p})}Q\big(({\bf u}_i)_{||}-{\bf g}\big)\hspace{-0.2cm} &= \hspace{-0.2cm}
&\frac{1}{f({\bf p})}\sum_{i<j}Q\big(({\bf u}_i)_{||}-({\bf u}_j)_{||}\big)\\
\hspace{-0.2cm} &\geq \hspace{-0.2cm}&\frac{1}{f({\bf p})}\cdot2\cdot\binom{f({\bf p})}{2}\\
\hspace{-0.2cm} &= \hspace{-0.2cm}&f({\bf p})-1,
\end{eqnarray*}
which yields
$$2f({\bf p})-f({\bf p})Q({\bf p})-f({\bf p})Q({\bf g})\geq f({\bf p})-1.$$
Since $Q({\bf g})\geq0$, we have
$$Q({\bf p})\leq1+\mbox{$\frac{1}{f({\bf p})}$},$$
Lemma 2.6 is proved.
\end{proof}

\medskip
\noindent
{\bf Lemma 2.7.} {\it For a lattice $\Lambda$ and two lattice points ${\bf u},{\bf v}\in\Lambda$, if $[{\bf u}]_\Lambda=[{\bf v}]_\Lambda$ and ${\bf u}\neq\pm{\bf v}$, then 
$$Q({\bf u})+Q({\bf v})\geq4m(\Lambda).$$ 
In particular, each class of $\Lambda/2\Lambda$ contains at most one pair of vectors of squared length less than $2m(\Lambda)$. Furthermore, if 
$$Q({\bf u})+Q({\bf v})=4m(\Lambda),$$ 
then
$$\mbox{$\frac{1}{2}$}({\bf u}\pm{\bf v})\in{\rm Min}(\Lambda),\quad \langle{\bf u},{\bf v}\rangle=0.$$}
\begin{proof}
Since $\mbox{$\frac{1}{2}$}({\bf u}\pm{\bf v})$ are nonzero vectors in $\Lambda$, we have
$$2m(\Lambda)\leq Q(\mbox{$\frac{{\bf u}+{\bf v}}{2}$})+Q(\mbox{$\frac{{\bf u}-{\bf v}}{2}$})=\mbox{$\frac{1}{2}$}\big(Q({\bf u})+Q({\bf v})\big),\eqno(2.25)$$
which yields
$$Q({\bf u})+Q({\bf v})\geq4m(\Lambda).$$
In particular, each class of $\Lambda/2\Lambda$ contains at most one pair of vectors of squared length less than $2m(\Lambda)$.

Furthermore, if $Q({\bf u})+Q({\bf v})=4m(\Lambda)$, then by (2.25), we have
$$Q(\mbox{$\frac{{\bf u}+{\bf v}}{2}$})=Q(\mbox{$\frac{{\bf u}-{\bf v}}{2}$})=m(\Lambda),$$
which yields
$$\mbox{$\frac{1}{2}$}({\bf u}\pm{\bf v})\in{\rm Min}(\Lambda).$$
Combining with
$$Q(\mbox{$\frac{{\bf u}+{\bf v}}{2}$})=\mbox{$\frac{1}{4}$}\big(Q({\bf u})+Q({\bf v})\big)+\mbox{$\frac{1}{2}$}\langle{\bf u},{\bf v}\rangle=m(\Lambda)+\mbox{$\frac{1}{2}$}\langle{\bf u},{\bf v}\rangle,$$
we have
$$\langle{\bf u},{\bf v}\rangle=0.$$
Lemma 2.7 is proved.
\end{proof}

\medskip
\noindent
{\bf Lemma 2.8.} {\it For a lattice $\Lambda$ and three lattice vectors ${\bf u}_1,{\bf u}_2, {\bf u}_3\in \Lambda$ such that $[{\bf u}_1]_\Lambda, [{\bf u}_2]_\Lambda, [{\bf u}_3]_\Lambda\in\Lambda/2\Lambda$ are three different classes and 
$$[{\bf u}_1]_\Lambda+[{\bf u}_2]_\Lambda+[{\bf u}_3]_\Lambda={\bf o},$$ 
if 
$$Q({\bf u}_1)+Q({\bf u}_2)+Q({\bf u}_3)<4m(\Lambda),$$ 
then $\{{\bf u}_1,{\bf u}_2\}$ are linearly independent, and we can choose the signs of ${\bf u}_1,{\bf u}_2,{\bf u}_3$ to make them satisfy
$${\bf u}_1+{\bf u}_2={\bf u}_3.$$}
\begin{proof}
Clearly, we have ${\bf u}_1,{\bf u}_2\neq{\bf o}$ and ${\bf u}_1\neq\pm{\bf u}_2$. Therefore, if ${\bf u}_1=k{\bf u}_2$ for some real number $k$, then we have
$$Q({\bf u}_1)+Q({\bf u}_2)\geq(1^2+2^2)\cdot m(\Lambda)=5\cdot m(\Lambda),$$
which is a contradiction. Thus, $\{{\bf u}_1,{\bf u}_2\}$ are linearly independent.

By expanding, we have
\begin{eqnarray*}
& &\hspace{-0.2cm}Q(\mbox{$\frac{{\bf u}_1+{\bf u}_2+{\bf u}_3}{2}$})+Q(\mbox{$\frac{{\bf u}_1+{\bf u}_2-{\bf u}_3}{2}$})+Q(\mbox{$\frac{{\bf u}_1-{\bf u}_2+{\bf u}_3}{2}$})+Q(\mbox{$\frac{-{\bf u}_1+{\bf u}_2+{\bf u}_3}{2}$})\\
&= &\hspace{-0.2cm}Q({\bf u}_1)+Q({\bf u}_2)+Q({\bf u}_3)\\
&< &\hspace{-0.2cm}4m(\Lambda).
\end{eqnarray*}
Combining with $\mbox{$\frac{1}{2}$}(\pm{\bf u}_1\pm{\bf u}_2\pm{\bf u}_3)\in\Lambda$, we have one of them is ${\bf o}$. Therefore, by choosing the signs of ${\bf u}_1,{\bf u}_2,{\bf u}_3$, we can make them satisfy
$${\bf u}_1+{\bf u}_2={\bf u}_3.$$
Lemma 2.8 is proved.
\end{proof}

\medskip
\noindent
{\bf Lemma 2.9.} {\it For an $n$-dimensional lattice $\Lambda$ and $k$ lattice vectors ${\bf u}_1,\ldots,{\bf u}_k\in\Lambda$, where $k\leq n$, if 
$$z_1[{\bf u}_1]_\Lambda+\ldots+z_k[{\bf u}_k]_\Lambda\neq{\bf o}$$
holds for all $(z_1,\ldots,z_k)\in\mathbb{F}^k_2\setminus\{{\bf o}\}$, then $\{{\bf u}_1,\ldots,{\bf u}_k\}$ are linearly independent.}
\begin{proof}
Choose a basis $\{{\bf a}_1,\ldots,{\bf a}_n\}$ of $\Lambda$ and suppose ${\bf u}_i=z_{i1}{\bf a}_1+\ldots+z_{in}{\bf a}_n$. Since 
$$z_1[{\bf u}_1]_\Lambda+\ldots+z_k[{\bf u}_k]_\Lambda\neq{\bf o}$$
holds for all $(z_1,\ldots,z_k)\in\mathbb{F}^k_2\setminus\{{\bf o}\}$, there exists a $k\times k$ submatrix $\overline{Z_k}$ of 
$$
\overline{Z}=\begin{pmatrix}
\overline{z_{11}} & \overline{z_{21}} & \cdots & \overline{z_{k1}} \\
\overline{z_{12}} & \overline{z_{22}} & \cdots & \overline{z_{k2}} \\
\vdots & \vdots & \ddots & \vdots \\
\overline{z_{1n}} & \overline{z_{2n}} & \cdots & \overline{z_{kn}}
\end{pmatrix}
$$
such that $\det(\overline{Z_k})\equiv1$ ({\rm mod} 2). Therefore, there exists a $k\times k$ submatrix $Z_k$ of 
$$
Z=\begin{pmatrix}
z_{11} & z_{21} & \cdots & z_{k1} \\
z_{12} & z_{22} & \cdots & z_{k2} \\
\vdots & \vdots & \ddots & \vdots \\
z_{1n} & z_{2n} & \cdots & z_{kn}
\end{pmatrix}
$$
such that $\det(Z_k)\neq0$. Thus, $Z$ has rank $k$. In other words, $\{{\bf u}_1,\ldots,{\bf u}_k\}$ are linearly independent. Lemma 2.9 is proved.
\end{proof}

\medskip
In the next four sections, we prove the following Theorems 1.1-1.4 separately.

\medskip
\noindent
{\bf Theorem 1.1.} {\it If $L$ contains $E_6$, then
$$s(L)\leq168,$$
and the equality holds if and only if the lattice $L$ is equivalent to the laminated lattice $\Lambda_{10}$.}

\medskip
\noindent
{\bf Theorem 1.2.} {\it If $L$ contains $D_6$ and does not contain $E_6$, then
$$s(L)\leq162.$$}

\medskip
\noindent
{\bf Theorem 1.3.} {\it If $L$ contains $D_5$ and does not contain $E_6$ or $D_6$, then
$$s(L)\leq164.$$}

\medskip
\noindent
{\bf Theorem 1.4.} {\it If $L$ does not contain $D_5$, then
$$s(L)\leq166.$$}

\bigskip
Combining Theorems 1.1-1.4, we can deduce that {\it
$$s(L)\leq168,$$
and the equality holds if and only if the lattice $L$ is equivalent to the laminated lattice $\Lambda_{10}$.} By (2.2), we have the following theorem.

\medskip
\noindent
{\bf Theorem 1.} {\it For the ten-dimensional unit ball $B^{10}$, we have
$$\kappa^*(B^{10})=336,$$
and it can be attained if and only if the corresponding lattice is equivalent to the laminated lattice $\sqrt2\Lambda_{10}$.}

\vspace{1cm}
\noindent
{\LARGE\bf 3. Proof of Theorem 1.1}

\bigskip
\noindent
{\Large\bf 3.1. Basics of lattices $E_6$, $E_7$, $E_8$, $\Lambda_9$ and $\Lambda_{10}$}

\medskip
Define
$$E_8=\Big\{(u_1,u_2,\ldots,u_8):\ 2u_i\in \mathbb{Z};\ u_i-u_j\in \mathbb{Z};\ \sum u_i\in 2\mathbb{Z}\Big\}.$$
We have 
$$m(E_8)=2,\quad {\rm det}(E_8)=1,\quad R(E_8)^2=1,\quad s(E_8)=120,\eqno(3.1)$$
see \cite[p.121]{Co01}. By Lemma 2.2, we have $E_8$ is saturated in $L$. For every eight-dimensional lattice $\Lambda$ with $m(\Lambda)=2$, we have
$${\rm det}(\Lambda)\geq1,\eqno(3.2)$$
and the equality holds if and only if $\Lambda$ is equivalent to $E_8$, see \cite[p.40]{Zo02}.

\begin{table}[ht]
\newcommand{\AD}[1]{{\begin{tabular}{@{}c@{}}#1\end{tabular}}}
\renewcommand{\arraystretch}{1.2}
\begin{tabular}{|c|c|c|c|}
\hline ${\rm Squared\ length\ } N$ & $0$ & $2$ & $4$\\
\hline ${\rm card}\big\{{\bf u}\in E_8:\ Q({\bf u})=N\big\}$ & $1$ & $240$ & $2160$\\
\hline
\end{tabular}

\vspace{0.3cm}
\centerline{Table 2. The distribution of ${\bf u}\in E_8$, where $Q({\bf u})\leq4$.}
%\vspace{-0.5cm}
\end{table}

Define
$$E_7=\mathbb{Z}{\bf a}_1+\ldots+\mathbb{Z}{\bf a}_7,$$
where
$${\bf a}_1={\bf e}_1-{\bf e}_2,\ {\bf a}_2={\bf e}_2-{\bf e}_3,\ {\bf a}_3={\bf e}_3-{\bf e}_4,\ {\bf a}_4={\bf e}_4-{\bf e}_5,\ {\bf a}_5={\bf e}_5-{\bf e}_6,\ {\bf a}_6={\bf e}_5+{\bf e}_6$$
and
$${\bf a}_7=\mbox{$\frac{1}{2}$}{\bf e}_1+\mbox{$\frac{1}{2}$}{\bf e}_2+\mbox{$\frac{1}{2}$}{\bf e}_3+\mbox{$\frac{1}{2}$}{\bf e}_4+\mbox{$\frac{1}{2}$}{\bf e}_5+\mbox{$\frac{1}{2}$}{\bf e}_6+\mbox{$\frac{\sqrt2}{2}$}{\bf e}_7.$$
We have 
$$m(E_7)=2,\quad {\rm det}(E_7)=\sqrt2,\quad R(E_7)^2=\mbox{$\frac{3}{2}$},\quad s(E_7)=63,\eqno(3.3)$$
see \cite[p.125]{Co01}. By Lemma 2.2, we have $E_7$ is saturated in $L$. For every seven-dimensional lattice $\Lambda$ with $m(\Lambda)=2$, we have
$${\rm det}(\Lambda)\geq\sqrt2,\eqno(3.4)$$
and the equality holds if and only if $\Lambda$ is equivalent to $E_7$, see \cite[p.40]{Zo02}.

By \cite[p.123]{Co01}, we have the following table.
\begin{table}[ht]
\newcommand{\AD}[1]{{\begin{tabular}{@{}c@{}}#1\end{tabular}}}
\renewcommand{\arraystretch}{1.3}
\begin{tabular}{|c|c|c|c|c|}
\hline ${\rm Squared\ length\ } N$ & $0$ & $2$ & $4$ & $6$\\
\hline ${\rm card}\big\{{\bf u}\in E_7:\ Q({\bf u})=N\big\}$ & $1$ & $126$ & $756$ & $2072$\\
\hline
\end{tabular}

\vspace{0.3cm}
\centerline{Table 3. The distribution of ${\bf u}\in E_7$, where $Q({\bf u})\leq6$.}
%\vspace{-0.5cm}
\end{table}

\noindent
By enumerating and classifying all of them, we have the following table.
\begin{table}[ht]
\newcommand{\AD}[1]{{\begin{tabular}{@{}c@{}}#1\end{tabular}}}
\renewcommand{\arraystretch}{1.3}
\begin{tabular}{|c|c|c|c|c|}
\hline ${\rm Class\ minimum\ } N$ & $0$ & $2$ & $4$ & $6$\\
\hline ${\rm card}\{\mathcal{B}: \mu(\mathcal{B})=N\}$ & $1$ & $63$ & $63$ & $1$\\
\hline
\end{tabular}

\vspace{0.3cm}
\centerline{Table 4. The classification of all classes $\mathcal{B}\in E_7/2E_7$.}
%\vspace{-0.5cm}
\end{table}

\noindent
In particular, we denote the unique class $\mathcal{B}$ which satisfies $\mu(\mathcal{B})=6$ by $\mathcal{B}_6$. For each class $\mathcal{B}\in E_7/2E_7$ with $\mu(\mathcal{B})=4$, one can verify that $S(\mathcal{B})$ consists of six pairs of vectors $\{\pm{\bf u}_1,\ldots,\pm{\bf u}_6\}$ such that
$$\{{\bf u}_1,\ldots,{\bf u}_6\}$$
are six pairwise orthogonal vectors of squared length four. Furthermore, one can verify that there exists a unique pair of lattice points $\{\pm{\bf u}\}\subset{\rm Min}(E_7)$ such that ${\bf u}$ is orthogonal to the six-dimensional subspace generated by $S(\mathcal{B})$ and
$$\mathcal{B}+[{\bf u}]_{E_7}=\mathcal{B}_6.$$
For more details about the properties of $E_7/2E_7$, we refer to \cite{Gr01, Ma02}.

\bigskip
Define
$$E_6=\mathbb{Z}{\bf b}_1+\ldots+\mathbb{Z}{\bf b}_6,$$
where
$${\bf b}_1={\bf e}_1-{\bf e}_2,\ {\bf b}_2={\bf e}_2-{\bf e}_3,\ {\bf b}_3={\bf e}_3-{\bf e}_4,\ {\bf b}_4={\bf e}_4-{\bf e}_5,\ {\bf b}_5={\bf e}_4+{\bf e}_5$$
and
$${\bf b}_6=\mbox{$\frac{1}{2}$}{\bf e}_1+\mbox{$\frac{1}{2}$}{\bf e}_2+\mbox{$\frac{1}{2}$}{\bf e}_3+\mbox{$\frac{1}{2}$}{\bf e}_4+\mbox{$\frac{1}{2}$}{\bf e}_5+\mbox{$\frac{\sqrt3}{2}$}{\bf e}_6.$$
We have 
$$m(E_6)=2,\quad {\rm det}(E_6)=\sqrt3,\quad R(E_6)^2=\mbox{$\frac{4}{3}$},\quad s(E_6)=36,\eqno(3.5)$$
see \cite[p.126]{Co01}. By Lemma 2.2, we have $E_6$ is saturated in $L$. For every six-dimensional lattice $\Lambda$ with $m(\Lambda)=2$, we have
$${\rm det}(\Lambda)\geq\sqrt3,\eqno(3.6)$$
and the equality holds if and only if $\Lambda$ is equivalent to $E_6$, see \cite[p.40]{Zo02}.

By \cite[p.123]{Co01}, we have the following table.
\begin{table}[ht]
\newcommand{\AD}[1]{{\begin{tabular}{@{}c@{}}#1\end{tabular}}}
\renewcommand{\arraystretch}{1.3}
\begin{tabular}{|c|c|c|c|}
\hline ${\rm Squared\ length\ } N$ & $0$ & $2$ & $4$\\
\hline ${\rm card}\big\{{\bf u}\in E_6:\ Q({\bf u})=N\big\}$ & $1$ & $72$ & $270$\\
\hline
\end{tabular}

\vspace{0.3cm}
\centerline{Table 5. The distribution of ${\bf u}\in E_6$, where $Q({\bf u})\leq4$.}
%\vspace{-0.5cm}
\end{table}

\noindent
By enumerating and classifying all of them, we have the following table.
\begin{table}[ht]
\newcommand{\AD}[1]{{\begin{tabular}{@{}c@{}}#1\end{tabular}}}
\renewcommand{\arraystretch}{1.3}
\begin{tabular}{|c|c|c|c|}
\hline ${\rm Class\ minimum\ } N$ & $0$ & $2$ & $4$\\
\hline ${\rm card}\{\mathcal{B}: \mu(\mathcal{B})=N\}$ & $1$ & $36$ & $27$\\
\hline
\end{tabular}

\vspace{0.3cm}
\centerline{Table 6. The classification of all classes $\mathcal{B}\in E_6/2E_6$.}
%\vspace{-0.5cm}
\end{table}

\noindent
For each class $\mathcal{B}\in E_6/2E_6$ with $\mu(\mathcal{B})=4$, one can verify that $S(\mathcal{B})$ consists of five pairs of vectors $\{\pm{\bf u}_1,\ldots,\pm{\bf u}_5\}$ such that
$$\{{\bf u}_1,\ldots,{\bf u}_5\}$$
are five pairwise orthogonal vectors of squared length four. Furthermore, one can verify that there exists a unique pair of lattice points $\{\pm{\bf u}^*\}\subset{\rm Min}(E_6^*)$ such that ${\bf u}^*$ is orthogonal to the five-dimensional subspace generated by $S(\mathcal{B})$, where 
$$E_6^*=\{{\bf u}^*\in V_{E_6}:\ \langle{\bf u},{\bf u}^*\rangle\in\mathbb{Z},\ {\bf u}\in E_6\}$$
is the dual lattice of $E_6$. We have
$$m(E_6^*)=\mbox{$\frac{4}{3}$},\eqno(3.7)$$
see \cite[p.127]{Co01}. For each point ${\bf u}^*\in{\rm Min}(E_6^*)$ and real number $-1<t<1$, by \cite[Sections 5 and 7]{Du02}, we have
$$t{\bf u}^*\in{\rm int}\big({\rm Vor}(E_6)\big).\eqno(3.8)$$
For more details about the properties of $E_6/2E_6$ and $E_6^*$, we refer to \cite{Du02, Ma02}.

Define
$$\Lambda_9=E_8+\mathbb{Z}{\bf u},\qquad \Lambda_{10}=E_8+\mathbb{Z}{\bf u}+\mathbb{Z}{\bf v},$$
where
$${\bf u}={\bf e}_1+{\bf e}_9,\qquad {\bf v}=\mbox{$\frac{1}{2}$}{\bf e}_1+\mbox{$\frac{1}{2}$}{\bf e}_2+\mbox{$\frac{1}{2}$}{\bf e}_3+\mbox{$\frac{1}{2}$}{\bf e}_4+\mbox{$\frac{1}{2}$}{\bf e}_9+\mbox{$\frac{\sqrt3}{2}$}{\bf e}_{10}.$$
Normally, we call $\Lambda_9$ and $\Lambda_{10}$ the {\it laminated lattices} (see \cite[p.157]{Co01}). We have
$$m(\Lambda_9)=2,\quad {\rm det}(\Lambda_9)=1,\quad R(\Lambda_9)^2=\mbox{$\frac{5}{4}$},\quad s(\Lambda_9)=136\eqno(3.9)$$
and
$$m(\Lambda_{10})=2,\quad {\rm det}(\Lambda_{10})=\mbox{$\frac{\sqrt3}{2}$},\quad R(\Lambda_{10})^2=\mbox{$\frac{4}{3}$},\quad s(\Lambda_{10})=168,\eqno(3.10)$$
see \cite[p.158, p.174]{Co01}. For every nine-dimensional lattice $\Lambda$ with $m(\Lambda)=2$, we have
$${\rm det}(\Lambda)\geq1,\eqno(3.11)$$
and the equality holds if and only if $\Lambda$ is equivalent to the laminated lattice $\Lambda_9$, see \cite{Du01}.

\bigskip
\noindent
{\Large\bf 3.2. $L$ contains $E_8$}

\medskip
In this subsection, we assume $K=E_8\subset L$. By Lemma 2.2 and (3.1), we have
$$m(P_K)\geq2-R(K)^2=1\eqno(3.12)$$

\medskip
\noindent
{\bf Lemma 3.1.} {\it Suppose there exist two projected points ${\bf p}_1,{\bf p}_2\in P_K\setminus\{{\bf o}\}$ such that ${\bf p}_1\neq\pm{\bf p}_2$, $[{\bf p}_1]_{P_K}=[{\bf p}_2]_{P_K}$ and
$$F_{{\bf p}_1},\ F_{{\bf p}_2}\neq\emptyset,$$
then we have
$$c_{\scriptscriptstyle [{\bf p}_1]_{P_K}}=2.$$}
\begin{proof}
Since $\frac{1}{2}({\bf p}_1\pm{\bf p}_2)\in P_K\setminus\{{\bf o}\}$, by (3.12), we have
$$Q(\mbox{$\frac{{\bf p}_1\pm{\bf p}_2}{2}$})\geq m(P_K)\geq1.$$
On the other hand, since $F_{{\bf p}_1}, F_{{\bf p}_2}\neq\emptyset$, we have 
$$Q({\bf p}_1),\ Q({\bf p}_2)\leq2,$$
which yields
$$Q(\mbox{$\frac{{\bf p}_1+{\bf p}_2}{2}$})+Q(\mbox{$\frac{{\bf p}_1-{\bf p}_2}{2}$})=\mbox{$\frac{1}{2}$}\big(Q({\bf p}_1)+Q({\bf p}_2)\big)\leq2.$$
Therefore, we have
$$Q(\mbox{$\frac{{\bf p}_1+{\bf p}_2}{2}$})=Q(\mbox{$\frac{{\bf p}_1-{\bf p}_2}{2}$})=1$$
and
$$Q({\bf p}_1)=Q({\bf p}_2)=2.$$
Thus, we have
$$F_{{\bf p}_1}=\{{\bf p}_1\},\qquad F_{{\bf p}_2}=\{{\bf p}_2\}\eqno(3.13)$$
and
$$\langle{\bf p}_1,{\bf p}_2\rangle=\mbox{$\frac{1}{2}$}\big(Q({\bf p}_1+{\bf p}_2)-Q({\bf p}_1)-Q({\bf p}_2)\big)=0.$$

If there exists another projected point ${\bf p}_3\in[{\bf p}_1]_{P_K}$ such that
$${\bf p}_3\neq\pm{\bf p}_1,\ \pm{\bf p}_2,\qquad F_{{\bf p}_3}\neq\emptyset,$$
then by the same deduction, we have
$$\langle{\bf p}_i,{\bf p}_j\rangle=0,\qquad \{i,j\}\subset\{1,2,3\},$$
which contradicts ${\rm dim}(P_K)=2$. Therefore, we have
$$\{{\bf p}\in[{\bf p}_1]_{P_K}:\ F_{\bf p}\neq\emptyset\}=\{\pm{\bf p}_1,\pm{\bf p}_2\}.$$
Combining with (3.13), we have
$$c_{\scriptscriptstyle [{\bf p}_1]_{P_K}}=f({\bf p}_1)+f({\bf p}_2)=2.$$
Lemma 3.1 is proved.
\end{proof}

\medskip
\noindent
{\bf Lemma 3.2.} {\it For a projected point ${\bf p}\in P_K\setminus\{{\bf o}\}$ such that $F_{\bf p}\neq\emptyset$, we have
$$f({\bf p})\leq16,$$
and the equality holds if and only if $m(P_K)=1$, $Q({\bf p})=1$ and
$$F_{\bf p}=\{\pm{\bf x}_1+{\bf p},\ldots,\pm{\bf x}_8+{\bf p}\},$$
where $\{{\bf x}_1,\ldots,{\bf x}_8\}$ are eight pairwise orthogonal vectors in $V_K$ and
$$Q({\bf x}_1)=\ldots=Q({\bf x}_8)=1.$$}
\begin{proof}
Assume $f({\bf p})\geq2.$ For arbitrary two different lattice points ${\bf u},{\bf v}\in F_{\bf p}$, we have
$${\bf u}_{||}-{\bf v}_{||}={\bf u}-{\bf v}\in(L\cap V_K)\setminus\{{\bf o}\}=K\setminus\{{\bf o}\},\eqno(3.14)$$
which yields
$$Q({\bf u}_{||}-{\bf v}_{||})\geq m(K)=2.\eqno(3.15)$$
On the other hand, by (3.12), we have
$$Q({\bf u}_{||}),\ Q({\bf v}_{||})=2-Q({\bf p})\leq2-m(P_K)\leq1.$$
Thus, we have
$$Q({\bf u}_{||}-{\bf v}_{||})\leq Q({\bf u}_{||})+Q({\bf v}_{||})+2\sqrt{Q({\bf u}_{||})Q({\bf v}_{||})}\leq4,\eqno(3.16)$$
and the equality holds if and only if
$${\bf v}_{||}=-{\bf u}_{||},\quad m(P_K)=1,\quad Q({\bf p})=1.\eqno(3.17)$$
Combining (3.14), (3.15), (3.16) with Table 2, we have
$$Q({\bf u}_{||}-{\bf v}_{||})=2\ {\rm or}\ 4.\eqno(3.18)$$

If for arbitrary two different lattice points ${\bf u},{\bf v}\in F_{\bf p}$, we have
$$Q({\bf u}_{||}-{\bf v}_{||})=2,$$
then by ${\bf u}_{||},{\bf v}_{||}\in V_K$ and $V_K$ is an eight-dimensional space, we have
$$f({\bf p})\leq8+1=9.$$

If there exist two lattice points ${\bf u},{\bf v}\in F_{\bf p}$ such that
$$Q({\bf u}_{||}-{\bf v}_{||})=4,$$
then by (3.16) and (3.17), we have
$${\bf v}_{||}=-{\bf u}_{||},\quad m(P_K)=1,\quad Q({\bf p})=1.$$
Therefore, for an arbitrary lattice point ${\bf u}'\in F_{\bf p}\setminus\{{\bf u},{\bf v}\}$, we have
$$Q\big(({\bf u}')_{||}\big)=Q({\bf u}_{||})=2-Q({\bf p})=1.$$
Since $({\bf u}')_{||}\neq-{\bf u}_{||}$, by (3.16), (3.17) and (3.18), we have
$$Q\big(({\bf u}')_{||}-{\bf u}_{||}\big)=2,$$
which yields
$$\langle({\bf u}')_{||},{\bf u}_{||}\rangle=0.$$

Since $V_K$ is an eight-dimensional space, we have
$$f({\bf p})\leq2\times8=16,$$
and the equality holds if and only if $m(P_K)=1$, $Q({\bf p})=1$ and
$$F_{\bf p}=\{\pm{\bf x}_1+{\bf p},\ldots,\pm{\bf x}_8+{\bf p}\},$$
where $\{{\bf x}_1,\ldots,{\bf x}_8\}$ are eight pairwise orthogonal vectors in $V_K$ and
$$Q({\bf x}_1)=\ldots=Q({\bf x}_8)=1.$$

As a conclusion, Lemma 3.2 is proved.
\end{proof}

\medskip
\noindent
{\bf Lemma 3.3.} {\it If $L$ contains $E_8$, then
$$s(L)\leq168,$$
and the equality holds if and only if the lattice $L$ is equivalent to the laminated lattice $\Lambda_{10}$.}
\begin{proof}
Denote $K=E_8\subset L$. By (2.10), (3.1), Lemma 3.1 and Lemma 3.2, we have
$$s(L)\leq120+(2^2-1)\cdot16=168.$$

Assume the equality holds, then by Lemma 3.1 and Lemma 3.2, for the three classes $\{\mathcal{B}_1,\mathcal{B}_2,\mathcal{B}_3\}=(P_K/2P_K)\setminus\{{\bf o}\}$, there exist three projected points ${\bf p}_1\in\mathcal{B}_1$, ${\bf p}_2\in\mathcal{B}_2$ and ${\bf p}_3\in\mathcal{B}_3$ such that
$$Q({\bf p}_1)=Q({\bf p}_2)=Q({\bf p}_3)=1$$
and
$$m(P_K)=1.$$
It is well known that a two-dimensional lattice $\Lambda$ with $m(\Lambda)=1$ and $s(\Lambda)=3$ is equivalent to the lattice
$$A_2=\{\mathbb{Z}(1,0)+\mathbb{Z}(\mbox{$\frac{1}{2}$},\mbox{$\frac{\sqrt3}{2}$})\}.$$
Therefore, combining with ${\rm dim}(P_K)=2$, we have
$$P_K=\mathbb{Z}{\bf p}_1+\mathbb{Z}{\bf p}_2\eqno(3.19)$$
and we can assume
$${\bf p}_1={\bf e}_9,\qquad {\bf p}_2=\mbox{$\frac{1}{2}$}{\bf e}_9+\mbox{$\frac{\sqrt3}{2}$}{\bf e}_{10},\eqno(3.20)$$
without loss of generality. Furthermore, by Lemma 3.2, we can assume
$$F_{{\bf p}_1}=\{\pm{\bf x}_1+{\bf p}_1,\ldots,\pm{\bf x}_8+{\bf p}_1\},$$
where $\{{\bf x}_1,\ldots,{\bf x}_8\}$ are eight vectors in $V_K$ such that
$$\langle{\bf x}_i,{\bf x}_j\rangle=0,\qquad \{i,j\}\subset\{1,\ldots,8\}\eqno(3.21)$$
and
$$Q({\bf x}_1)=\ldots=Q({\bf x}_8)=1.\eqno(3.22)$$
Since $V_K$ is an eight-dimensional space, $\{{\bf x}_1,\ldots,{\bf x}_8\}$ can generate the space $V_K$.

It is clear that
$$2{\bf x}_i=({\bf x}_i+{\bf p}_1)-(-{\bf x}_i+{\bf p}_1)\in(L\cap V_K)\setminus\{{\bf o}\}=K\setminus\{{\bf o}\},\qquad 1\leq i\leq8\eqno(3.23)$$
and
$${\bf x}_i\pm{\bf x}_j=({\bf x}_i+{\bf p}_1)-(\mp{\bf x}_j+{\bf p}_1)\in(L\cap V_K)\setminus\{{\bf o}\}=K\setminus\{{\bf o}\},\qquad \{i,j\}\subset\{1,\ldots,8\}.$$
Furthermore, by (3.21) and (3.22), we have
$$Q({\bf x}_i\pm{\bf x}_j)=2,$$
which yields
$${\bf x}_i\pm{\bf x}_j\in{\rm Min}(K),\qquad \{i,j\}\subset\{1,\ldots,8\}.\eqno(3.24)$$

By (3.1), we have
$$2\cdot\binom{8}{2}=56<s(K).$$
Thus, we can choose a lattice point ${\bf k}\in{\rm Min}(K)\setminus\{\pm{\bf x}_i\pm{\bf x}_j\}$. Assume
$${\bf k}=k'_1{\bf x}_1+\ldots+k'_8{\bf x}_8.$$
By (3.21) and (3.22), we have
$$Q({\bf k})=k_{1}'^2+\ldots+k_{8}'^2=2.\eqno(3.25)$$
Since for each number $i\in\{1,\ldots,8\}$, we have
$$\pi_K(\pm{\bf x}_i+{\bf p}_1-{\bf k})={\bf p}_1,$$
if $\pm{\bf x}_i+{\bf p}_1-{\bf k}\in{\rm Min}(L)$, then we have
$$\pm{\bf x}_i+{\bf p}_1-{\bf k}\in F_{{\bf p}_1},$$
which yields
$${\bf k}\in\{\pm{\bf x}_i\pm{\bf x}_j\},$$
a contradiction. Therefore, we have
$$Q(\pm{\bf x}_i+{\bf p}_1-{\bf k})>2.$$
By expanding, we have
$$Q(\pm{\bf x}_i+{\bf p}_1)+Q({\bf k})-2\cdot\langle\pm{\bf x}_i+{\bf p}_1,{\bf k}\rangle>2,$$
which yields
$$|k'_i|<1,\qquad 1\leq i\leq8.\eqno(3.26)$$

By (3.23) and the definition of $K$, we have
$$2k'_i=\langle{\bf k},2{\bf x}_i\rangle\in\mathbb{Z}.$$
Combining with (3.25) and (3.26), we have
$$|k'_i|=\mbox{$\frac{1}{2}$},\qquad 1\leq i\leq8.$$
Without loss of generality, we assume
$${\bf k}=\mbox{$\frac{1}{2}$}{\bf x}_1+\ldots+\mbox{$\frac{1}{2}$}{\bf x}_8.$$
Combining with (3.21), (3.22), (3.25) and the definition of $K$, the lattice points $\{\pm{\bf x}_i\pm{\bf x}_j,{\bf k}\}$ can generate $K$. Therefore, we can assume
$$\{{\bf x}_1,\ldots,{\bf x}_8\}=\{{\bf e}_1,\ldots,{\bf e}_8\}$$
without loss of generality. In other words, we assume
$$F_{{\bf p}_1}=\{\pm{\bf e}_1+{\bf p}_1,\ldots,\pm{\bf e}_8+{\bf p}_1\}.\eqno(3.27)$$

Choose a lattice point ${\bf y}+{\bf p}_2\in F_{{\bf p}_2}$. Assume ${\bf y}=y_1{\bf e}_1+\ldots+y_8{\bf e}_8$. By Lemma 3.2, we have
$$-{\bf y}+{\bf p}_2\in F_{{\bf p}_2},$$
which yields
$$2{\bf y}=({\bf y}+{\bf p}_2)-(-{\bf y}+{\bf p}_2)\in(L\cap V_K)\setminus\{{\bf o}\}=K\setminus\{{\bf o}\}.$$
Thus, by the definition of $K$, we have
$$2y_i\in\mathbb{Z},\qquad 1\leq i\leq8$$
or
$$2y_i\in\mathbb{Z}+\mbox{$\frac{1}{2}$},\qquad 1\leq i\leq8.$$
By (3.20) and (3.27), we have
\begin{eqnarray*}
2\leq Q\big({\bf y}+{\bf p}_2-(\pm{\bf e}_i+{\bf p}_1)\big)\hspace{-0.2cm} &= \hspace{-0.2cm}
&2+2-2(\pm y_i+\mbox{$\frac{1}{2}$})\\
\hspace{-0.2cm} &= \hspace{-0.2cm}&3\mp2y_i,
\end{eqnarray*}
which yields
$$|y_i|\leq\mbox{$\frac{1}{2}$},\qquad 1\leq i\leq8.\eqno(3.28)$$

If
$$2y_i\in\mathbb{Z},\qquad 1\leq i\leq8,$$
then by (3.28), we have
$$|y_i|=\mbox{$\frac{1}{4}$},\qquad 1\leq i\leq8,$$
which yields
$$Q({\bf y})=8\cdot(\mbox{$\frac{1}{4}$})^2=\mbox{$\frac{1}{2}$},$$
a contradiction. 
\noindent
If
$$2y_i\in\mathbb{Z}+\mbox{$\frac{1}{2}$},\qquad 1\leq i\leq8,$$
then by (3.28), we have
$$|y_i|=0\ {\rm or}\ \mbox{$\frac{1}{2}$},\qquad 1\leq i\leq8.$$
Combining with $Q({\bf y})=1$, there are exactly four of $|y_i|$ equal to $\frac{1}{2}$ and four of $|y_i|$ equal to $0$. Without loss of generality, we assume
$${\bf y}=\mbox{$\frac{1}{2}$}{\bf e}_1+\mbox{$\frac{1}{2}$}{\bf e}_2+\mbox{$\frac{1}{2}$}{\bf e}_3+\mbox{$\frac{1}{2}$}{\bf e}_4.$$

Define
\begin{eqnarray*}
& &{\bf u}={\bf e}_1+{\bf p}_1={\bf e}_1+{\bf e}_9,\\
& &{\bf v}={\bf y}+{\bf p}_2=\mbox{$\frac{1}{2}$}{\bf e}_1+\mbox{$\frac{1}{2}$}{\bf e}_2+\mbox{$\frac{1}{2}$}{\bf e}_3+\mbox{$\frac{1}{2}$}{\bf e}_4+\mbox{$\frac{1}{2}$}{\bf e}_9+\mbox{$\frac{\sqrt3}{2}$}{\bf e}_{10}.
\end{eqnarray*}
We have ${\bf u}\in F_{{\bf p}_1}$, ${\bf v}\in F_{{\bf p}_2}$. Combining with (3.19), we have
$$L=K+\mathbb{Z}{\bf u}+\mathbb{Z}{\bf v},$$
which is the definition of the laminated lattice $\Lambda_{10}$. On the other hand, by (3.10), we have
$$s(\Lambda_{10})=168.$$

As a conclusion, Lemma 3.3 is proved.
\end{proof}

\bigskip
\noindent
{\Large\bf 3.3. $L$ contains $E_7$ and $L$ does not contain $E_8$}

\medskip
In this subsection, we assume $K=E_7\subset L$ and $L$ does not contain $E_8$.

If $m(P_K)\leq\frac{1}{2}$, then there exists a projected point ${\bf p}\in P_K\setminus\{{\bf o}\}$ such that 
$$Q({\bf p})=m(P_K)\leq\mbox{$\frac{1}{2}$}.$$ 
Choose a lattice point ${\bf u}\in L$ such that $\pi_{\scriptscriptstyle K}({\bf u})={\bf p}$. Clearly, we have
$$K+\mathbb{Z}{\bf u}\subset L$$
is an eight-dimensional sublattice of $L$ with $m(K+\mathbb{Z}{\bf u})=2$. Thus, by (3.2), we have
$${\rm det}(K+\mathbb{Z}{\bf u})>1.$$
However, by (3.3), we have
$${\rm det}(K+\mathbb{Z}{\bf u})^2={\rm det}(K)^2\cdot Q({\bf p})\leq1,$$
which is a contradiction. Therefore, we have 
$$m(P_K)>\mbox{$\frac{1}{2}$}.\eqno(3.29)$$ 

\medskip
\noindent
{\bf Lemma 3.4.} {\it For a projected point ${\bf p}\in P_K\setminus\{{\bf o}\}$ such that $F_{\bf p}\neq\emptyset$, if there exist two lattice points ${\bf u}\in F_{\bf p}$, ${\bf u}'\in{\rm Min}(K)$ and a real number $t$ such that
$${\bf u}=t{\bf u}'+{\bf p},$$
then we have
$$f({\bf p})\leq2,$$
and equality holds if and only if 
$$F_{\bf p}=\big\{\mbox{$\frac{1}{2}$}{\bf u}'+{\bf p},-\mbox{$\frac{1}{2}$}{\bf u}'+{\bf p}\big\}.$$}
\begin{proof}
Clearly, we have $\pi_{\scriptscriptstyle K}({\bf u})={\bf p}$ and ${\bf u}_{||}=t{\bf u}'$. Since $\pi_{\scriptscriptstyle K}({\bf u}\pm{\bf u}')={\bf p}\neq{\bf o}$, we have
$$Q({\bf u}\pm{\bf u}')-Q({\bf u})\geq0.$$
On the other hand, we have
$$Q({\bf u}\pm{\bf u}')-Q({\bf u})=Q({\bf u}')\pm2\langle{\bf u},{\bf u}'\rangle=2\pm4t.$$
Therefore, we have
$$|t|\leq\mbox{$\frac{1}{2}$}.$$

If there exists another lattice point ${\bf v}\in F_{\bf p}\setminus\{{\bf u}\}$, then we have
$$Q({\bf v}_{||})=Q({\bf u}_{||})=2t^2.$$
Thus, by expanding, we have
\begin{eqnarray*}
2\leq Q({\bf u}-{\bf v})=Q({\bf u}_{||}-{\bf v}_{||})\hspace{-0.2cm} &\leq \hspace{-0.2cm}
&Q({\bf u}_{||})+Q({\bf v}_{||})+2\mbox{$\sqrt{Q({\bf u}_{||})Q({\bf v}_{||})}$}\\
\hspace{-0.2cm} &= \hspace{-0.2cm}&2t^2+2t^2+4t^2\\
\hspace{-0.2cm} &\leq \hspace{-0.2cm}&2,
\end{eqnarray*}
which yields
$$|t|=\mbox{$\frac{1}{2}$},\qquad {\bf v}_{||}=-{\bf u}_{||}=-t{\bf u}'.$$

As a conclusion, we have
$$f({\bf p})\leq2,$$
and the equality holds if and only if
$$F_{\bf p}=\big\{\mbox{$\frac{1}{2}$}{\bf u}'+{\bf p},-\mbox{$\frac{1}{2}$}{\bf u}'+{\bf p}\big\}.$$
Lemma 3.4 is proved.
\end{proof}

\medskip
\noindent
{\bf Lemma 3.5.} {\it For two lattice points ${\bf u},{\bf v}\in{\rm Min}(L)$ such that $\pi_{\scriptscriptstyle K}({\bf u})={\bf p}$ and $\pi_{\scriptscriptstyle K}({\bf v})={\bf q}$, if
$${\bf p}\neq\pm{\bf q},\quad [{\bf p}]_{P_K}=[{\bf q}]_{P_K},$$
then we have
$$\alpha({\bf u})+\alpha({\bf v})=\mathcal{B}_6$$
or
$$\mu\big(\alpha({\bf u})+\alpha({\bf v})\big)=4.$$
Furthermore, if $\mu\big(\alpha({\bf u})+\alpha({\bf v})\big)=4$, then there exist a lattice point ${\bf u}'\in{\rm Min}(K)$ and two real numbers $t_1,t_2$ such that ${\bf u}'$ is orthogonal to the six-dimensional subspace generated by $S\big(\alpha({\bf u})+\alpha({\bf v})\big)$ and
$${\bf u}=t_1{\bf u}'+{\bf p},\qquad {\bf v}=t_2{\bf u}'+{\bf q}.$$}
\begin{proof}
By Lemma 2.4, we have
$$\mu\big(\alpha({\bf u})+\alpha({\bf v})\big)\geq4.$$
Combining with Table 4, we have
$$\alpha({\bf u})+\alpha({\bf v})=\mathcal{B}_6$$
or
$$\mu\big(\alpha({\bf u})+\alpha({\bf v})\big)=4.$$

If $\mu\big(\alpha({\bf u})+\alpha({\bf v})\big)=4$, then there exists a lattice point ${\bf u}'\in{\rm Min}(K)$ such that ${\bf u}'$ is orthogonal to the six-dimensional subspace generated by $S\big(\alpha({\bf u})+\alpha({\bf v})\big)$. On the other hand, by Lemma 2.4, for each lattice point ${\bf k}\in S\big(\alpha({\bf u})+\alpha({\bf v})\big)$, we have
$$\langle{\bf u},{\bf k}\rangle=\langle{\bf v},{\bf k}\rangle=0,$$
which yields
$$\langle{\bf u}_{||},{\bf k}\rangle=\langle{\bf v}_{||},{\bf k}\rangle=0.$$
Therefore, ${\bf u}_{||}$ and ${\bf v}_{||}$ are also orthogonal to the six-dimensional subspace generated by $S\big(\alpha({\bf u})+\alpha({\bf v})\big)$. Since all three vectors ${\bf u}',{\bf u}_{||},{\bf v}_{||}\in V_K$ and $V_K$ is a seven-dimensional subspace which contains $S\big(\alpha({\bf u})+\alpha({\bf v})\big)$, there exist two real numbers $t_1$ and $t_2$ such that
$${\bf u}_{||}=t_1{\bf u}',\qquad {\bf v}_{||}=t_2{\bf u}',$$
which yields
$${\bf u}=t_1{\bf u}'+{\bf p},\qquad {\bf v}=t_2{\bf u}'+{\bf q}.$$

As a conclusion, Lemma 3.5 is proved.
\end{proof}

\medskip
\noindent
{\bf Lemma 3.6.} {\it For a class $\mathcal{B}\in(P_K/2P_K)\setminus\{{\bf o}\}$, if there exists a projected point ${\bf p}\in \mathcal{B}$ such that 
$$f({\bf p})\geq3,$$ 
then we have
$$c_{\scriptscriptstyle \mathcal{B}}=f({\bf p}).$$}
\begin{proof}
Suppose there exists a lattice point ${\bf v}\in{\rm Min}(L)$ such that $\pi_{\scriptscriptstyle K}({\bf v})\in\mathcal{B}\setminus\{\pm{\bf p}\}$. By $f({\bf p})\geq3$, (2.13) and Lemma 3.5, there exists a lattice point ${\bf u}\in F_{\bf p}$ such that
$$\mu\big(\alpha({\bf u})+\alpha({\bf v})\big)=4.$$
By Lemma 3.5, there exist a lattice point ${\bf u}'\in{\rm Min}(K)$ and a real number $t$ such that
$${\bf u}=t{\bf u}'+{\bf p}.$$
By Lemma 3.4, we have
$$f({\bf p})\leq2,$$
which contradicts $f({\bf p})\geq3$. 

Therefore, for all the projected points ${\bf q}\in\mathcal{B}\setminus\{\pm{\bf p}\}$, we have
$$F_{\bf q}=\emptyset.$$
Thus, we have
$$c_{\scriptscriptstyle \mathcal{B}}=f({\bf p}).$$
Lemma 3.6 is proved.
\end{proof}

\medskip
\noindent
{\bf Lemma 3.7.} {\it For a class $\mathcal{B}\in(P_K/2P_K)\setminus\{{\bf o}\}$, if there exists a projected point ${\bf p}\in \mathcal{B}$ such that 
$$f({\bf p})=2,$$ 
then we have
$$c_{\scriptscriptstyle \mathcal{B}}\leq4.$$}
\begin{proof}
Let $F_{\bf p}=\{{\bf u}_1,{\bf u}_2\}$. If $c_{\scriptscriptstyle \mathcal{B}}=f({\bf p})$, then clearly we have
$$c_{\scriptscriptstyle \mathcal{B}}\leq4.$$
Otherwise, assume there exists a lattice point ${\bf v}\in{\rm Min}(L)$ such that $\pi_{\scriptscriptstyle K}({\bf v})\in\mathcal{B}\setminus\{\pm{\bf p}\}$. By (2.13) and Lemma 3.5, at least one of $\mu\big(\alpha({\bf u}_1)+\alpha({\bf v})\big)$ and $\mu\big(\alpha({\bf u}_2)+\alpha({\bf v})\big)$ is equal to four. 

Suppose $\mu\big(\alpha({\bf u}_1)+\alpha({\bf v})\big)=4$, without loss of generality. By Lemma 3.5, there exist a lattice point ${\bf u}'\in{\rm Min}(K)$ and a real number $t$ such that ${\bf u}'$ is orthogonal to the six-dimensional subspace generated by $S\big(\alpha({\bf u}_1)+\alpha({\bf v})\big)$ and
$${\bf u}_1=t{\bf u}'+{\bf p}.$$
Combining with Lemma 3.4, we have
$$F_{\bf p}=\{{\bf u}_1,{\bf u}_2\}=\big\{\mbox{$\frac{1}{2}$}{\bf u}'+{\bf p},-\mbox{$\frac{1}{2}$}{\bf u}'+{\bf p}\big\}.\eqno(3.30)$$

If $\mu\big(\alpha({\bf u}_2)+\alpha({\bf v})\big)=4$, then by Lemma 3.5 and (3.30), the lattice point ${\bf u}'\in{\rm Min}(K)$ is also orthogonal to the six-dimensional subspace generated by $S\big(\alpha({\bf u}_2)+\alpha({\bf v})\big)$. Since ${\bf u}'\in V_K$ and $V_K$ is a seven-dimensional subspace which contains $S\big(\alpha({\bf u}_1)+\alpha({\bf v})\big)$ and $S\big(\alpha({\bf u}_2)+\alpha({\bf v})\big)$, we have
$$S\big(\alpha({\bf u}_1)+\alpha({\bf v})\big)=S\big(\alpha({\bf u}_2)+\alpha({\bf v})\big),$$
which yields
$$\alpha({\bf u}_1)+\alpha({\bf v})=\alpha({\bf u}_2)+\alpha({\bf v}).$$
However, by (2.13), we have
$$\alpha({\bf u}_1)\neq\alpha({\bf u}_2),$$
a contradiction. Therefore, by Lemma 3.5, we have
$$\alpha({\bf u}_2)+\alpha({\bf v})=\mathcal{B}_6.$$

As a conclusion, if there exists a lattice point ${\bf v}\in{\rm Min}(L)$ such that $\pi_{\scriptscriptstyle K}({\bf v})\in\mathcal{B}\setminus\{\pm{\bf p}\}$, then we have
$$\alpha({\bf v})\in\{\alpha({\bf u}_1)+\mathcal{B}_6,\ \alpha({\bf u}_2)+\mathcal{B}_6\}.$$
Combining with (2.13) and Remark 2.3, we have
$$c_{\scriptscriptstyle \mathcal{B}}-f({\bf p})\leq2,$$
which yields
$$c_{\scriptscriptstyle \mathcal{B}}\leq4.$$
Lemma 3.7 is proved.
\end{proof}

\medskip
\noindent
{\bf Lemma 3.8.} {\it For a class $\mathcal{B}\in(P_K/2P_K)\setminus\{{\bf o}\}$, if for every projected points ${\bf p}\in\mathcal{B}$ such that $F_{\bf p}\neq\emptyset$, we have
$$f({\bf p})=1,$$
then
$$c_{\scriptscriptstyle \mathcal{B}}\leq3.$$}
\begin{proof}
Suppose
$$\{{\bf p}\in\mathcal{B}:\ F_{\bf p}\neq\emptyset\}=\{\pm{\bf p}_1,\ldots,\pm{\bf p}_{c_{\scriptscriptstyle \mathcal{B}}}\}$$
and
$$F_{{\bf p}_i}=\{{\bf u}_i\},\qquad 1\leq i\leq c_{\scriptscriptstyle \mathcal{B}}.$$
Assume $c_{\scriptscriptstyle \mathcal{B}}\geq2.$ By Lemma 3.5, for every pair of numbers $\{i,j\}\subset\{1,\ldots,c_{\scriptscriptstyle \mathcal{B}}\}$ we have
$$\alpha({\bf u}_i)+\alpha({\bf u}_j)=\mathcal{B}_6$$
or
$$\mu\big(\alpha({\bf u}_i)+\alpha({\bf u}_j)\big)=4.$$

Suppose there exists a pair of numbers $\{i,j\}\subset\{1,\ldots,c_{\scriptscriptstyle \mathcal{B}}\}$ such that
$$\alpha({\bf u}_i)+\alpha({\bf u}_j)=\mathcal{B}_6.\eqno(3.31)$$
If $c_{\scriptscriptstyle \mathcal{B}}\geq3$, then choose a number $k\in\{1,\ldots,c_{\scriptscriptstyle \mathcal{B}}\}\setminus\{i,j\}$. By Remark 2.3 and Lemma 3.5, we have
$$\mu\big(\alpha({\bf u}_k)+\alpha({\bf u}_i)\big)=4\eqno(3.32)$$
and
$$\mu\big(\alpha({\bf u}_k)+\alpha({\bf u}_j)\big)=4.\eqno(3.33)$$
However, by (3.31) and (3.32), we have
$$\mu\big(\alpha({\bf u}_k)+\alpha({\bf u}_j)\big)=\mu\big(\alpha({\bf u}_k)+\alpha({\bf u}_i)+\mathcal{B}_6\big)=2,$$
which contradicts (3.33). Therefore, we have
$$c_{\scriptscriptstyle \mathcal{B}}=2.$$

Suppose for all pairs of numbers $\{i,j\}\subset\{1,\ldots,c_{\scriptscriptstyle \mathcal{B}}\}$, we have
$$\mu\big(\alpha({\bf u}_i)+\alpha({\bf u}_j)\big)=4.$$
By Lemma 2.4, we have
$$\langle{\bf u}_i,{\bf u}_j\rangle=0,\qquad \{i,j\}\subset\{1,\ldots,c_{\scriptscriptstyle \mathcal{B}}\}.$$
If
$$({\bf u}_1)_{||}=\ldots=({\bf u}_{c_{\scriptscriptstyle \mathcal{B}}})_{||}={\bf o},$$
then we have
$$\langle{\bf p}_i,{\bf p}_j\rangle=0,\qquad \{i,j\}\subset\{1,\ldots,c_{\scriptscriptstyle \mathcal{B}}\}.$$
Combining with Lemma 2.2, we have
$$c_{\scriptscriptstyle \mathcal{B}}\leq{\rm dim}(P_K)=10-7=3.$$

Otherwise, assume $({\bf u}_1)_{||}\neq{\bf o}$. By $\mu\big(\alpha({\bf u}_1)+\alpha({\bf u}_2)\big)=4$ and Lemma 3.5, there exist a lattice point ${\bf u}'\in{\rm Min}(K)$ and two real numbers $t_1,t_2$ such that $t_1\neq0$, ${\bf u}'$ is orthogonal to the six-dimensional subspace generated by $S\big(\alpha({\bf u}_1)+\alpha({\bf u}_2)\big)$ and
$${\bf u}_1=t_1{\bf u}'+{\bf p}_1,\qquad {\bf u}_{2}=t_{2}{\bf u}'+{\bf p}_2.\eqno(3.34)$$
If $c_{\scriptscriptstyle \mathcal{B}}\geq3$, then by $\mu\big(\alpha({\bf u}_1)+\alpha({\bf u}_3)\big)=4$ and Lemma 3.5, there exists a real number $t_3$ such that
$${\bf u}_3=t_{3}{\bf u}'+{\bf p}_3$$
and the lattice point ${\bf u}'\in{\rm Min}(K)$ is orthogonal to the six-dimensional subspace generated by $S\big(\alpha({\bf u}_1)+\alpha({\bf u}_3)\big)$. Since ${\bf u}'\in V_K$ and $V_K$ is a seven-dimensional subspace which contains $S\big(\alpha({\bf u}_1)+\alpha({\bf u}_2)\big)$ and $S\big(\alpha({\bf u}_1)+\alpha({\bf u}_3)\big)$, we have
$$S\big(\alpha({\bf u}_1)+\alpha({\bf u}_2)\big)=S\big(\alpha({\bf u}_1)+\alpha({\bf u}_3)\big),$$
which yields
$$\alpha({\bf u}_1)+\alpha({\bf u}_2)=\alpha({\bf u}_1)+\alpha({\bf u}_3).$$
However, by Remark 2.3, we have
$$\alpha({\bf u}_2)\neq\alpha({\bf u}_3),$$
a contradiction. Therefore, we have
$$c_{\scriptscriptstyle \mathcal{B}}\leq2.$$

As a conclusion, Lemma 3.8 is proved.
\end{proof}

\medskip
\noindent
{\bf Lemma 3.9.} {\it If $L$ contains $E_7$ and does not contain $E_8$, then
$$s(L)\leq147.$$}
\begin{proof}
Denote $K=E_7\subset L$. For an arbitrary projected point ${\bf p}\in P_K\setminus\{{\bf o}\}$ such that $F_{\bf p}\neq\emptyset$, choose a lattice point ${\bf u}\in F_{\bf p}$. Then we have
$$K+\mathbb{Z}{\bf u}\subset L$$
is an eight-dimensional sublattice of $L$ with $m(K+\mathbb{Z}{\bf u})=2$. By (3.3), we have
$$s(K+\mathbb{Z}{\bf u})\geq s(K)+f({\bf p})=63+f({\bf p}).$$
On the other hand, since $L$ does not contain $E_8$, by the conclusion of Watson (see \cite[p.8]{Wa01}), we have
$$s(K+\mathbb{Z}{\bf u})\leq75,$$
which yields
$$f({\bf p})\leq12.$$
Combining with Lemma 3.6, Lemma 3.7 and Lemma 3.8, we have
$$c_{\scriptscriptstyle \mathcal{B}}\leq12$$
holds for all classes $\mathcal{B}\in(P_K/2P_K)\setminus\{{\bf o}\}$. Thus, by (2.10), (3.3) and (3.29), we have
$$s(L)\leq63+(2^3-1)\cdot12=147.$$
Lemma 3.9 is proved.
\end{proof}

\bigskip
\noindent
{\Large\bf 3.4. $L$ contains $E_6$ and $L$ does not contain $E_7$}

\medskip
In this subsection, we assume $K=E_6\subset L$ and $L$ does not contain $E_7$.

If $m(P_K)\leq\frac{2}{3}$, then there exists a projected point ${\bf p}\in P_K\setminus\{{\bf o}\}$ such that 
$$Q({\bf p})=m(P_K)\leq\frac{2}{3}.$$ 
Choose a lattice point ${\bf u}\in L$ such that $\pi_{\scriptscriptstyle K}({\bf u})={\bf p}$. Clearly, we have
$$K+\mathbb{Z}{\bf u}\subset L$$
is a seven-dimensional sublattice of $L$ with $m(K+\mathbb{Z}{\bf u})=2$. Thus, by (3.4), we have
$${\rm det}(K+\mathbb{Z}{\bf u})>\sqrt2.$$
However, by (3.5), we have
$${\rm det}(K+\mathbb{Z}{\bf u})^2={\rm det}(K)^2\cdot Q({\bf p})\leq2,$$
which is a contradiction. Therefore, we have 
$$m(P_K)>\mbox{$\frac{2}{3}$}.\eqno(3.35)$$ 

\medskip
\noindent
{\bf Lemma 3.10.} {\it Suppose there exist two lattice points ${\bf u},{\bf v}\in{\rm Min}(L)$ with $\pi_{\scriptscriptstyle K}({\bf u})={\bf p}$, $\pi_{\scriptscriptstyle K}({\bf v})={\bf q}$ such that
$${\bf p}\neq\pm{\bf q},\quad [{\bf p}]_{P_K}=[{\bf q}]_{P_K},$$
then we have
$$\mu\big(\alpha({\bf u})+\alpha({\bf v})\big)=4$$
and there exist a point ${\bf u}^*\in{\rm Min}(K^*)$ and two real numbers $t_1, t_2$ such that ${\bf u}^*$ is orthogonal to the five-dimensional subspace generated by $S\big(\alpha({\bf u})+\alpha({\bf v})\big)$ and
$${\bf u}=t_1{\bf u}^*+{\bf p},\qquad {\bf v}=t_2{\bf u}^*+{\bf q}.$$}
\begin{proof}
By Lemma 2.4, we have
$$\mu\big(\alpha({\bf u})+\alpha({\bf v})\big)\geq4.$$
Combining with Table 6, we have
$$\mu\big(\alpha({\bf u})+\alpha({\bf v})\big)=4.$$
Thus, there exists a point ${\bf u}^*\in{\rm Min}(K^*)$ such that ${\bf u}^*$ is orthogonal to the five-dimensional subspace generated by $S\big(\alpha({\bf u})+\alpha({\bf v})\big)$. On the other hand, by Lemma 2.4, for each lattice points ${\bf k}\in S\big(\alpha({\bf u})+\alpha({\bf v})\big)$, we have
$$\langle{\bf u},{\bf k}\rangle=\langle{\bf v},{\bf k}\rangle=0,$$
which yields
$$\langle{\bf u}_{||},{\bf k}\rangle=\langle{\bf v}_{||},{\bf k}\rangle=0.$$
Therefore, ${\bf u}_{||}$ and ${\bf v}_{||}$ are also orthogonal to the five-dimensional subspace generated by $S\big(\alpha({\bf u})+\alpha({\bf v})\big)$.

Since both ${\bf u}^*,{\bf u}_{||},{\bf v}_{||}\in V_K$ and $V_K$ is a six-dimensional subspace which contains $S\big(\alpha({\bf u})+\alpha({\bf v})\big)$, there exist two real numbers $t_1$ and $t_2$ such that
$${\bf u}_{||}=t_1{\bf u}^*,\qquad {\bf v}_{||}=t_2{\bf u}^*,$$
which yields
$${\bf u}=t_1{\bf u}^*+{\bf p},\qquad {\bf v}=t_2{\bf u}^*+{\bf q}.$$
Lemma 3.10 is proved.
\end{proof}

\medskip
\noindent
{\bf Lemma 3.11.} {\it For a class $\mathcal{B}\in(P_K/2P_K)\setminus\{{\bf o}\}$, if there exists a projected point ${\bf p}\in \mathcal{B}$ such that 
$$f({\bf p})\geq2,$$ 
then we have
$$c_{\scriptscriptstyle \mathcal{B}}=f({\bf p}).$$}
\begin{proof}
Suppose there exists a lattice point ${\bf v}\in{\rm Min}(L)$ such that $\pi_{\scriptscriptstyle K}({\bf v})\in\mathcal{B}\setminus\{\pm{\bf p}\}$. Choose a lattice point ${\bf u}\in F_{\bf p}$, then by Lemma 3.10, we have
$$\mu\big(\alpha({\bf u})+\alpha({\bf v})\big)=4$$
and there exist a point ${\bf u}^*\in{\rm Min}(K^*)$ and a real number $t$ such that ${\bf u}^*$ is orthogonal to the five-dimensional subspace generated by $S\big(\alpha({\bf u})+\alpha({\bf v})\big)$ and
$${\bf u}=t{\bf u}^*+{\bf p}.$$

If $|t|<1$, then by (3.8), we have
$$N_K({\bf u}_{||})=\{{\bf o}\}.$$
Thus, by (2.15), we have
$$f({\bf p})={\rm card}\{N_K({\bf u}_{||})\}=1,$$
which is a contradiction.

If $|t|\geq1$, then by (3.7), we have
$$Q({\bf u})=Q(t{\bf u}^*)+Q({\bf p})\geq \mbox{$\frac{4}{3}$}+Q({\bf p}),$$
which yields
$$Q({\bf p})\leq\mbox{$\frac{2}{3}$}.$$
It is clear that
$$K+\mathbb{Z}{\bf u}\subset L$$
is a seven-dimensional sublattice of $L$ with $m(K+\mathbb{Z}{\bf u})=2$. Thus, by (3.4), we have
$${\rm det}(K+\mathbb{Z}{\bf u})>\sqrt2.$$
However, by (3.5), we have
$${\rm det}(K+\mathbb{Z}{\bf u})^2={\rm det}(K)^2\cdot Q({\bf p})\leq2,$$
which is a contradiction.

Therefore, for all the projected points ${\bf q}\in\mathcal{B}\setminus\{\pm{\bf p}\}$, we have
$$F_{\bf q}=\emptyset.$$
In other words, we have
$$c_{\scriptscriptstyle \mathcal{B}}=f({\bf p}).$$
Lemma 3.11 is proved.
\end{proof}

\medskip
\noindent
{\bf Lemma 3.12.} {\it For a class $\mathcal{B}\in(P_K/2P_K)\setminus\{{\bf o}\}$, if for every projected points ${\bf p}\in \mathcal{B}$ such that $F_{\bf p}\neq\emptyset$, we have
$$f({\bf p})=1,$$ 
then
$$c_{\scriptscriptstyle \mathcal{B}}\leq4.$$}
\begin{proof}
Suppose
$$\{{\bf p}\in\mathcal{B}:\ F_{\bf p}\neq\emptyset\}=\{\pm{\bf p}_1,\ldots,\pm{\bf p}_{c_{\scriptscriptstyle \mathcal{B}}}\}$$
and
$$F_{{\bf p}_i}=\{{\bf u}_i\},\qquad 1\leq i\leq c_{\scriptscriptstyle \mathcal{B}}.$$
Assume $c_{\scriptscriptstyle \mathcal{B}}\geq2.$ By Lemma 3.10, we have
$$\mu\big(\alpha({\bf u}_i)+\alpha({\bf u}_j)\big)=4,\qquad \{i,j\}\subset\{1,\ldots,c_{\scriptscriptstyle \mathcal{B}}\}.$$
Combining with Lemma 2.4, we have
$$\langle{\bf u}_i,{\bf u}_j\rangle=0,\qquad \{i,j\}\subset\{1,\ldots,c_{\scriptscriptstyle \mathcal{B}}\}.$$
If
$$({\bf u}_1)_{||}=\ldots=({\bf u}_{c_{\scriptscriptstyle \mathcal{B}}})_{||}={\bf o},$$
then we have
$$\langle{\bf p}_i,{\bf p}_j\rangle=0,\qquad \{i,j\}\subset\{1,\ldots,c_{\scriptscriptstyle \mathcal{B}}\}.$$
Combining with Lemma 2.2, we have
$$c_{\scriptscriptstyle \mathcal{B}}\leq{\rm dim}(P_K)=10-6=4.$$

Otherwise, assume $({\bf u}_1)_{||}\neq{\bf o}$. By Lemma 3.10, there exist a point ${\bf u}^*\in{\rm Min}(K^*)$ and two real numbers $t_1,t_2$ such that $t_1\neq0$, ${\bf u}^*$ is orthogonal to the five-dimensional subspace generated by $S\big(\alpha({\bf u}_1)+\alpha({\bf u}_2)\big)$ and
$${\bf u}_1=t_1{\bf u}^*+{\bf p}_1,\qquad {\bf u}_{2}=t_{2}{\bf u}^*+{\bf p}_2.$$
If $c_{\scriptscriptstyle \mathcal{B}}\geq3$, then by Lemma 3.10, there exist a real number $t_3$ such that
$${\bf u}_3=t_3{\bf u}^*+{\bf p}_3$$
and the point ${\bf u}^*\in{\rm Min}(K^*)$ is orthogonal to the five-dimensional subspace generated by $S\big(\alpha({\bf u}_1)+\alpha({\bf u}_3)\big)$. Since ${\bf u}^*\in V_K$ and $V_K$ is a six-dimensional subspace which contains $S\big(\alpha({\bf u}_1)+\alpha({\bf u}_2)\big)$ and $S\big(\alpha({\bf u}_1)+\alpha({\bf u}_3)\big)$, we have
$$S\big(\alpha({\bf u}_1)+\alpha({\bf u}_2)\big)=S\big(\alpha({\bf u}_1)+\alpha({\bf u}_3)\big),$$
which yields
$$\alpha({\bf u}_1)+\alpha({\bf u}_2)=\alpha({\bf u}_1)+\alpha({\bf u}_3).$$
However, by Remark 2.3, we have
$$\alpha({\bf u}_2)\neq\alpha({\bf u}_3),$$
a contradiction. Therefore, we have
$$c_{\scriptscriptstyle \mathcal{B}}\leq2.$$

As a conclusion, Lemma 3.12 is proved.
\end{proof}

\medskip
\noindent
{\bf Lemma 3.13.} {\it For every classes $\mathcal{B}\in(P_K/2P_K)\setminus\{{\bf o}\}$, we have
$$c_{\scriptscriptstyle \mathcal{B}}\leq6\quad {\rm or}\quad c_{\scriptscriptstyle \mathcal{B}}=10.$$
Furthermore, if $c_{\scriptscriptstyle \mathcal{B}}=10$, then there exists a projected point ${\bf p}\in\mathcal{B}$ such that
$$f({\bf p})=c_{\scriptscriptstyle \mathcal{B}},\quad Q({\bf p})\leq1.$$}
\begin{proof}
By the conclusion of Watson (see \cite[p.8, p.15-17, p.36]{Wa01}), for an arbitrary seven-dimensional lattice $\Lambda$ with $m(\Lambda)=2$, we have
$$s(\Lambda) {=}\left\{
\begin{aligned}
&63,\quad \hspace{-0.8cm}& {\rm if}&\ \Lambda\ {\rm is\ equivalent\ to}\ E_7,\\
&46,\quad \hspace{-0.8cm}& {\rm if}&\ \Lambda\ {\rm is\ equivalent\ to}\ K+\mathbb{Z}{\bf u}_t,\\
&s\leq42,\quad \hspace{-0.8cm}& \text{\hphantom{otherwise}\llap{\rlap{otherwise,}\hphantom{if}}}&\\
\end{aligned}
\right .\eqno(3.36)$$
where
$${\bf u}_t={\bf e}_1+t{\bf e}_6+\mbox{$\sqrt{1-t^2}$}{\bf e}_7,\qquad 0\leq t<1/\sqrt{3}.$$
Therefore, if $s(\Lambda)=46$, then combining with (3.5), we have
$${\rm det}(\Lambda)^2={\rm det}(K)^2\cdot(1-t^2)\leq3.\eqno(3.37)$$

For an arbitrary projected point ${\bf p}\in P_K\setminus\{{\bf o}\}$ such that $F_{\bf p}\neq\emptyset$, choose a lattice point ${\bf u}\in F_{\bf p}$. Clearly, we have
$$K+\mathbb{Z}{\bf u}\subset L$$
is a seven-dimensional sublattice of $L$ with $m(K+\mathbb{Z}{\bf u})=2$. By (3.35), we have
$$Q(2{\bf p})\geq4\cdot m(P_K)>2.$$
Combining with (3.5), we have
$$s(K+\mathbb{Z}{\bf u})=s(K)+f({\bf p})=36+f({\bf p}).$$
On the other hand, since $L$ does not contain $E_7$, by (3.36), we have
$$s(K+\mathbb{Z}{\bf u})\leq42\quad {\rm or}\quad s(K+\mathbb{Z}{\bf u})=46,$$
which yields
$$f({\bf p})\leq6\quad {\rm or}\quad f({\bf p})=10.$$
Furthermore, if $f({\bf p})=10$, then by (3.5) and (3.37), we have
$${\rm det}(K+\mathbb{Z}{\bf u})^2={\rm det}(K)^2\cdot Q({\bf p})=3\cdot Q({\bf p})\leq3,$$
which yields
$$Q({\bf p})\leq1.$$
Combining with Lemma 3.11 and Lemma 3.12, for every classes $\mathcal{B}\in(P_K/2P_K)\setminus\{{\bf o}\}$, we have
$$c_{\scriptscriptstyle \mathcal{B}}\leq6\quad {\rm or}\quad c_{\scriptscriptstyle \mathcal{B}}=10.$$
Furthermore, if $c_{\scriptscriptstyle \mathcal{B}}=10$, then there exists a projected point ${\bf p}\in\mathcal{B}$ such that
$$f({\bf p})=c_{\scriptscriptstyle \mathcal{B}},\quad Q({\bf p})\leq1.$$
Lemma 3.13 is proved.
\end{proof}

\medskip
\noindent
{\bf Lemma 3.14.} {\it Suppose there exist three projected points ${\bf p}_1, {\bf p}_2, {\bf p}_3\in P_K\setminus\{{\bf o}\}$ such that $[{\bf p}_1]_{P_K},[{\bf p}_2]_{P_K},[{\bf p}_3]_{P_K}\in(P_K/2P_K)\setminus\{{\bf o}\}$, $[{\bf p}_1]_{P_K}+[{\bf p}_2]_{P_K}+[{\bf p}_3]_{P_K}={\bf o}$ and
$${\rm det}(K)^2\cdot Q({\bf p}_1)\cdot Q({\bf p}_2)\cdot Q({\bf p}_3)<4,$$
then $\{{\bf p}_1,{\bf p}_2,{\bf p}_3\}$ are linearly dependent. Furthermore, if 
$$m(P_K)^2>\mbox{$\frac{1}{3}$}Q({\bf p}_1)\cdot Q({\bf p}_2),$$
then the lattice $\mathbb{Z}{\bf p}_1+\mathbb{Z}{\bf p}_2$ is saturated in the lattice $P_K$.}
\begin{proof}
On the contrary, assume that $\{{\bf p}_1,{\bf p}_2,{\bf p}_3\}$ are linearly independent. Choose lattice points ${\bf u}_1$, ${\bf u}_2$, ${\bf u}_3\in L$ such that
$$\pi_{\scriptscriptstyle K}({\bf u}_1)={\bf p}_1,\quad \pi_{\scriptscriptstyle K}({\bf u}_2)={\bf p}_2,\quad \pi_{\scriptscriptstyle K}({\bf u}_3)={\bf p}_3,$$
then we have $\{{\bf u}_1,{\bf u}_2,{\bf u}_3\}$ are linearly independent. Choose a lattice point ${\bf u}\in L$ such that
$$\pi_{\scriptscriptstyle K}({\bf u})=\mbox{$\frac{1}{2}$}({\bf p}_1+{\bf p}_2+{\bf p}_3).\eqno(3.38)$$ 
Since $\pi_{\scriptscriptstyle K}\big(2{\bf u}-({\bf u}_1+{\bf u}_2+{\bf u}_3)\big)={\bf o}$, we have
$$2{\bf u}\in{\bf u}_1+{\bf u}_2+{\bf u}_3+K.\eqno(3.39)$$

Define
$$\Lambda'=K+\mathbb{Z}{\bf u}_1+\mathbb{Z}{\bf u}_2+\mathbb{Z}{\bf u}_3.$$
Clearly, $\Lambda'$ is a nine-dimensional sublattice of $L$ with $m(\Lambda')=2$. For an arbitrary lattice point
$${\bf v}={\bf k}+z_1{\bf u}_1+z_2{\bf u}_2+z_3{\bf u}_3\in\Lambda',$$
where ${\bf k}\in K$ and $z_1,z_2,z_3\in\mathbb{Z}$, since $\{{\bf p}_1,{\bf p}_2,{\bf p}_3\}$ are linearly independent, we have
$$\pi_{\scriptscriptstyle K}({\bf v})=z_1{\bf p}_1+z_2{\bf p}_2+z_3{\bf p}_3\neq\mbox{$\frac{1}{2}$}({\bf p}_1+{\bf p}_2+{\bf p}_3).$$
Combining with (3.38), we have
$${\bf u}\notin\Lambda'.$$

Define
$$\Lambda=\Lambda'+\mathbb{Z}{\bf u}.$$
By (3.39), we have $2{\bf u}\in\Lambda'$. Combining with ${\bf u}\notin\Lambda'$, we have $\Lambda$ is a nine-dimensional sublattice of $L$ with $m(\Lambda)=2$, and $\Lambda'$ is a sublattice of $\Lambda$ with index two. Thus, by (3.11), we have
$${\rm det}(\Lambda)\geq1.$$
However, by the assumption, we have
$${\rm det}(\Lambda)^2=\mbox{$\frac{1}{4}$}{\rm det}(\Lambda')^2\leq\mbox{$\frac{1}{4}$}{\rm det}(K)^2\cdot Q({\bf p}_1)\cdot Q({\bf p}_2)\cdot Q({\bf p}_3)<1,$$
which is a contradiction. Therefore, $\{{\bf p}_1,{\bf p}_2,{\bf p}_3\}$ are linearly dependent.

Clearly, $\{{\bf p}_1,{\bf p}_2\}$ are linearly independent. Define a two-dimensional lattice
$$P_2=(\mathbb{R}{\bf p}_1+\mathbb{R}{\bf p}_2)\cap P_K$$
and suppose the index of the two-dimensional lattice $\mathbb{Z}{\bf p}_1+\mathbb{Z}{\bf p}_2$ of $P_2$ is $z$. Thus, by the assumption, we have
$$z^2{\rm det}(P_2)^2={\rm det}(\mathbb{Z}{\bf p}_1+\mathbb{Z}{\bf p}_2)^2\leq Q({\bf p}_1)\cdot Q({\bf p}_2)<3\cdot m(P_K)^2.\eqno(3.40)$$
On the other hand, it is well known that, for every two-dimensional lattice $\Lambda_2$, we have
$${\rm det}(\Lambda_2)^2\geq\mbox{$\frac{3}{4}$}m(\Lambda_2)^2,$$
see \cite[p.27]{Zo02}. Therefore, we have
$${\rm det}(P_2)^2\geq\mbox{$\frac{3}{4}$}m(P_2)^2\geq\mbox{$\frac{3}{4}$} m(P_K)^2.$$
Combining with (3.40), we have
$$z=1.$$
Thus, we have
$$\mathbb{Z}{\bf p}_1+\mathbb{Z}{\bf p}_2=(\mathbb{R}{\bf p}_1+\mathbb{R}{\bf p}_2)\cap P_K.$$
In other words, the lattice $\mathbb{Z}{\bf p}_1+\mathbb{Z}{\bf p}_2$ is saturated in the lattice $P_K$.

As a conclusion, Lemma 3.14 is proved.
\end{proof}

\medskip
\noindent
{\bf Lemma 3.15.} {\it If $\Lambda$ is a nine-dimensional lattice with $m(\Lambda)=2$, $\Lambda$ contains $K$ and does not contain $E_7$, then we have
$$s(\Lambda)\leq91.$$}
\begin{proof}
By (2.10), (3.5), (3.35) and Lemma 3.13, for every nine-dimensional lattice $\Lambda$ such that $m(\Lambda)=2$ and $\Lambda$ contains $K$, we have
$$s(\Lambda)\leq36+(2^3-1)\cdot10=106.$$

If a nine-dimensional lattice $\Lambda$ satisfy $s(\Lambda)\leq106$, then by the conclusion of \cite{Du01}, we have
$$s(\Lambda)\leq91\quad {\rm or}\quad s(\Lambda)=99.$$
On the other hand, if a nine-dimensional lattice $\Lambda$ is a perfect lattice and satisfies $s(\Lambda)\geq99$, then it must corresponding to one of the positive definite quadratic form 
$$Q(\Lambda_9),\quad Q_{129}\quad {\rm or}\quad Q_{99},$$
see \cite[Table 3 and Figure 5]{Du01}; if there exist a nine-dimensional lattice $\Lambda$ satisfy $s(\Lambda)=99$ and $\Lambda$ is not a perfect lattice, then there exist a proper face with exactly $99$ extreme rays in the Voronoi cone of a perfect form (see \cite[Theorem 2]{Du01}). By verify $Q(\Lambda_9)$, $Q_{129}$ and $Q_{99}$ (see \cite[Table 3 and Figure 5]{Du01}), we can find that this is impossible. Therefore, the nine-dimensional lattice $\Lambda$ which satisfy $s(\Lambda)=99$ is equivalent to the lattice corresponding to $Q_{99}$.

However, define 
\begin{eqnarray*}
& &{\bf u}_1=\mbox{$\frac{1}{2}$}{\bf e}_1+\mbox{$\frac{1}{2}$}{\bf e}_2+\mbox{$\frac{1}{2}$}{\bf e}_3+\mbox{$\frac{1}{2}$}{\bf e}_4+{\bf e}_8,\\
& &{\bf u}_2=\mbox{$\frac{1}{2}$}{\bf e}_1+\mbox{$\frac{1}{2}$}{\bf e}_2+\mbox{$\frac{1}{2}$}{\bf e}_5+\mbox{$\frac{1}{2}$}{\bf e}_6-\mbox{$\frac{1}{2}$}{\bf e}_8+\mbox{$\frac{\sqrt3}{2}$}{\bf e}_9,
\end{eqnarray*}
we can verify that the lattice
$$\Lambda=E_7+\mathbb{Z}{\bf u}_1+\mathbb{Z}{\bf u}_2$$
is a nine-dimensional lattice with $m(\Lambda)=2$ and $s(\Lambda)=99$.

Therefore, if a nine-dimensional lattice $\Lambda$ satisfy $s(\Lambda)=99$, then we have
$$E_7\subset\Lambda,$$
which contradicts the assumption. Thus, for every nine-dimensional lattice $\Lambda$ with $m(\Lambda)=2$, $\Lambda$ contains $K$ and does not contain $E_7$, we have
$$s(\Lambda)\leq91.$$
Lemma 3.15 is proved.
\end{proof}

\medskip
\noindent
{\bf Lemma 3.16.} {\it If $L$ contains $E_6$ and $L$ does not contain $E_7$, then
$$s(L)\leq166.$$}
\begin{proof}
Denote $K=E_6\subset L$. Suppose there exists a three-dimensional linear subspace of $P_K/2P_K\cong\mathbb{F}_2^4$ such that it contains six different classes $\mathcal{B}$ safistying
$$c_{\scriptscriptstyle \mathcal{B}}=10.$$
By (3.35), we have $c_{\bf o}=0$. Thus, there exist three different classes $\mathcal{B}_1, \mathcal{B}_2, \mathcal{B}_3\i(P_K/2P_K)\setminus\{{\bf o}\}$ such that these six classes are
$$\mathcal{B}_1,\ \mathcal{B}_2,\ \mathcal{B}_3,\ \mathcal{B}_1+\mathcal{B}_2,\ \mathcal{B}_1+\mathcal{B}_3,\ \mathcal{B}_2+\mathcal{B}_3.$$
By Lemma 3.13, there exist projected points
$${\bf p}_1\in\mathcal{B}_1,\ {\bf p}_2\in\mathcal{B}_2,\ {\bf p}_3\in\mathcal{B}_3,\ {\bf p}_{1,2}\in\mathcal{B}_1+\mathcal{B}_2,\ {\bf p}_{1,3}\in\mathcal{B}_1+\mathcal{B}_3,\ {\bf p}_{2,3}\in\mathcal{B}_2+\mathcal{B}_3$$
satisfies
$$f({\bf p}_1)=f({\bf p}_2)=f({\bf p}_3)=f({\bf p}_{1,2})=f({\bf p}_{1,3})=f({\bf p}_{2,3})=10\eqno(3.41)$$
and
$$Q({\bf p}_1),\ Q({\bf p}_2),\ Q({\bf p}_3),\ Q({\bf p}_{1,2}),\ Q({\bf p}_{1,3}),\ Q({\bf p}_{2,3})\leq1.$$
Combining with (3.5) and (3.35), we have
$${\rm det}(K)^2\cdot Q({\bf p}_1)\cdot Q({\bf p}_2)\cdot Q({\bf p}_{1,2})<4,$$
$${\rm det}(K)^2\cdot Q({\bf p}_1)\cdot Q({\bf p}_3)\cdot Q({\bf p}_{1,3})<4,$$
$${\rm det}(K)^2\cdot Q({\bf p}_2)\cdot Q({\bf p}_3)\cdot Q({\bf p}_{2,3})<4$$
and
$$m(P_K)^2>\mbox{$\frac{1}{3}$}Q({\bf p}_1)\cdot Q({\bf p}_2),$$
$$m(P_K)^2>\mbox{$\frac{1}{3}$}Q({\bf p}_1)\cdot Q({\bf p}_3),$$
$$m(P_K)^2>\mbox{$\frac{1}{3}$}Q({\bf p}_2)\cdot Q({\bf p}_3).$$
Therefore, by Lemma 3.14, we have both $\{{\bf p}_1,{\bf p}_2,{\bf p}_{1,2}\}$, $\{{\bf p}_1,{\bf p}_3,{\bf p}_{1,3}\}$, $\{{\bf p}_2,{\bf p}_3,{\bf p}_{2,3}\}$ are linearly dependent and both the lattices $\mathbb{Z}{\bf p}_1+\mathbb{Z}{\bf p}_2$, $\mathbb{Z}{\bf p}_1+\mathbb{Z}{\bf p}_3$, $\mathbb{Z}{\bf p}_2+\mathbb{Z}{\bf p}_3$ are saturated in $P_K$. Thus, we have
$${\bf p}_{1,2}\in\mathbb{Z}{\bf p}_1+\mathbb{Z}{\bf p}_2,\quad {\bf p}_{1,3}\in\mathbb{Z}{\bf p}_1+\mathbb{Z}{\bf p}_3,\quad {\bf p}_{2,3}\in\mathbb{Z}{\bf p}_2+\mathbb{Z}{\bf p}_3.\eqno(3.42)$$

By Lemma 2.9, we have $\{{\bf p}_1,{\bf p}_2,{\bf p}_3\}$ are linearly independent. Thus, for arbitrary three lattice points ${\bf u}_1\in F_{{\bf p}_1}$, ${\bf u}_2\in F_{{\bf p}_2}$ and ${\bf u}_3\in F_{{\bf p}_3}$, we have $\{{\bf u}_1,{\bf u}_2,{\bf u}_3\}$ are linearly independent. Define
$$\Lambda=K+\mathbb{Z}{\bf u}_1+\mathbb{Z}{\bf u}_2+\mathbb{Z}{\bf u}_3\subset L.$$
Clearly, $\Lambda$ is a nine-dimensional sublattice of $L$ with $m(\Lambda)=2$. By (3.5), (3.41) and (3.42), we have
$$s(\Lambda)\geq s(K)+f({\bf p}_1)+f({\bf p}_2)+f({\bf p}_3)+f({\bf p}_{1,2})+f({\bf p}_{1,3})+f({\bf p}_{2,3})=96,$$
which contradicts Lemma 3.15. 

Therefore, for each three-dimensional linear subspace of $P_K/2P_K\cong\mathbb{F}_2^4$, it can contains at most five different classes $\mathcal{B}$ of $(P_K/2P_K)\setminus\{{\bf o}\}$ which satisfy $c(\mathcal{B})=10$.

Denote
$$k={\rm card}\{\mathcal{B}\in(P_K/2P_K)\setminus\{{\bf o}\}:\ c_{\scriptscriptstyle \mathcal{B}}=10\}.$$
Since there are exactly 
$$2^4-1=15$$ 
numbers of three-dimensional linear subspaces of $P_K/2P_K\cong\mathbb{F}_2^4$ and each class $\mathcal{B}\in(P_K/2P_K)\setminus\{{\bf o}\}$ belongs to exactly 
$$2^3-1=7$$ 
numbers of three-dimensional linear subspaces of $P_K/2P_K\cong\mathbb{F}_2^4$, we have
$$7k\leq15\cdot5,$$
which yields
$$k\leq10.$$
Combining with (2.10), (3.5), (3.35) and Lemma 3.13, we have
$$s(L)\leq36+k\cdot10+(2^4-1-k)\cdot6=126+4k\leq166,$$
Lemma 3.16 is proved.
\end{proof}

\bigskip
Combining Lemma 3.3, Lemma 3.9 and Lemma 3.16, we have the following theorem.

\medskip
\noindent
{\bf Theorem 1.1.} {\it If $L$ contains $E_6$, then
$$s(L)\leq168,$$
and the equality holds if and only if the lattice $L$ is equivalent to the laminated lattice $\Lambda_{10}$.}

\vspace{1cm}
\noindent
{\LARGE\bf 4. Proof of Theorem 1.2}

\bigskip
\noindent
{\Large\bf 4.1. Basics of lattices $D_n$}

\medskip
\noindent
For $n\geq4$, define the lattices
$$D_n=\Big\{{\bf z}\in\mathbb{Z}^n:\ \sum z_i\equiv0\ ({\rm mod}\ 2)\Big\}.\eqno(4.1)$$
Clearly, we have
$${\rm det}(D_n)=2,\quad m(D_n)=2,\quad s(D_n)=n(n-1).\eqno(4.2)$$
The Voronoi cell of $D_n$ is
$${\rm Vor}(D_n)=\{{\bf x}:\ |x_i|+|x_j|\leq1\ {\rm for}\ i\neq j\}={\rm conv}\big\{\{\pm{\bf e}_i\}\cup\{(\pm\mbox{$\frac{1}{2}$},\ldots,\pm\mbox{$\frac{1}{2})$}\}\big\}.\eqno(4.3)$$
For the covering radius of $D_n$, we have
$$R(D_n)^2=\mbox{$\frac{n}{4}$},\eqno(4.4)$$
see \cite[p.117]{Co01}.

By \cite[p.169]{Co01}, we have the following table.
\begin{table}[ht]
\newcommand{\AD}[1]{{\begin{tabular}{@{}c@{}}#1\end{tabular}}}
\renewcommand{\arraystretch}{1.3}
\begin{tabular}{|c|c|c|c|}
\hline ${\rm Class\ minimum\ } N$ & $0$ & $2$ & $4$\\
\hline ${\rm card}\{\mathcal{B}: \mu(\mathcal{B})=N\}$ & $1$ & $20$ & $11$\\
\hline
\end{tabular}

\vspace{0.3cm}
\centerline{Table 7. The classification of all classes $\mathcal{B}\in D_5/2D_5$.}
%\vspace{-0.5cm}
\end{table}

\noindent
Furthermore, for each class $\mathcal{B}\in D_5/2D_5$ with $\mu(\mathcal{B})=4$, we have $S(\mathcal{B})$ consists of $r$ pairs of vectors $\{\pm{\bf u}_1,\ldots,\pm{\bf u}_r\}$ such that
$$\{{\bf u}_1,\ldots,{\bf u}_r\}$$
are $r$ pairwise orthogonal vectors of squared length four, where $r=4$ or $5$.

By \cite[p.169]{Co01}, we have the following table.
\begin{table}[ht]
\newcommand{\AD}[1]{{\begin{tabular}{@{}c@{}}#1\end{tabular}}}
\renewcommand{\arraystretch}{1.3}
\begin{tabular}{|c|c|c|c|}
\hline ${\rm Class\ minimum\ } N$ & $0$ & $2$ & $4$\\
\hline ${\rm card}\{\mathcal{B}: \mu(\mathcal{B})=N\}$ & $1$ & $12$ & $3$\\
\hline
\end{tabular}

\vspace{0.3cm}
\centerline{Table 8. The classification of all classes $\mathcal{B}\in D_4/2D_4$.}
%\vspace{-0.5cm}
\end{table}

\noindent
Furthermore, for each class $\mathcal{B}\in D_4/2D_4$ with $\mu(\mathcal{B})=4$, we have $S(\mathcal{B})$ consists of four pairs of vectors $\{\pm{\bf u}_1,\ldots,\pm{\bf u}_4\}$ such that
$$\{{\bf u}_1,\ldots,{\bf u}_4\}$$
are four pairwise orthogonal vectors of squared length four.

\medskip
\noindent
{\bf Lemma 4.1.} {\it For a point ${\bf x}=x_1{\bf e}_1+\ldots+x_n{\bf e}_n\in {\rm Vor}(D_n)$ such that $x_1\geq\ldots\geq x_n\geq0$, its set of closest lattice points $N_{D_n}({\bf x})$ has one of the following forms:

\noindent
(a). If $x_1+x_2<1$, then
$$N_{D_n}({\bf x})=\{{\bf o}\}.$$
\noindent
(b). If $x_1=1$, then 
$$N_{D_n}({\bf x})=\{{\bf e}_1\pm{\bf e}_i:\ 1\leq i\leq n\}.$$
\noindent
(c). If $\frac{1}{2}<x_1<1$, $x_2=\ldots=x_t=1-x_1$ and $x_{t+1}<1-x_1$, where $t\geq2$, then
$$N_{D_n}({\bf x})=\{{\bf o},{\bf e}_1+{\bf e}_{2},\ldots,{\bf e}_1+{\bf e}_{t}\}.$$
\noindent
(d). If $x_1=\ldots=x_t=\frac{1}{2}$ and $x_{t+1}<\frac{1}{2}$, where $t\geq2$, then
$$N_{D_n}({\bf x})=\Big\{z_1{\bf e}_1+\ldots+z_t{\bf e}_t:\ z_i\in\{0,1\},\ \sum_{i=1}^{t} z_i\equiv0\ ({\rm mod}\ 2)\Big\}.$$
Therefore, we have
$${\rm card}\{N_{D_n}({\bf x})\}\in\big\{1,\ldots,n\big\}\cup\big\{2^{t-1}:\ t=2,\ldots,n\big\}\cup\big\{2n\big\}.$$}
\begin{proof}
Since ${\bf x}\in{\rm Vor}(D_n)$ and $x_1\geq\ldots\geq x_n\geq0$, by (4.3) we have
$$x_1+x_2\leq1.$$

If $x_1+x_2<1$, then ${\bf x}\in{\rm int}\big({\rm Vor}(D_n)\big)$. Thus, we have
$$N_{D_n}({\bf x})=\{{\bf o}\}.$$
From now on, we consider $x_1+x_2=1$, thus $x_1\geq\frac{1}{2}$. 

If $x_1=1$, clearly we have ${\bf x}={\bf e}_1$, which yields
$$N_{D_n}({\bf x})=\{{\bf e}_1\pm{\bf e}_i:\ 1\leq i\leq n\}.$$

If $\frac{1}{2}<x_1<1$, we may assume
$${\bf x}=x_1{\bf e}_1+\sum_{i=2}^{t}(1-x_1){\bf e}_i+\sum_{j=t+1}^{n}x_j{\bf e}_j,\qquad t\geq2,\ x_{t+1}<1-x_1.$$
Clearly, we have
$$N_{\mathbb{Z}^n}({\bf x})={\bf e}_1.$$
By routine computation, we have
$$N_{D_n}({\bf x})=\{{\bf o},{\bf e}_1+{\bf e}_2,\ldots,{\bf e}_1+{\bf e}_t\}.$$

If $x_1=\frac{1}{2}$, we may assume
$${\bf x}=\sum_{i=1}^{t}\frac{1}{2}{\bf e}_i+\sum_{j=t+1}^{n}x_j{\bf e}_j,\qquad t\geq2,\ x_{t+1}<\mbox{$\frac{1}{2}$}.$$
Clearly we have
$$N_{\mathbb{Z}^n}({\bf x})=\big\{z_1{\bf e}_1+\ldots+z_t{\bf e}_t:\ z_i\in\{0,1\}\big\}.$$
Therefore, we have
$$N_{D_n}({\bf x})=\Big\{z_1{\bf e}_1+\ldots+z_t{\bf e}_t:\ z_i\in\{0,1\},\ \sum z_i\equiv0\ ({\rm mod}\ 2)\Big\}.$$

As a conclusion, Lemma 4.1 is proved.
\end{proof}

Define a linear map $\varphi_n$ from $D_n/2D_n$ to $\{{\bf b}\in\mathbb{F}_2^n:\ {\rm wt}({\bf b})\ {\rm is\ even}\}$ by
$$\varphi_n([{\bf k}]_{D_n})=\big(\overline{k_1},\ldots,\overline{k_n}\big),\eqno(4.5)$$
where ${\bf k}=(k_1,\ldots,k_n)\in D_n$. For each lattice points ${\bf k}\in D_n$, by the definition of $D_n$, we have 
$$\sum \overline{k_i}\equiv0\ ({\rm mod}\ 2).$$ 
For each lattice points ${\bf k}'\in[{\bf k}]_{D_n}$, we have
$${\bf k}'-{\bf k}\in2D_n\subset2\mathbb{Z}^n,$$
which yields
$$\varphi_n([{\bf k}']_{D_n})=\varphi_n([{\bf k}]_{D_n}).$$
Therefore, $\varphi_n$ is well defined.

\medskip
\noindent
{\bf Lemma 4.2.} {\it For each point ${\bf b}\in\mathbb{F}_2^n$ such that ${\rm wt}({\bf b})$ is even, it has exactly two preimages under the map $\varphi_n$, which are $[{\bf b}]_{D_n}$ and $[{\bf b}+2{\bf e}_1]_{D_n}$.}
\begin{proof}
For a point ${\bf b}\in\mathbb{F}_2^n$ such that ${\rm wt}({\bf b})$ is even, suppose the lattice point ${\bf k}\in D_n$ satisfies $\varphi_n([{\bf k}]_{D_n})={\bf b}$. Since ${\bf b}\in D_n$ and $\varphi_n([{\bf b}]_{D_n})={\bf b}$, we have
$$\varphi_n([{\bf k}-{\bf b}]_{D_n})={\bf o}.$$ 
By the definition of $\varphi_n$, there exist ${\bf z}=(z_1,\ldots,z_n)\in\mathbb{Z}^n$ such that
$${\bf k}-{\bf b}=2{\bf z}.$$

If $\sum z_i$ is even, then ${\bf k}-{\bf b}=2{\bf z}\in2D_n$, which yields 
$$[{\bf k}]_{D_n}=[{\bf b}]_{D_n}.$$

If $\sum z_i$ is odd, then we have
$$2({\bf z}-{\bf e}_1)\in2D_n.$$ 
Combining with
$${\bf k}-{\bf b}=2({\bf z}-{\bf e}_1)+2{\bf e}_1,$$
we have
$$[{\bf k}]_{D_n}=[{\bf b}+2{\bf e}_1]_{D_n}.$$

As a conclusion, we have
$$\{[{\bf k}]_{D_n}:\ \varphi_n([{\bf k}]_{D_n})={\bf b}\}=\{[{\bf b}]_{D_n},\ [{\bf b}+2{\bf e}_1]_{D_n}\}.$$
Lemma 4.2 is proved.
\end{proof}

For a lattice point ${\bf k}=(k_1,\ldots,k_n)\in D_n$, define 
$$T([{\bf k}]_{D_n})=\{i:\ k_i\ {\rm is\ odd}\}.$$
It is clear that $T$ is well defined and
$${\rm card}\{T([{\bf k}]_{D_n})\}={\rm wt}\big(\varphi_n([{\bf k}]_{D_n})\big)\eqno(4.6)$$
is even.

If ${\rm card}\{T([{\bf k}]_{D_n})\}=0$, then we have
$$\varphi_n([{\bf k}]_{D_n})={\bf o}.$$
By Lemma 4.2, we have
$$[{\bf k}]_{D_n}={\bf o}\ {\rm or}\ [2{\bf e}_1]_{D_n},$$
which yields
$$\mu([{\bf k}]_{D_n})=0\ {\rm or}\ 4,\eqno(4.7)$$
respectively.

If ${\rm card}\{T([{\bf k}]_{D_n})\}=m>0$, suppose $T([{\bf k}]_{D_n})=\{i_1,\ldots,i_m\}$. Then we have
$$\varphi_n([{\bf k}]_{D_n})={\bf e}_{i_1}+\ldots+{\bf e}_{i_m}.$$
By Lemma 4.2, we have
$$[{\bf k}]_{D_n}=[{\bf e}_{i_1}+\ldots+{\bf e}_{i_m}]_{D_n}\ {\rm or}\ [-{\bf e}_{i_1}+\ldots+{\bf e}_{i_m}]_{D_n},$$
which yields
$$\mu([{\bf k}]_{D_n})=m={\rm card}\{T([{\bf k}]_{D_n})\}.\eqno(4.8)$$

\medskip
\noindent
{\bf Remark 4.1.} We call $D_n\subset L$, if $L$ contains a lattice which are equivalent to the lattice $D_n$. When we assume $D_n\subset L$, we use the definition (4.1) of $D_n$, without loss of generality.

By the definition (4.1) of $D_n$, the set of lattice points
$$\{\pm{\bf e}_i\pm{\bf e}_j:\ 1\leq i<j\leq n\}$$
can generate $D_n$. Therefore, if there exist pairwise orthogonal points $\{{\bf k}_1,\ldots,{\bf k}_n\}$ such that
$$Q({\bf k}_1)=\ldots=Q({\bf k}_n)=1$$
and
$$\{\pm{\bf k}_i\pm{\bf k}_j:\ 1\leq i<j\leq n\}\subset L,$$
then we have $L$ contains a lattice which are equivalent to the lattice $D_n$. Normally, we use this method to prove that $D_n\subset L$.

\bigskip
\noindent
{\Large\bf 4.2. $L$ contains $D_n$ and $L$ does not contain $D_{n+1}$ or $E_6$}

\medskip
In this subsection, we assume $K=D_n\subset L$, where $6\leq n\leq9$, and $L$ does not contain $D_{n+1}$ or $E_6$.

\medskip
\noindent
{\bf Lemma 4.3.} {\it The sublattice $K$ is saturated in $L$.}
\begin{proof}
If $n=6$ or $7$, by (4.4) we have 
$$R(K)^2=\mbox{$\frac{n}{4}$}<2.$$
Combining with Lemma 2.2, we have $K$ is saturated in $L$. 

If $n=8$ or $9$, assume $K$ is a sublattice of the $n$-dimensional lattice $V_{K}\cap L$ with index $z_n$. By (4.2), we have $m(V_{K}\cap L)=2$ and
$$z_n\cdot{\rm det}(V_{K}\cap L)={\rm det}(K)=2.$$
Since both $E_8$ and $\Lambda_9$ contain $E_6$, combining with (3.2) and (3.10), we have
$$z_8=1\quad z_9=1,$$
which yields
$$K=V_{K}\cap L.$$
Thus, $K$ is saturated in $L$.

As a conclusion, Lemma 4.3 is proved.
\end{proof}

\medskip
\noindent
{\bf Lemma 4.4.} {\it For a lattice point ${\bf u}\in{\rm Min}(L)\setminus K$, the set of closest lattice points $N_K({\bf u}_{||})$ cannot have form (b) mentioned in Lemma 4.1. If the set of closest lattice points $N_K({\bf u}_{||})$ has form (d) mentioned in Lemma 4.1, then the coefficient $t$ of the form (d) is less than five.}
\begin{proof}
By Lemma 2.3, we have ${\bf u}_{||}\in{\rm Vor}(K)$. Suppose $\pi_{\scriptscriptstyle K}({\bf u})={\bf p}$. It is clear that
$$\langle{\bf p},{\bf e}_i\rangle=0,\qquad 1\leq i\leq n.\eqno(4.9)$$

If the set of closest lattice points $N_K({\bf u}_{||})$ has form (b) mentioned in Lemma 4.1, then we can assume ${\bf u}_{||}={\bf e}_1$, without loss of generality. Since ${\bf e}_1+{\bf p}={\bf u}\in{\rm Min}(L)$, combining with (4.9), we have
$$Q({\bf p})=1.$$
Since $\{\pm{\bf e}_1\pm{\bf e}_i: 1\leq i\leq n\}\subset K$, we have
$$\{\pm{\bf e}_i\pm{\bf p}:\ 1\leq i\leq n\}\subset L.$$
Combining with 
$$\{\pm{\bf e}_i\pm{\bf e}_j:\ 1\leq i<j\leq n\}\subset L$$
and (4.9), we have $D_{n+1}\subset L$, which is a contradiction.

If the set of closest lattice points $N_K({\bf u}_{||})$ has form (d) mentioned in Lemma 4.1 and the coefficient $t$ of the form (d) is bigger than or equal to five, then we can assume
$${\bf u}_{||}=\sum_{i=1}^{t}\frac{1}{2}{\bf e}_i+\sum_{j=t+1}^{10}({\bf u}_{||})_j{\bf e}_j,$$
without loss of generality. Clearly, we have
$$\langle{\bf u},{\bf e}_i\rangle=\langle{\bf u}_{||},{\bf e}_i\rangle=\mbox{$\frac{1}{2}$},\qquad 1\leq i\leq 5.$$
Define
$${\bf a}_1={\bf e}_1-{\bf e}_2,\ {\bf a}_2={\bf e}_2-{\bf e}_3,\ {\bf a}_3={\bf e}_3-{\bf e}_4,\ {\bf a}_4={\bf e}_4-{\bf e}_5,\ {\bf a}_5={\bf e}_4+{\bf e}_5,$$ 
we can verify that 
$$\{{\bf a}_1,\ldots,{\bf a}_5,{\bf u}\}\subset L$$
generate a lattice which are equivalent to $E_6$, a contradiction. Therefore, if the set of closest lattice points $N_K({\bf u}_{||})$ has form (d) mentioned in Lemma 4.1, then the coefficient $t$ of the form (d) is less than five. 

As a conclusion, Lemma 4.4 is proved.
\end{proof}

\medskip
\noindent
{\bf Lemma 4.5.} {\it For two lattice points ${\bf u},{\bf v}\in {\rm Min}(L)$ such that $\pi_{K}({\bf u})={\bf p}$ and $\pi_{K}({\bf v})={\bf q}$, if ${\bf p}\neq\pm{\bf q}$ and $[{\bf p}]_{P_{K}}=[{\bf q}]_{P_{K}}$, then we have
$$\varphi_n\big(\alpha({\bf u})\big)\neq\varphi_n\big(\alpha({\bf v})\big)$$
and 
$${\rm wt}\big(\varphi_n\big(\alpha({\bf u})+\alpha({\bf v})\big)\big)\geq4.$$}
\begin{proof}
By Lemma 2.4, we have 
$$\mu\big(\alpha({\bf u})+\alpha({\bf v})\big)\geq4.\eqno(4.10)$$ 

If $\varphi_n\big(\alpha({\bf u})\big)=\varphi_n\big(\alpha({\bf v})\big)$, then we have
$$\varphi_n\big(\alpha({\bf u})+\alpha({\bf v})\big)={\bf o}.$$
Combining with Lemma 4.2 and (4.10), we have
$$\alpha({\bf u})+\alpha({\bf v})=[2{\bf e}_1]_K.\eqno(4.11)$$
Therefore, we have
$$\{\pm2{\bf e}_1,\ldots,\pm2{\bf e}_n\}\subset S\big(\alpha({\bf u})+\alpha({\bf v})\big)$$ 
and $\mu\big(\alpha({\bf u})+\alpha({\bf v})\big)=4$. Combining with Lemma 2.4, we have 
$$\{{\bf u},{\bf v},{\bf e}_1,\ldots,{\bf e}_n\}$$ 
are pairwise orthogonal, which yields
$$\langle\mbox{$\frac{{\bf u}+{\bf v}}{2}$},{\bf e}_i\rangle=0,\qquad 1\leq i\leq n\eqno(4.12)$$
and
$$Q(\mbox{$\frac{{\bf u}+{\bf v}}{2}$})=\mbox{$\frac{1}{4}$}\big(Q({\bf u})+Q({\bf v})\big)=1.\eqno(4.13)$$
By Lemma 2.4, we have
$${\bf u}+{\bf v}\pm2{\bf e}_i\in2L,\qquad 1\leq i\leq n,$$
which yields
$$\big\{\pm\mbox{$\frac{{\bf u}+{\bf v}}{2}$}\pm{\bf e}_i:\ 1\leq i\leq n\big\}\subset L.$$
Combining with (4.12), (4.13) and $\{\pm{\bf e}_i\pm{\bf e}_j:\ 1\leq i<j\leq n\}\subset L$, we have $D_{n+1}\subset L$, which is a contradiction.

Therefore, we have 
$$\varphi_n\big(\alpha({\bf u})\big)\neq\varphi_n\big(\alpha({\bf v})\big),$$ 
which yields
$$\varphi_n\big(\alpha({\bf u})+\alpha({\bf v})\big)\neq{\bf o}.$$
Combining with (4.6), (4.8) and (4.10), we have 
$${\rm wt}\big(\varphi_n\big(\alpha({\bf u})+\alpha({\bf v})\big)\big)\geq4,$$
Lemma 4.5 is proved.
\end{proof}

\medskip
\noindent
{\bf Lemma 4.6.} {\it For two different lattice points ${\bf u}, {\bf v}\in{\rm Min}(L)\setminus K$ such that $\pi_{\scriptscriptstyle K}({\bf u})=\pi_{\scriptscriptstyle K}({\bf v}),$ we have
$$\varphi_n\big(\alpha({\bf u})\big)\neq\varphi_n\big(\alpha({\bf v})\big).$$}
\begin{proof}
On the contrary, suppose there exist two different lattice points ${\bf u}, {\bf v}\in{\rm Min}(L)\setminus K$ such that
$$\varphi_n\big(\alpha({\bf u})\big)=\varphi_n\big(\alpha({\bf v})\big).$$
By Lemma 4.2, we have
$$\alpha({\bf u})+\alpha({\bf v})={\bf o}\ {\rm or}\ [2{\bf e}_1]_{K}$$
Since $\pi_{\scriptscriptstyle K}({\bf u})=\pi_{\scriptscriptstyle K}({\bf v})$, by (2.13), we have
$$\alpha({\bf u})+\alpha({\bf v})=[{\bf u}-{\bf v}]_K\neq{\bf o}.$$
Therefore, we have
$$[{\bf u}-{\bf v}]_K=[2{\bf e}_1]_K,$$
which yields there exist an integer point ${\bf z}\in\mathbb{Z}^n\setminus\{{\bf o}\}$ such that
$${\bf u}-{\bf v}=2{\bf z}.$$
Since ${\bf u}+{\bf v}\neq{\bf o}$ and $Q({\bf u})=Q({\bf v})=2$, by expanding, we have
$$4\cdot Q({\bf z})=Q({\bf u}-{\bf v})=2\big(Q({\bf u})+Q({\bf v})\big)-Q({\bf u}+{\bf v})<8,$$
which yields
$$Q({\bf z})=1.$$
Thus, we have
$$Q({\bf u}-{\bf v})=4,$$
which yields
$$\langle{\bf u},{\bf v}\rangle=0.$$

Since $Q({\bf z})=1$, we assume ${\bf z}={\bf e}_1$, without loss of generality. Then we have
$$\langle{\bf u},{\bf e}_1\rangle=\mbox{$\frac{1}{2}$}\langle{\bf u},{\bf u}-{\bf v}\rangle=1.$$
Since $\{{\bf e}_1\pm{\bf e}_i: 2\leq i\leq n\}\subset K$, we have
$${\bf u}-({\bf e}_1\pm{\bf e}_i)\in L\setminus\{{\bf o}\},\qquad 2\leq i\leq n,\eqno(4.14)$$
which yields
$$Q\big({\bf u}-({\bf e}_1\pm{\bf e}_i)\big)\geq2.$$
On the other hand, by expanding, we have
\begin{eqnarray*}
Q\big({\bf u}-({\bf e}_1\pm{\bf e}_i)\big)\hspace{-0.2cm} &= \hspace{-0.2cm}&Q({\bf u})+Q({\bf e}_1\pm{\bf e}_i)-2\langle{\bf u},{\bf e}_1\rangle\mp2\langle{\bf u},{\bf e}_i\rangle\\
\hspace{-0.2cm} &= \hspace{-0.2cm}&2\mp2\langle{\bf u},{\bf e}_i\rangle,
\end{eqnarray*}
which yields
$$\langle{\bf u},{\bf e}_i\rangle=0,\qquad 2\leq i\leq n.$$
Therefore, we have
$${\bf u}_{||}={\bf e}_1.$$

Suppose $\pi_{\scriptscriptstyle K}({\bf u})={\bf p}$, then we have
$$Q({\bf p})=Q({\bf u})-Q({\bf e}_1)=1.$$
By (4.14), we have
$$\{\pm{\bf e}_i\pm{\bf p}:\ 1\leq i\leq n\}\subset L.$$
Combining with $\{{\bf e}_1,\ldots,{\bf e}_n,{\bf p}\}$ are pairwise orthogonal, $Q({\bf e}_1)=\ldots=Q({\bf e}_n)=Q({\bf p})=1$ and
$$\{\pm{\bf e}_i\pm{\bf e}_j:\ 1\leq i<j\leq n\}\subset L,$$
we have $D_{n+1}\subset L,$ which is a contradiction. Therefore, for two different lattice points ${\bf u}, {\bf v}\in{\rm Min}(L)\setminus K$ such that $\pi_{\scriptscriptstyle K}({\bf u})=\pi_{\scriptscriptstyle K}({\bf v}),$ we have
$$\varphi_n\big(\alpha({\bf u})\big)\neq\varphi_n\big(\alpha({\bf v})\big).$$
Lemma 4.6 is proved.
\end{proof}

For a vector set $S$, we define
$$A(S)=\{i:\ \exists\ {\bf x}\in S,\ \langle{\bf x},{\bf e}_i\rangle\neq0\}.$$

\medskip
\noindent
{\bf Lemma 4.7.} {\it For two lattice points ${\bf u},{\bf v}\in{\rm Min}(L)\setminus K$ such that $\pi_{\scriptscriptstyle K}({\bf u})={\bf p}$ and $\pi_{K}({\bf v})={\bf q}$, if 
$${\bf p}\neq\pm{\bf q},\quad [{\bf p}]_{P_K}=[{\bf q}]_{P_K}$$
and 
$$\mu\big(\alpha({\bf u})+\alpha({\bf v})\big)=4,$$
then we have
$$A\big(N_{K}({\bf u}_{||})\big)\cap T\big(\alpha({\bf u})+\alpha({\bf v})\big)=\emptyset.$$}
\begin{proof}
By Lemma 4.5, (4.6) and (4.8), we have
$${\rm card}\big\{T\big(\alpha({\bf u})+\alpha({\bf v})\big)\big\}=\mu\big(\alpha({\bf u})+\alpha({\bf v})\big)=4.$$
Suppose $T\big(\alpha({\bf u})+\alpha({\bf v})\big)=\{i_1,i_2,i_3,i_4\}\subset\{1,\ldots,n\}$. By the definition of $\varphi_n$ and $T$, we have
$$\varphi_n\big(\alpha({\bf u})+\alpha({\bf v})\big)={\bf e}_{i_1}+{\bf e}_{i_2}+{\bf e}_{i_3}+{\bf e}_{i_4}.$$
Combining with Lemma 4.2, we have
$$S\big(\alpha({\bf u})+\alpha({\bf v})\big)=\Big\{\epsilon_{i_1}{\bf e}_{i_1}+\epsilon_{i_2}{\bf e}_{i_2}+\epsilon_{i_3}{\bf e}_{i_3}+\epsilon_{i_4}{\bf e}_{i_4}:\ \epsilon_{i_j}\in\{-1,1\},\ \prod\epsilon_{i_j}=1\Big\}\eqno(4.15)$$
or
$$S\big(\alpha({\bf u})+\alpha({\bf v})\big)=\Big\{\epsilon_{i_1}{\bf e}_{i_1}+\epsilon_{i_2}{\bf e}_{i_2}+\epsilon_{i_3}{\bf e}_{i_3}+\epsilon_{i_4}{\bf e}_{i_4}:\ \epsilon_{i_j}\in\{-1,1\},\ \prod\epsilon_{i_j}=-1\Big\}.\eqno(4.16)$$

By Lemma 2.4, the equality $\mu\big(\alpha({\bf u})+\alpha({\bf v})\big)=4$ shows that, for each lattice points ${\bf k}\in S\big(\alpha({\bf u})+\alpha({\bf v})\big)$, we have
$$\langle{\bf u},{\bf k}\rangle=0.$$
Combining with (4.15) and (4.16), we have 
$$\langle{\bf u},{\bf e}_{i_1}\rangle=\langle{\bf u},{\bf e}_{i_2}\rangle=\langle{\bf u},{\bf e}_{i_3}\rangle=\langle{\bf u},{\bf e}_{i_4}\rangle=0.$$
It is clear that
$$\langle{\bf p},{\bf e}_{i_1}\rangle=\langle{\bf p},{\bf e}_{i_2}\rangle=\langle{\bf p},{\bf e}_{i_3}\rangle=\langle{\bf p},{\bf e}_{i_4}\rangle=0,$$
thus, we have
$$\langle{\bf u}_{||},{\bf e}_{i_1}\rangle=\langle{\bf u}_{||},{\bf e}_{i_2}\rangle=\langle{\bf u}_{||},{\bf e}_{i_3}\rangle=\langle{\bf u}_{||},{\bf e}_{i_4}\rangle=0.\eqno(4.17)$$

By Lemma 2.3, we have ${\bf u}_{||}\in{\rm Vor}(K)$. For each lattice points ${\bf k}\in N_{K}({\bf u}_{||})$, by Lemma 4.1, Lemma 4.4 and (4.17), we have
$$\langle{\bf k},{\bf e}_{i_1}\rangle=\langle{\bf k},{\bf e}_{i_2}\rangle=\langle{\bf k},{\bf e}_{i_3}\rangle=\langle{\bf k},{\bf e}_{i_4}\rangle=0.$$
By the definition of $A\big(N_{K}({\bf u}_{||})\big)$, we have
$$A\big(N_{K}({\bf u}_{||})\big)\cap T\big(\alpha({\bf u})+\alpha({\bf v})\big)=A\big(N_{K}({\bf u}_{||})\big)\cap\{i_1,i_2,i_3,i_4\}=\emptyset,$$
Lemma 4.7 is proved.
\end{proof}

\medskip
\noindent
{\bf Lemma 4.8.} {\it For a projected point ${\bf p}\in P_K\setminus\{{\bf o}\}$ such that $F_{\bf p}\neq\emptyset$, we have 
$$c_{\scriptscriptstyle [{\bf p}]_{P_K}}-f({\bf p})\ {\leq}\left\{
\begin{aligned}
&4,\quad & {\rm if}&\ n=7\ {\rm and}\ 3\leq f({\bf p})\leq4,\\
&1,\quad & {\rm if}&\ n=7\ {\rm and}\ 5\leq f({\bf p})\leq7,\\
&0,\quad & {\rm if}&\ n=6\ {\rm and}\ 3\leq f({\bf p})\leq8,\ {\rm or}\ n=7\ {\rm and}\ f({\bf p})=8.\\
\end{aligned}
\right .$$}
\begin{proof}
If $c_{\scriptscriptstyle [{\bf p}]_{P_K}}=f({\bf p})$, then the Lemma is already hold. Otherwise, suppose there exist a lattice point ${\bf v}\in{\rm Min}(L)\setminus K$ such that 
$$\pi_{\scriptscriptstyle K}({\bf v})\neq\pm{\bf p},\quad [\pi_{\scriptscriptstyle K}({\bf v})]_{P_K}=[{\bf p}]_{P_K}.$$
Choose a lattice point ${\bf u}\in F_{\bf p}$. By Lemma 2.3, we have
$${\bf u}_{||}\in{\rm Vor}(K).$$ 
For each lattice points ${\bf u}'\in F_{\bf p}$, by (2.13), we have
$$\alpha({\bf u}')+\alpha({\bf v})=\alpha({\bf u})+\alpha({\bf v})+[{\bf u}-{\bf u}']_{K}.\eqno(4.18)$$
Therefore, by Lemma 4.5, we have
$${\rm wt}\big(\varphi_n\big(\alpha({\bf u})+\alpha({\bf v})\big)\oplus\varphi_n\big([{\bf u}-{\bf u}']_{K}\big)\big)={\rm wt}\big(\varphi_n\big(\alpha({\bf u}')+\alpha({\bf v})\big)\big)\geq4.\eqno(4.19)$$
Furthermore, if the equality in (4.19) holds for some lattice point ${\bf u}'\in F_{\bf p}$, then by (4.6), (4.8) and Lemma 4.7, we have
$$A\big(N_{K}({\bf u}')_{||}\big)\cap T\big(\alpha({\bf u}')+\alpha({\bf v})\big)=\emptyset.\eqno(4.20)$$

Suppose $n=7$ and $f({\bf p})=3$. By (2.15) and Lemma 4.1, for the lattice point ${\bf u}\in F_{\bf p}$, we may assume
$$N_{K}({\bf u}_{||})=\{{\bf o},{\bf e}_1+{\bf e}_2,{\bf e}_1+{\bf e}_3\},$$
without loss of generality. Thus, by Lemma 2.1, we have
$$F_{\bf p}=\{{\bf u},{\bf u}-({\bf e}_1+{\bf e}_2),{\bf u}-({\bf e}_1+{\bf e}_3)\}$$
and
$$A\big(N_{K}({\bf u}')_{||}\big)=\{1,2,3\}$$
holds for all lattice points ${\bf u}'\in F_{\bf p}$. Choose ${\bf u}'={\bf u}$. By (4.19), we have
$${\rm wt}\big(\varphi_n\big(\alpha({\bf u})+\alpha({\bf v})\big)\big)\geq4.$$
Since ${\rm wt}\big(\varphi_n\big(\alpha({\bf u})+\alpha({\bf v})\big)\big)\leq n$ is an even number, we have
$${\rm wt}\big(\varphi_n\big(\alpha({\bf u})+\alpha({\bf v})\big)\big)\in\{4,6\}.$$

If ${\rm wt}\big(\varphi_n\big(\alpha({\bf u})+\alpha({\bf v})\big)\big)=4$, by (4.20) and the definition of $T$, we have
$$\varphi_n\big(\alpha({\bf u})+\alpha({\bf v})\big)={\bf e}_4+{\bf e}_5+{\bf e}_6+{\bf e}_7,$$
which yields
$$\varphi_n\big(\alpha({\bf v})\big)=({\bf e}_4+{\bf e}_5+{\bf e}_6+{\bf e}_7)\oplus\varphi_n\big(\alpha({\bf u})\big).$$
If ${\rm wt}\big(\varphi_n\big(\alpha({\bf u})+\alpha({\bf v})\big)\big)=6$, then one of the first three coordinates of $\varphi_n\big(\alpha({\bf u})+\alpha({\bf v})\big)$ must be zero. Otherwise, suppose 
$$\varphi_n\big(\alpha({\bf u})+\alpha({\bf v})\big)={\bf e}_1+{\bf e}_2+{\bf e}_3+{\bf e}_4+{\bf e}_5+{\bf e}_6,$$
without loss of generality. Choose ${\bf u}'={\bf u}-({\bf e}_1+{\bf e}_2)$, by (4.18), we have
\begin{eqnarray*}
\varphi_n\big(\alpha({\bf u}')+\alpha({\bf v})\big)=({\bf e}_1+{\bf e}_2+{\bf e}_3+{\bf e}_4+{\bf e}_5+{\bf e}_6)\oplus({\bf e}_1+{\bf e}_2)\hspace{-0.2cm} &= \hspace{-0.2cm}
&{\bf e}_3+{\bf e}_4+{\bf e}_5+{\bf e}_6,
\end{eqnarray*}
which yields
$$3\in T\big(\alpha({\bf u}')+\alpha({\bf v})\big),$$
contradicts (4.20). Therefore, we have
$$\varphi_n\big(\alpha({\bf u})+\alpha({\bf v})\big)={\bf e}_i+{\bf e}_j+{\bf e}_4+{\bf e}_5+{\bf e}_6+{\bf e}_7,\qquad \{i,j\}\subset\{1,2,3\},$$
which yields
$$\varphi_n\big(\alpha({\bf v})\big)=({\bf e}_i+{\bf e}_j+{\bf e}_4+{\bf e}_5+{\bf e}_6+{\bf e}_7)\oplus\varphi_n\big(\alpha({\bf u})\big),\qquad \{i,j\}\subset\{1,2,3\}.$$

As a conclusion, there are at most four possible choices for $\varphi_n\big(\alpha({\bf v})\big)$. Combining with Lemma 4.5 and Lemma 4.6, we have
$$c_{\scriptscriptstyle [{\bf p}]_{P_K}}-f({\bf p})\leq4,\qquad {\rm if}\ n=7\ {\rm and}\ f({\bf p})=3.$$

For other cases, by similar methods, one can deduce that
$$c_{\scriptscriptstyle [{\bf p}]_{P_K}}-f({\bf p})\ {\leq}\left\{
\begin{aligned}
&4,\quad & {\rm if}&\ n=7\ {\rm and}\  3\leq f({\bf p})\leq4,\\
&1,\quad & {\rm if}&\ n=7\ {\rm and}\  5\leq f({\bf p})\leq7,\\
&0,\quad & {\rm if}&\ n=6\ {\rm and}\  3\leq f({\bf p})\leq8\ {\rm or}\ n=7\ {\rm and}\  f({\bf p})=8.\\
\end{aligned}
\right .$$
Lemma 4.8 is proved.
\end{proof}

For a projected point ${\bf p}\in P_K\setminus\{{\bf o}\}$ such that $F_{\bf p}\neq\emptyset$, define 
$$X_{\bf p}=\big\{\varphi_n\big(\alpha({\bf u})\big):\ {\bf u}\in F_{\bf p}\big\}.$$ 
For an arbitrary point set $B\in\mathbb{F}_2^n$, define
$$\partial B=\big\{{\bf b}\oplus{\bf e}_i:\ {\bf b}\in B,\ 1\leq i\leq n\big\}.$$
Clearly, we have
$$\partial X_{\bf p}\subset\{{\bf b}\in\mathbb{F}_2^n:\ {\rm wt}({\bf b})\ {\rm is\ odd}\}.$$
Furthermore, if there exists a projected point ${\bf q}\neq\pm{\bf p}$ such that $[{\bf p}]_{P_K}=[{\bf q}]_{P_K}$ and $F_{\bf q}\neq\emptyset$, then by Lemma 4.5 and (4.6), we have
$$\partial X_{\bf p}\cap\partial X_{\bf q}=\emptyset.$$
Therefore, if there exists projected points $\{{\bf p}_1,\ldots,{\bf p}_r\}$ such that
$${\bf p}_i\neq\pm{\bf p}_j,\qquad \{i,j\}\subset\{1,\ldots,r\}$$
and
$$[{\bf p}_1]_{P_K}=\ldots=[{\bf p}_r]_{P_K},\quad F_{{\bf p}_1},\ldots,F_{{\bf p}_r}\neq\emptyset,$$
then we have
$$\sum_{i=1}^{r}{\rm card}\{\partial X_{{\bf p}_i}\}\leq{\rm card}\{{\bf b}\in\mathbb{F}_2^n:\ {\rm wt}({\bf b})\ {\rm is\ odd}\}=2^{n-1}.\eqno(4.21)$$

\medskip
\noindent
{\bf Lemma 4.9.} {\it For a projected point ${\bf p}\in P_K\setminus\{{\bf o}\}$ such that $F_{\bf p}\neq\emptyset$, choose a lattice point ${\bf u}\in F_{\bf p}$. If $N_{K}({\bf u}_{||})$ has form (a) mentioned in Lemma 4.1, then
$${\rm card}\{\partial X_{\bf p}\}=n;$$
if $N_{K}({\bf u}_{||})$ has form (c) mentioned in Lemma 4.1 and ${\rm card}\{N_{K}({\bf u}_{||})\}=t$, then
$${\rm card}\{\partial X_{\bf p}\}=1+t(n-1)-\binom{t}{2};$$
if $N_{K}({\bf u}_{||})$ has form (d) mentioned in Lemma 4.1 and ${\rm card}\{N_{K}({\bf u}_{||})\}=2^{t-1}$, then
$${\rm card}\{\partial X_{\bf p}\}=2^{t-1}(n-t+1).$$}

\begin{proof}
By Lemma 2.1, we have
$$F_{\bf p}=N_K(-{\bf u}_{||})+{\bf u}.$$
Therefore, we have
$$N_K(-{\bf u}_{||})=\{{\bf u}'-{\bf u}:\ {\bf u}'\in F_{\bf p}\}.$$
For each lattice point ${\bf u}'\in F_{\bf p}$, by (2.13), we have
$$\varphi_n\big(\alpha({\bf u}')\big)\oplus\varphi_n\big(\alpha({\bf u})\big)=\varphi_n([{\bf u}'-{\bf u}]_{K}).$$
Therefore, by the definition of $X_{\bf p}$, we have
$$X_{\bf p}\oplus\varphi_n\big(\alpha({\bf u})\big)=\{\varphi_n([{\bf k}]_K):\ {\bf k}\in N_{K}(-{\bf u}_{||})\}.\eqno(4.22)$$
By Lemma 2.3, we have
$${\bf u}_{||}\in{\rm Vor}(K).$$

If $N_{K}({\bf u}_{||})$ has form (a) mentioned in Lemma 4.1, then we have
$$N_{K}(-{\bf u}_{||})=\{{\bf o}\}.$$
Therefore, by (4.22), we have
$$X_{\bf p}\oplus\varphi_n\big(\alpha({\bf u})\big)=\{{\bf o}\}.$$
By the definition of $\partial B$, we have
$$\partial\big(X_{\bf p}\oplus\varphi_n\big(\alpha({\bf u})\big)\big)=\{{\bf e}_1,\ldots,{\bf e}_n\},$$
which yields
$${\rm card}\{\partial X_{\bf p}\}={\rm card}\big\{\partial\big(X_{\bf p}\oplus\varphi_n\big(\alpha({\bf u})\big)\big)\big\}=n.$$

If $N_{K}({\bf u}_{||})$ has form (c) mentioned in Lemma 4.1 and ${\rm card}\{N_{K}({\bf u}_{||})\}=t$, then we can assume 
$$N_{K}(-{\bf u}_{||})=\{{\bf o},{\bf e}_1+{\bf e}_2,\ldots,{\bf e}_1+{\bf e}_t\},$$
without loss of generality. Therefore, by (4.22), we have
$$X_{\bf p}\oplus\varphi_n\big(\alpha({\bf u})\big)=\{{\bf o},{\bf e}_1+{\bf e}_2,\ldots,{\bf e}_1+{\bf e}_t\}.$$
By the definition of $\partial B$, we have
$$\partial\big(X_{\bf p}\oplus\varphi_n\big(\alpha({\bf u})\big)\big)=\{{\bf e}_1,\ldots,{\bf e}_n\}\cup\{{\bf e}_1+{\bf e}_i+{\bf e}_j:\ 2\leq i\leq t,\ i<j\leq n\},$$
which yields
$${\rm card}\{\partial X_{\bf p}\}={\rm card}\big\{\partial\big(X_{\bf p}\oplus\varphi_n\big(\alpha({\bf u})\big)\big)\big\}=n+\binom{n-1}{2}-\binom{n-t}{2}=1+t(n-1)-\binom{t}{2}.$$

If $N_{K}({\bf u}_{||})$ has form (d) mentioned in Lemma 4.1 and ${\rm card}\{N_{K}({\bf u}_{||})\}=2^{t-1}$, then we can assume
$$N_{K}(-{\bf u}_{||})=\Big\{z_1{\bf e}_1+\ldots+z_t{\bf e}_t:\ z_i\in\{0,1\},\ \sum z_i\equiv0\ ({\rm mod}\ 2)\Big\},$$
without loss of generality.  Therefore, by (4.22), we have
$$X_{\bf p}\oplus\varphi_n\big(\alpha({\bf u})\big)=\Big\{z_1{\bf e}_1+\ldots+z_t{\bf e}_t:\ z_i\in\{0,1\},\ \sum z_i\equiv0\ ({\rm mod}\ 2)\Big\}.$$
By the definition of $\partial B$, we have
\begin{eqnarray*}
\scalebox{0.85}{$\displaystyle \partial\big(X_{\bf p}\oplus\varphi_n\big(\alpha({\bf u})\big)\big)$}\hspace{-0.2cm} &= \hspace{-0.2cm}&\scalebox{0.85}{$\displaystyle \Big\{z_1{\bf e}_1+\ldots+z_t{\bf e}_t:\ z_i\in\{0,1\},\ \sum z_i\equiv1\ ({\rm mod}\ 2)\Big\}$}\\
\hspace{-0.2cm} &\cup \hspace{-0.2cm}&\scalebox{0.85}{$\displaystyle \Big\{z_1{\bf e}_1+\ldots+z_t{\bf e}_t+{\bf e}_j:\ z_i\in\{0,1\},\ \sum z_i\equiv0\ ({\rm mod}\ 2),\ t+1\leq j\leq n\Big\}$},
\end{eqnarray*}
which yields
$${\rm card}\{\partial X_{\bf p}\}={\rm card}\big\{\partial\big(X_{\bf p}\oplus\varphi_n\big(\alpha({\bf u})\big)\big)\big\}=2^{t-1}+2^{t-1}(n-t)=2^{t-1}(n-t+1).$$

As a conclusion, Lemma 4.9 is proved.
\end{proof}

\medskip
\noindent
{\bf Lemma 4.10.} {\it For each class $\mathcal{B}\in(P_{K}/2P_{K})\setminus\{{\bf o}\}$, we have
$$c_{\scriptscriptstyle \mathcal{B}}\ {\leq}\left\{
\begin{aligned}
&8,\quad & {\rm if}&\ n=6,\\
&10,\quad & {\rm if}&\ n=7,\\
&35,\quad & {\rm if}&\ n=8,\\
&62,\quad & {\rm if}&\ n=9.\\
\end{aligned}
\right .$$
For $c_{\bf o}$, we have
$$c_{\bf o}\ {\leq}\left\{
\begin{aligned}
&0,\quad & {\rm if}&\ n=6,7,\\
&1,\quad & {\rm if}&\ n=8,\\
&9,\quad & {\rm if}&\ n=9.\\
\end{aligned}
\right .$$}

\begin{proof}
For a class $\mathcal{B}\in(P_K/2P_K)\setminus\{{\bf o}\}$, suppose $\{{\bf p}\in\mathcal{B}: f({\bf p})>0\}=\{\pm{\bf p}_1,\ldots,{\bf p}_r\}$. Then we have
$$c_{\scriptscriptstyle \mathcal{B}}=f({\bf p}_1)+\ldots+f({\bf p}_r).$$
Combining with (4.21), we have
$$2^{n-1}\geq\sum_{i=1}^{r}{\rm card}\{\partial X_{{\bf p}_i}\}=\sum_{i=1}^{r}\Big(\frac{{\rm card}\{\partial X_{{\bf p}_i}\}}{f({\bf p}_i)}\cdot f({\bf p}_i)\Big)\geq\min_{1\leq i\leq r}\Big(\frac{{\rm card}\{\partial X_{{\bf p}_i}\}}{f({\bf p}_i)}\Big)\cdot c_{\scriptscriptstyle \mathcal{B}}.\eqno(4.23)$$

If $n=6$ or $7$, by (2.15), Lemma 4.1 and Lemma 4.4, we have
$$f({\bf p})\leq8$$
holds for all projected points ${\bf p}\in P_K\setminus\{{\bf o}\}$. If there exists a projected point ${\bf p}_i\in\mathcal{B}$ such that
$$f({\bf p}_i)\geq3,$$
then combining with $f({\bf p}_i)\leq8$ and Lemma 4.8 and (4.24), we have
$$c_{\scriptscriptstyle \mathcal{B}}\leq8.\eqno(4.24)$$
If for all the projected points ${\bf p}_i\in\mathcal{B}$, we have
$$f({\bf p}_i)\leq2,$$
then by (2.15), Lemma 4.1 and Lemma 4.9, we have
$${\rm card}\{\partial X_{{\bf p}_i}\}\ {=}\left\{
\begin{aligned}
&n,\quad & {\rm if}&\ f({\bf p}_i)=1,\\
&2n-2,\quad & {\rm if}&\ f({\bf p}_i)=2,\\
\end{aligned}
\right .$$
which yields
$$\min_{1\leq i\leq r}\frac{{\rm card}\{\partial X_{{\bf p}_i}\}}{f({\bf p}_i)}=n-1.$$
Combining with (4.23), we have
$$c_{\scriptscriptstyle \mathcal{B}}\ {\leq}\left\{
\begin{aligned}
&\left\lfloor\frac{32}{6-1}\right\rfloor=6,\quad & {\rm if}&\ n=6,\\
&\left\lfloor\frac{64}{7-1}\right\rfloor=10,\quad & {\rm if}&\ n=7,\\
\end{aligned}
\right .\eqno(4.25)$$
where $\left\lfloor x\right\rfloor$ denote the largest integer which are less than or equal to the real number $x$.

If $n=8$ or $9$, by (2.15), Lemma 4.1, Lemma 4.4 and Lemma 4.9, we have
$$\min_{1\leq i\leq r}\frac{{\rm card}\{\partial X_{{\bf p}_i}\}}{f({\bf p}_i)}\geq\min\Big\{\big\{n-3\big\}\cup\big\{\mbox{$\frac{1}{t}$}+n-1-\mbox{$\frac{t-1}{2}$},\ 1\leq t\leq n\big\}\Big\},$$
which are $29/8$ and $37/9$, respectively. Therefore, by (4.23), we have
$$c_{\scriptscriptstyle \mathcal{B}}\ {\leq}\left\{
\begin{aligned}
&\left\lfloor\frac{128}{29/8}\right\rfloor=35,\quad & {\rm if}&\ n=8,\\
&\left\lfloor\frac{256}{37/9}\right\rfloor=62,\quad & {\rm if}&\ n=9.\\
\end{aligned}
\right .\eqno(4.26)$$

If there exist a lattice point ${\bf u}\in{\rm Min}(L)$ such that $\pi_{\scriptscriptstyle K}({\bf u})\in2P_K\setminus\{{\bf o}\}$, then by Lemma 2.4, we have
$$\mu\big(\alpha({\bf u})\big)\geq6.$$
Combining with (4.6), (4.8) and ${\rm wt}\big(\varphi_n\big(\alpha({\bf u})\big)\big)\leq n$ is even, we have
$$\mu\big(\alpha({\bf u})\big)={\rm wt}\big(\varphi_n\big(\alpha({\bf u})\big)\big)\in\{6,8\}.$$

If ${\rm wt}\big(\varphi_n\big(\alpha({\bf u})\big)\big)=6$, by Lemma 4.2, we can assume
$$\alpha({\bf u})=[{\bf e}_1+\ldots+{\bf e}_6]_K,$$
without loss of generality. Therefore, we have
$$S\big(\alpha({\bf u})\big)=\Big\{\epsilon_1{\bf e}_1+\ldots+\epsilon_6{\bf e}_6:\ \epsilon_i\in\{-1,1\},\ \prod\epsilon_i=1\Big\}.$$
By Lemma 2.4, we have
$${\bf u}+{\bf e}_1+\ldots+{\bf e}_6\in 2L.$$
Furthermore, since
$$\mu\big(\alpha({\bf u})\big)={\rm wt}\big(\varphi_n\big(\alpha({\bf u})\big)\big)=6,$$
for each lattice points ${\bf k}\in S\big(\alpha({\bf u})\big)$, we have
$$\langle{\bf u},{\bf k}\rangle=0,$$
which yields
$$\langle{\bf u},{\bf e}_i\rangle=0,\quad 1\leq i\leq6.$$
Define
$${\bf a}_1={\bf e}_1-{\bf e}_2,\ {\bf a}_2={\bf e}_2-{\bf e}_3,\ {\bf a}_3={\bf e}_3-{\bf e}_4,\ {\bf a}_4={\bf e}_4-{\bf e}_5,\ {\bf a}_5={\bf e}_4+{\bf e}_5$$ 
and
$${\bf a}_6=\mbox{$\frac{1}{2}$}({\bf u}+{\bf e}_1+\ldots+{\bf e}_6).$$
One can verify that 
$$\{{\bf a}_1,\ldots,{\bf a}_6\}\subset L$$
generate a lattice which are equivalent to $E_6$, a contradiction. Therefore, if there exist a lattice point ${\bf u}\in{\rm Min}(L)$ such that $\pi_{\scriptscriptstyle K}({\bf u})\in2P_K\setminus\{{\bf o}\}$, then we have
$${\rm wt}\big(\varphi_n\big(\alpha({\bf u})\big)\big)=8.$$

Since
$${\rm card}\{\varphi_n\big(\alpha({\bf u})\big):\ {\rm wt}\big(\varphi_n\big(\alpha({\bf u})\big)\big)=8\}=\binom{n}{8},$$
combining with Lemma 4.5 and Lemma 4.6, we have
$$c_{\bf o}\leq\binom{n}{8},$$
which yields
$$c_{\bf o}\ {\leq}\left\{
\begin{aligned}
&0,\quad & {\rm if}&\ n=6,7,\\
&1,\quad & {\rm if}&\ n=8,\\
&9,\quad & {\rm if}&\ n=9.\\
\end{aligned}
\right .\eqno(4.27)$$

As a conclusion of (4.24)-(4.27), Lemma 4.10 is proved.
\end{proof}

\medskip
\noindent
{\bf Theorem 1.2.} {\it If $L$ contains $D_6$ and does not contain $E_6$, then
$$s(L)\leq162.$$}
\begin{proof}
If $D_{10}$ is a sublattice of $L$, assume the index is $z$. Then we have
$$z\cdot{\rm det}(L)={\rm det}(D_{10})=2.$$
By the conclusion of \cite{Du01} and Mordell's inequality (see \cite[p.31]{Zo02}), we have
$$\gamma_{10}\leq\gamma_{9}^{9/8}=2^{9/8},$$
where
$$\gamma_n=\max_{{\rm dim}(\Lambda)=n}\frac{m(\Lambda)}{{\rm det}(\Lambda)^{\frac{n}{2}}}$$
denotes the Hermite's constant. Since $L$ is a ten-dimensional lattice with $m(L)=2$, we have
$${\rm det}(L)\geq(2/\gamma_{10})^5\geq2^{-5/8},$$
which yields
$$z\leq3.$$

If $z=1$, by (4.2), we have
$$s(L)=s(D_{10})=90.$$

If $z>1$, choose a lattice point ${\bf u}=(u_1,\ldots,u_{10})\in L\setminus D_{10}$ such that
$$Q({\bf u})=\min_{{\bf v}\in L\setminus D_{10}}Q({\bf v}).$$
Since ${\bf u}\pm{\bf e}_i\pm{\bf e}_j\in L\setminus D_{10}$, we have
$$Q({\bf u})\leq Q({\bf u}\pm{\bf e}_i\pm{\bf e}_j).$$
By expanding, we have
$$|u_i|+|u_j|\leq1,\quad \{i,j\}\subset\{1,\ldots,10\}.\eqno(4.28)$$
Furthermore, if there exist $i\in\{1,\ldots,10\}$ such that
$$|u_i|=1,$$
then clearly we have $u_j=0$ holds for all $j\in\{1,\ldots,10\}\setminus\{i\}$, which yields
$$Q({\bf u})=1<2,$$
a contradiction. Therefore, we have
$$|u_i|<1,\quad 1\leq i\leq10.\eqno(4.29)$$

If $z=2$, then we have 
$$L=D_{10}\cup({\bf u}+D_{10})$$ 
and 
$$2{\bf u}\in D_{10}.$$
Combining with (4.29), we have
$$u_i\in\{0,\pm\mbox{$\frac{1}{2}$}\},\quad 1\leq i\leq10.$$
If $Q({\bf u})>2$, then we have
$$s(L)=s(D_{10})=90.$$
If $Q({\bf u})=2$, we can assume
$${\bf u}=\mbox{$\frac{1}{2}$}({\bf e}_1+\ldots+{\bf e}_8),$$
without loss of generality. Therefore, we have
$$\big\{{\bf v}\in{\bf u}+D_{10}:\ Q({\bf v})=2\big\}=\Big\{\mbox{$\frac{1}{2}$}(\epsilon_1{\bf e}_1+\ldots+\epsilon_8{\bf e}_8):\ \epsilon_i\in\{-1,1\},\ \prod\epsilon_i=1\Big\},$$
which yields
$${\rm card}\big\{{\bf v}\in{\bf u}+D_{10}:\ Q({\bf v})=2\big\}=2^{8-1}=128.$$
Thus, we have
$$s(L)=90+128\cdot\mbox{$\frac{1}{2}$}=154.$$

If $z=3$, then we have 
$$3{\bf u}\in D_{10}.$$ 
Combining with (4.28) and (4.29), we have
$$|u_i|\in\{0,\mbox{$\frac{1}{3}$},\mbox{$\frac{2}{3}$}\},\quad 1\leq i\leq 10$$
and there are at most one of them can be $\frac{2}{3}$. Therefore, we have
$$Q({\bf u})\leq(\mbox{$\frac{2}{3}$})^2+(10-1)\cdot(\mbox{$\frac{1}{3}$})^2=\mbox{$\frac{13}{9}$}<2,$$
which is a contradiction.

As a conclusion, if $D_{10}\subset L$, then we have
$$s(L)\leq154.$$

If $K=D_n\subset L$, $6\leq n\leq9$ and $L$ does not contain $D_{n+1}$ or $E_{6}$, by (2.9), (4.2), Lemma 4.3 and Lemma 4.10, we have: if $n=6$, then
$$s(L)\leq30+(2^4-1)\cdot8=150;$$
if $n=7$, then
$$s(L)\leq42+(2^3-1)\cdot10=112;$$
if $n=8$, then
$$s(L)\leq56+1+(2^2-1)\cdot35=162;$$
if $n=9$, then
$$s(L)\leq72+9+(2^1-1)\cdot62=143.$$

As a conclusion, if $L$ contains $D_6$ and does not contain $E_6$, then we have
$$s(L)\leq162,$$
Theorem 1.2 is proved.
\end{proof}

\vspace{1cm}
\noindent
{\LARGE\bf 5. Proof of Theorem 1.3}

\bigskip
\noindent
In this section, we assume $K=D_5\subset L$ and $L$ does not contain $E_6$ or $D_6$. By Lemma 2.2 and (4.4), we have $K$ is saturated in $L$.

\medskip
\noindent
{\bf Lemma 5.1.} {\it For a class $\mathcal{B}\in(P_K/2P_K)\setminus\{{\bf o}\}$, if there exist a projected point ${\bf p}\in\mathcal{B}$ such that
$$F_{\bf p}\neq\emptyset,$$
then we have
$$c_{\scriptscriptstyle \mathcal{B}}=f({\bf p}).$$}
\begin{proof}
On the contrary, suppose there exist two projected points ${\bf p},{\bf q}\in\mathcal{B}$ such that ${\bf p}\neq\pm{\bf q}$ and
$$F_{\bf p}\neq\emptyset,\quad F_{\bf q}\neq\emptyset.$$
Choose two lattice points ${\bf u}\in F_{\bf p}$ and ${\bf v}\in F_{\bf q}$, combining with Lemma 2.4 and Table 7, we have
$$\mu\big(\alpha({\bf u})+\alpha({\bf v})\big)=4.$$
Thus, there exist four pairs of vectors
$$\{\pm{\bf k}_1,\pm{\bf k}_2,\pm{\bf k}_3,\pm{\bf k}_4\}\subset S\big(\alpha({\bf u})+\alpha({\bf v})\big)$$
such that
$$\langle{\bf k}_i,{\bf k}_j\rangle=0,\qquad \{i,j\}\subset\{1,2,3,4\}.$$
By Lemma 2.4, we have
$${\bf u}+{\bf v}+{\bf k}_i\in2L,\qquad 1\leq i\leq4.$$
Furthermore, by Lemma 2.4, we have
$$\langle{\bf u},{\bf v}\rangle=0$$
and
$$\langle{\bf u},{\bf k}_i\rangle=0,\quad \langle{\bf v},{\bf k}_i\rangle=0,\qquad 1\leq i\leq4.$$
Therefore, we have
$$Q(\mbox{$\frac{{\bf k}_1}{2}$})=Q(\mbox{$\frac{{\bf k}_2}{2}$})=Q(\mbox{$\frac{{\bf k}_3}{2}$})=Q(\mbox{$\frac{{\bf k}_4}{2}$})=Q(\mbox{$\frac{{\bf u}+{\bf v}}{2}$})=Q(\mbox{$\frac{{\bf u}-{\bf v}}{2}$})=1$$
and they are pairwise orthogonal. Combining with
$$\Big\{\mbox{$\pm\frac{{\bf k}_i}{2}$}\mbox{$\pm\frac{{\bf k}_j}{2}$},\pm\mbox{$\frac{{\bf k}_i}{2}$}\mbox{$\pm\frac{{\bf u}+{\bf v}}{2}$},\pm\mbox{$\frac{{\bf k}_i}{2}$}\mbox{$\pm\frac{{\bf u}-{\bf v}}{2}$},\pm{\bf u},\pm{\bf v}\Big\}\subset L,$$
we have
$$D_6\subset L,$$
a contradiction.

Therefore, for a class $\mathcal{B}\in(P_K/2P_K)\setminus\{{\bf o}\}$, if there exist a projected point ${\bf p}\in\mathcal{B}$ such that
$$F_{\bf p}\neq\emptyset,$$
then we have
$$c_{\scriptscriptstyle \mathcal{B}}=f({\bf p}).$$
Lemma 5.1 is proved.
\end{proof}

For a projected point ${\bf p}\in P_K\setminus\{{\bf o}\}$, a point $\boldsymbol{\epsilon}=(\epsilon_1,\ldots,\epsilon_5)\in\{-1,1\}^5$ and a real number $h$ such that $\frac{1}{2}<h<1$ and $Q({\bf p})=-5h^2+8h-2$, define
$$V_{\boldsymbol{\epsilon},h}({\bf p})=\{{\bf u}_i:\ {\bf u}_i=\epsilon_i{\bf e}_i-(1-h)\boldsymbol{\epsilon}+{\bf p},\ 1\leq i\leq5\}.$$
If $V_{\boldsymbol{\epsilon},h}({\bf p})\subset L$, then we call $\mathcal{B}=[{\bf p}]_{P_K}$ a {\it $V$-class} with coefficients $(\boldsymbol{\epsilon},h)$. By $\pi_{\scriptscriptstyle K}({\bf u}_i)={\bf p}$ and (2.12), we have
$$\alpha({\bf u}_i)+\alpha({\bf u}_1)=[{\bf u}_i-{\bf u}_1]_K=[\epsilon_i{\bf e}_i-\epsilon_1{\bf e}_1]_K.$$
By the definition of $\varphi_5$ (see (4.5) for $n=5$), we have
$$\varphi_5\big(\alpha({\bf u}_i)\big)=\big(\varphi_5\big(\alpha({\bf u}_1)\big)\oplus{\bf e}_1\big)\oplus{\bf e}_i,\qquad 1\leq i\leq5.\eqno(5.1)$$

For a projected point ${\bf p}\in P_K\setminus\{{\bf o}\}$, a number $j\in\{1,\ldots,5\}$, a number $\delta\in\{-1,1\}$ and a real number $-\frac{1}{2}<t<\frac{1}{2}$ such that $Q({\bf p})=1-t^2$, define
$$T_{j,\delta,t}({\bf p})=\Big\{{\bf u}:\ {\bf u}=t{\bf e}_j+\frac{1}{2}\sum_{i\neq j}\delta_i{\bf e}_i+{\bf p},\ \delta_i\in\{-1,1\},\ \prod_{i\neq j}\delta_i=\delta\Big\},$$
where $i\neq j$ denotes $i\in\{1,\ldots,5\}\setminus\{j\}$. If $T_{j,\delta,t}({\bf p})\subset L$, then we call $\mathcal{B}=[{\bf p}]_{P_K}$ a {\it $T$-class} with coefficients $(j,\delta,t)$. For two lattice points 
$${\bf u}=t{\bf e}_j+\frac{1}{2}\sum_{i\neq j}\delta_i{\bf e}_i+{\bf p}\in T_{j,\delta,t}({\bf p})$$
and
$${\bf u}'=t{\bf e}_j+\frac{1}{2}\sum_{i\neq j}\delta'_i{\bf e}_i+{\bf p}\in T_{j,\delta,t}({\bf p}),$$
we have $\pi_{\scriptscriptstyle K}({\bf u})=\pi_{\scriptscriptstyle K}({\bf u}')={\bf p}$. Therefore, by (2.12), we have
$$\alpha({\bf u})+\alpha({\bf u}')=\big[{\bf u}-{\bf u}'\big]_K=\Big[\frac{1}{2}\sum_{i\neq j}(\delta_i-\delta'_i){\bf e}_i\Big]_K.$$
By the definition of $T_{j,\delta,t}({\bf p})$, we have 
$$\delta_i-\delta'_i\in\{0,-2,2\},\qquad i\neq j$$
and the numbers of $i$ such that $\delta_i-\delta'_i\in\{-2,2\}$ is even. Thus, by the definition of $\varphi_5$, we have
$$\big\{\varphi_5\big(\alpha({\bf u})\big):\ {\bf u}\in T_{j,\delta,t}({\bf p})\big\}=\varphi_5\big(\alpha({\bf u}')\big)\oplus\scalebox{0.9}{$\displaystyle \big\{{\bf b}=(b_1,\ldots,b_5)\in\mathbb{F}_2^5:\ b_j=0,\ {\rm wt}({\bf b})\ {\rm is\ even}\big\}$}$$
holds for arbitrary lattice points ${\bf u}'\in T_{j,\delta,t}({\bf p})$. Therefore, we have
$$\big\{\varphi_5\big(\alpha({\bf u})\big):\ {\bf u}\in T_{j,\delta,t}({\bf p})\big\}=\big\{{\bf b}\in\mathbb{F}_2^5:\ b_j=0,\ {\rm wt}({\bf b})\ {\rm is\ even}\big\}\eqno(5.2)$$
or
$$\big\{\varphi_5\big(\alpha({\bf u})\big):\ {\bf u}\in T_{j,\delta,t}({\bf p})\big\}=\big\{{\bf b}\in\mathbb{F}_2^5:\ b_j=1,\ {\rm wt}({\bf b})\ {\rm is\ even}\big\}.\eqno(5.3)$$

\medskip
\noindent
{\bf Lemma 5.2.} {\it For a class $\mathcal{B}\in(P_K/2P_K)\setminus\{{\bf o}\}$, we have
$$c_{\scriptscriptstyle \mathcal{B}}\ {=}\left\{
\begin{aligned}
&8,\quad \hspace{-0.8cm}& {\rm if}&\ \mathcal{B}\ {\rm is\ a}\ T {\text -}{\rm class},\\
&5,\quad \hspace{-0.8cm}& {\rm if}&\ \mathcal{B}\ {\rm is\ a}\ V {\text -}{\rm class},\\
&c\leq4,\quad \hspace{-0.8cm}& \text{\hphantom{{\rm otherwise}}\llap{\rlap{{\rm otherwise,}}\hphantom{if}}}&\\
\end{aligned}
\right .$$}
\begin{proof}
For a class $\mathcal{B}\in(P_K/2P_K)\setminus\{{\bf o}\}$ such that $c_{\scriptscriptstyle \mathcal{B}}\geq5$, by Lemma 5.1, there exist a projected point ${\bf p}\in\mathcal{B}$ such that
$$f({\bf p})=c_{\scriptscriptstyle \mathcal{B}}\geq5.$$
By (2.15), Lemma 4.1 and the proof of Lemma 4.4, we have
$$f({\bf p})=5\ {\rm or}\ 8.$$

Choose a lattice point ${\bf u}\in F_{\bf p}$. If $f({\bf p})=8$, by (2.15) and Lemma 4.1, we may assume
$${\bf u}_{||}=t{\bf e}_j+\mbox{$\frac{1}{2}$}(\delta{\bf e}_{i_1}+{\bf e}_{i_2}+{\bf e}_{i_3}+{\bf e}_{i_4})$$
and
$$N_K({\bf u}_{||})=\scalebox{0.88}{$\displaystyle \Big\{z_{i_1}{\bf e}_{i_1}+z_{i_2}{\bf e}_{i_2}+z_{i_3}{\bf e}_{i_3}+z_{i_4}{\bf e}_{i_4}:\ z_{i_1}\in\{0,\delta\},\ z_{i_2},z_{i_3},z_{i_4}\in\{0,1\},\ \sum z_{i_k}\equiv0\ ({\rm mod}\ 2)\Big\}$},$$
where $\{j,i_1,i_2,i_3,i_4\}=\{1,2,3,4,5\}$, $\delta\in\{-1,1\}$ and $-\frac{1}{2}<t<\frac{1}{2}$.
By Lemma 2.1, we have
$$F_{\bf p}=-N_K({\bf u}_{||})+{\bf u}=\Big\{{\bf u}:\ {\bf u}=t{\bf e}_j+\frac{1}{2}\sum_{i\neq j}\delta_i{\bf e}_i+{\bf p},\ \delta_i\in\{-1,1\},\ \prod_{i\neq j}\delta_i=\delta\Big\}.$$
Combining with
\begin{eqnarray*}
Q({\bf p})=2-(t^2+4\cdot\mbox{$\frac{1}{4}$})\hspace{-0.2cm} &= \hspace{-0.2cm}
&1-t^2,
\end{eqnarray*}
we have $F_{\bf p}=T_{j,\delta,t}({\bf p})$. Thus, $\mathcal{B}$ is a $T$-class.

If $f({\bf p})=5$, by (2.15) and Lemma 4.1, we may assume
$${\bf u}_{||}=h\epsilon_1{\bf e}_1-\sum_{i=2}^{5}(1-h)\epsilon_i{\bf e}_i,\qquad \mbox{$\frac{1}{2}$}<h<1$$
and
$$N_K({\bf u}_{||})=\{{\bf o},\ \epsilon_1{\bf e}_1-\epsilon_2{\bf e}_2,\ldots,\epsilon_1{\bf e}_1-\epsilon_5{\bf e}_5\},$$
where $(\epsilon_1,\ldots,\epsilon_5)\in\{1,\ldots,5\}$. By Lemma 2.1, we have
$$F_{\bf p}=-N_K({\bf u}_{||})+{\bf u}=\{{\bf u}_i:\ {\bf u}_i=\epsilon_i{\bf e}_i-(1-h)\boldsymbol{\epsilon}+{\bf p},\ 1\leq i\leq5\},$$
where $\boldsymbol{\epsilon}=(\epsilon_1,\ldots,\epsilon_5)$.
Combining with
\begin{eqnarray*}
Q({\bf p})=2-\big(h^2+4(1-h)^2\big)\hspace{-0.2cm} &= \hspace{-0.2cm}
&-5h^2+8h-2,
\end{eqnarray*}
we have $F_{\bf p}=V_{\boldsymbol{\epsilon},h}({\bf p})$. Thus, $\mathcal{B}$ is a $V$-class.

As a conclusion, we have
$$c_{\scriptscriptstyle \mathcal{B}}\ {=}\left\{\begin{aligned}
&8,\quad \hspace{-0.8cm}& {\rm if}&\ \mathcal{B}\ {\rm is\ a}\ T {\text -}{\rm class},\\
&5,\quad \hspace{-0.8cm}& {\rm if}&\ \mathcal{B}\ {\rm is\ a}\ V {\text -}{\rm class},\\
&c\leq4,\quad \hspace{-0.8cm}& \text{\hphantom{{\rm otherwise}}\llap{\rlap{{\rm otherwise,}}\hphantom{if}}}&\\
\end{aligned}
\right .$$
Lemma 5.2 is proved.
\end{proof}

\medskip
\noindent
{\bf Lemma 5.3.} {\it If there exist a projected point ${\bf p}\in P_K\setminus\{{\bf o}\}$, a number $j\in\{1,\ldots,5\}$, a number $\delta\in\{-1,1\}$ and a real number $-\frac{1}{2}<t<\frac{1}{2}$ such that
$$F_{\bf p}=T_{j,\delta,t}({\bf p}),$$
then for every projected point ${\bf q}\in P_K\setminus\{{\bf o}\}$ such that ${\bf q}\neq\pm{\bf p}$ and every real number $-\frac{1}{2}<t'<\frac{1}{2}$, we have
$$F_{\bf q}\neq T_{j,\delta,t'}({\bf q}).$$}
\begin{proof}
On the contrary, suppose there exist a projected point ${\bf q}\in P_K\setminus\{{\bf o}\}$ and a real number $-\frac{1}{2}<t'<\frac{1}{2}$ such that ${\bf q}\neq\pm{\bf p}$ and
$$F_{\bf q}=T_{j,\delta,t'}({\bf q}).$$
By the definition of $T$-class, there exist four pairwise orthogonal points $\{{\bf k}_1,\ldots,{\bf k}_4\}$ such that
$$F_{\bf p}=t{\bf e}_j+\{\pm{\bf k}_1,\pm{\bf k}_2,\pm{\bf k}_3,\pm{\bf k}_4\}+{\bf p}$$
and
$$F_{\bf q}=t'{\bf e}_j+\{\pm{\bf k}_1,\pm{\bf k}_2,\pm{\bf k}_3,\pm{\bf k}_4\}+{\bf q},$$
where
$$Q(t{\bf e}_j+{\bf p})=Q(t'{\bf e}_j+{\bf q})=Q({\bf k}_1)=Q({\bf k}_2)=Q({\bf k}_3)=Q({\bf k}_4)=1.\eqno(5.4)$$
Furthermore, we have $\{t{\bf e}_j+{\bf p},{\bf k}_1,{\bf k}_2,{\bf k}_3,{\bf k}_4\}$ are pairwise orthogonal, $\{t'{\bf e}_j+{\bf q},{\bf k}_1,{\bf k}_2,{\bf k}_3,$ ${\bf k}_4\}$ are pairwise orthogonal and
$$\{\pm{\bf k}_{i_1}\pm{\bf k}_{i_2}\}\subset L,\qquad \{i_1,i_2\}\subset\{1,2,3,4\}.$$

Clearly, we have
$$(t{\bf e}_j+{\bf p})\pm(t'{\bf e}_j+{\bf q})\in F_{\bf p}\pm F_{\bf q}\subset L.$$
Combining with $t{\bf e}_j+{\bf p}\neq\pm(t'{\bf e}_j+{\bf q})$, we have
$$Q\big((t{\bf e}_j+{\bf p})\pm(t'{\bf e}_j+{\bf q})\big)=2\pm2\langle t{\bf e}_j+{\bf p},t'{\bf e}_j+{\bf q}\rangle$$
is greater than or equal to $m(L)=2$, which yields
$$\langle t{\bf e}_j+{\bf p},t'{\bf e}_j+{\bf q}\rangle=0.$$
Combining with (5.4) and
$$\{\pm(t{\bf e}_j+{\bf p})\pm(t'{\bf e}_j+{\bf q}),\pm(t{\bf e}_j+{\bf p})\pm{\bf k}_i,\pm(t'{\bf e}_j+{\bf q})\pm{\bf k}_i\}\subset L,\qquad 1\leq i\leq4,$$
we have $D_6\subset L$, which is a contradiction.

Therefore, for every projected point ${\bf q}\in P_K\setminus\{{\bf o}\}$ such that ${\bf q}\neq\pm{\bf p}$ and every real number $-\frac{1}{2}<t'<\frac{1}{2}$, we have
$$F_{\bf q}\neq T_{j,\delta,t'}({\bf q}).$$
Lemma 5.3 is proved.
\end{proof}

\medskip
\noindent
{\bf Lemma 5.4.} {\it If there exist three projected point ${\bf p}_1,{\bf p}_2,{\bf p}_3\in P_K\setminus\{{\bf o}\}$, three points $\boldsymbol{\epsilon},\boldsymbol{\epsilon}',\boldsymbol{\epsilon}''\in\{-1,1\}^5$ and three real numbers $\frac{1}{2}<h_1,h_2,h_3<1$ such that $[{\bf p}_1]_{P_K}+[{\bf p}_2]_{P_K}+[{\bf p}_3]_{P_K}={\bf o}$
and
$$F_{{\bf p}_1}=V_{\boldsymbol{\epsilon},h_1}({\bf p}_1),\ F_{{\bf p}_2}=V_{\boldsymbol{\epsilon}',h_2}({\bf p}_2),\ F_{{\bf p}_3}=V_{\boldsymbol{\epsilon}'',h_3}({\bf p}_3),$$
then by choose the signs of ${\bf p}_1,{\bf p}_2,{\bf p}_3$, we can make them satisfy
$${\bf p}_1+{\bf p}_2+{\bf p}_3={\bf o}$$
and
$$\boldsymbol{\epsilon}=\boldsymbol{\epsilon}'=\boldsymbol{\epsilon}''.$$
Furthermore, we have
$$h_1+h_2+h_3=2.$$}
\begin{proof}
Denote $\boldsymbol{\epsilon}=(\epsilon_1,\ldots,\epsilon_5)$, $\boldsymbol{\epsilon}'=(\epsilon'_1,\ldots,\epsilon'_5)$ and $\boldsymbol{\epsilon}''=(\epsilon''_1,\ldots,\epsilon''_5)$. By the definition of $V$-class, we have $F_{{\bf p}_1}=\{{\bf u}_1,\ldots,{\bf u}_5\}$, $F_{{\bf p}_2}=\{{\bf u}'_1,\ldots,{\bf u}'_5\}$ and $F_{{\bf p}_3}=\{{\bf u}''_1,\ldots,{\bf u}''_5\}$, where
$${\bf u}_i=\epsilon_i{\bf e}_i-(1-h_1)\boldsymbol{\epsilon}+{\bf p}_1,$$
$${\bf u}'_i=\epsilon'_i{\bf e}_i-(1-h_2)\boldsymbol{\epsilon}'+{\bf p}_2$$
and
$${\bf u}''_i=\epsilon''_i{\bf e}_i-(1-h_3)\boldsymbol{\epsilon}''+{\bf p}_3.$$

Suppose 
$$\pm{\bf p}_1\pm{\bf p}_2\pm{\bf p}_3\neq{\bf o}.\eqno(5.5)$$ 
Define
$${\bf b}_1=\varphi_5\big(\alpha({\bf u}_1)\big)\oplus{\bf e}_1,\ {\bf b}_2=\varphi_5\big(\alpha({\bf u}'_1)\big)\oplus{\bf e}_1,\ {\bf b}_3=\varphi_5\big(\alpha({\bf u}''_1)\big)\oplus{\bf e}_1.$$
By (5.1), we have
$$\varphi_5\big(\alpha({\bf u}_{i})\big)={\bf b}_1\oplus{\bf e}_{i},\ \varphi_5\big(\alpha({\bf u}'_{i})\big)={\bf b}_2\oplus{\bf e}_{i},\ \varphi_5\big(\alpha({\bf u}''_{i})\big)={\bf b}_3\oplus{\bf e}_{i}.$$
Therefore, for $i_1,i_2,i_3\in\{1,\ldots,5\}$, we have
$$\varphi_5\big(\alpha({\bf u}_{i_1})+\alpha({\bf u}'_{i_2})+\alpha({\bf u}''_{i_3})\big)={\bf b}_1\oplus{\bf b}_2\oplus{\bf b}_3\oplus{\bf e}_{i_1}\oplus{\bf e}_{i_2}\oplus{\bf e}_{i_3}.\eqno(5.6)$$
It is clear that both ${\rm wt}({\bf b}_1),{\rm wt}({\bf b}_2)$ and ${\rm wt}({\bf b}_3)$ are odd. Thus, we have
$${\rm wt}({\bf b}_1\oplus{\bf b}_2\oplus{\bf b}_3)\in\{1,3,5\}.$$

If ${\rm wt}({\bf b}_1\oplus{\bf b}_2\oplus{\bf b}_3)=1$, then there exist a number $i\in\{1,\ldots,5\}$ such that
$${\bf b}_1\oplus{\bf b}_2\oplus{\bf b}_3={\bf e}_i.$$ 
Choose a number $i_1=i_2=i_3\in\{1,\ldots,5\}\setminus\{i\}$, by (5.6), we have
$$\varphi_5\big(\alpha({\bf u}_{i_1})+\alpha({\bf u}'_{i_2})+\alpha({\bf u}''_{i_3})\big)={\bf e}_i+{\bf e}_{i_1}.$$
Therefore, by Lemma 4.2, we have
$${\bf e}_i+{\bf e}_{i_1}\in\alpha({\bf u}_{i_1})+\alpha({\bf u}'_{i_2})+\alpha({\bf u}''_{i_3})$$
or
$${\bf e}_i-{\bf e}_{i_1}\in\alpha({\bf u}_{i_1})+\alpha({\bf u}'_{i_2})+\alpha({\bf u}''_{i_3}).$$
Combining with Lemma 2.4 and (5.5), we have
$$\mu\big(\alpha({\bf u}_{i_1})+\alpha({\bf u}'_{i_2})+\alpha({\bf u}''_{i_3})\big)=2$$
and
$$\langle{\bf k},{\bf u}_{i_1}\rangle=0$$
holds for all lattice points ${\bf k}\in S\big(\alpha({\bf u}_{i_1})+\alpha({\bf u}'_{i_2})+\alpha({\bf u}''_{i_3})\big)$. However, since $\frac{1}{2}<h_1<1$, we have
$$\langle{\bf e}_i\pm{\bf e}_{i_1},{\bf u}_{i_1}\rangle=\pm h_1\epsilon_{i_1}-(1-h_1)\epsilon_i\neq0,$$
which is a contradiction.

If ${\rm wt}({\bf b}_1\oplus{\bf b}_2\oplus{\bf b}_3)=3$, then there exist three different numbers $\{i,j,k\}\subset\{1,\ldots,5\}$ such that
$${\bf b}_1\oplus{\bf b}_2\oplus{\bf b}_3={\bf e}_i+{\bf e}_j+{\bf e}_k.$$
Choose numbers $i_1=i$, $i_2=j$ and $i_3\in\{1,\ldots,5\}\setminus\{i,j,k\}$. By (5.6), we have
$$\varphi_5\big(\alpha({\bf u}_{i_1})+\alpha({\bf u}'_{i_2})+\alpha({\bf u}''_{i_3})\big)={\bf e}_{k}+{\bf e}_{i_3}.$$
Therefore, by Lemma 4.2, we have
$${\bf e}_{k}+{\bf e}_{i_3}\in\alpha({\bf u}_{i_1})+\alpha({\bf u}'_{i_2})+\alpha({\bf u}''_{i_3})$$
or
$${\bf e}_{k}-{\bf e}_{i_3}\in\alpha({\bf u}_{i_1})+\alpha({\bf u}'_{i_2})+\alpha({\bf u}''_{i_3}).$$
Combining with Lemma 2.4 and (5.5), we have
$$\mu\big(\alpha({\bf u}_{i_1})+\alpha({\bf u}'_{i_2})+\alpha({\bf u}''_{i_3})\big)=2$$
and
$$\langle{\bf k},{\bf u}''_{i_3}\rangle=0$$
holds for all lattice points ${\bf k}\in S\big(\alpha({\bf u}_{i_1})+\alpha({\bf u}'_{i_2})+\alpha({\bf u}''_{i_3})\big)$. However, since $\frac{1}{2}<h_3<1$, we have
$$\langle{\bf e}_{k}\pm{\bf e}_{i_3},{\bf u}''_{i_3}\rangle=\pm h_3\epsilon''_{i_3}-(1-h_3)\epsilon''_k\neq0,$$
which is a contradiction.

If ${\rm wt}({\bf b}_1\oplus{\bf b}_2\oplus{\bf b}_3)=5$, then we have
$${\bf b}_1\oplus{\bf b}_2\oplus{\bf b}_3={\bf e}_1+\ldots+{\bf e}_5.$$
Suppose $\{i_1,\ldots,i_5\}=\{1,\ldots,5\}$. For arbitrary three different numbers $\{i_1,i_2,i_3\}\subset\{1,\ldots,5\}$, by (5.6), we have
$$\varphi_5\big(\alpha({\bf u}_{i_1})+\alpha({\bf u}'_{i_2})+\alpha({\bf u}''_{i_3})\big)={\bf e}_{i_4}+{\bf e}_{i_5}.$$
Therefore, by Lemma 4.2, we have
$${\bf e}_{i_4}+{\bf e}_{i_5}\in\alpha({\bf u}_{i_1})+\alpha({\bf u}'_{i_2})+\alpha({\bf u}''_{i_3})$$
or
$${\bf e}_{i_4}-{\bf e}_{i_5}\in\alpha({\bf u}_{i_1})+\alpha({\bf u}'_{i_2})+\alpha({\bf u}''_{i_3}).$$
Combining with Lemma 2.4 and (5.5), we have
$$\mu\big(\alpha({\bf u}_{i_1})+\alpha({\bf u}'_{i_2})+\alpha({\bf u}''_{i_3})\big)=2,$$
$\{{\bf u}_{i_1},{\bf u}'_{i_2},{\bf u}''_{i_3}\}$ are pairwise orthogonal and
$$\langle{\bf k},{\bf u}_{i_1}\rangle=\langle{\bf k},{\bf u}'_{i_2}\rangle=\langle{\bf k},{\bf u}''_{i_3}\rangle=0$$
holds for all lattice points ${\bf k}\in S\big(\alpha({\bf u}_{i_1})+\alpha({\bf u}'_{i_2})+\alpha({\bf u}''_{i_3})\big)$.
Since
$$\langle{\bf e}_{i_4}\pm{\bf e}_{i_5},{\bf u}_{i_1}\rangle=-(1-h_1)\epsilon_{i_4}\mp(1-h_1)\epsilon_{i_5},$$
$$\langle{\bf e}_{i_4}\pm{\bf e}_{i_5},{\bf u}'_{i_2}\rangle=-(1-h_2)\epsilon'_{i_4}\mp(1-h_2)\epsilon'_{i_5},$$
$$\langle{\bf e}_{i_4}\pm{\bf e}_{i_5},{\bf u}''_{i_3}\rangle=-(1-h_3)\epsilon''_{i_4}\mp(1-h_3)\epsilon''_{i_5},$$
we have
$$\epsilon_{i_4}\epsilon_{i_5}=\epsilon'_{i_4}\epsilon'_{i_5}=\epsilon''_{i_4}\epsilon''_{i_5}$$
holds for all $\{i_4,i_5\}\subset\{1,\ldots,5\}$. Therefore, we have
$$\{\pm\boldsymbol{\epsilon}\}=\{\pm\boldsymbol{\epsilon}'\}=\{\pm\boldsymbol{\epsilon}''\}.$$
Since $V_{\boldsymbol{\epsilon},h}({\bf p})=-V_{-\boldsymbol{\epsilon},h}(-{\bf p})$, by choose the signs of ${\bf p}_1,{\bf p}_2,{\bf p}_3$ and choose the signs of ${\bf e}_1,\ldots,{\bf e}_5$, we may assume
$$\boldsymbol{\epsilon}=\boldsymbol{\epsilon}'=\boldsymbol{\epsilon}''={\bf e}_1+\ldots+{\bf e}_5,$$
without loss of generality. In this scenario, for arbitrary two different numbers $\{i_4,i_5\}\subset\{1,\ldots,5\}$, we have
$${\bf e}_{i_4}-{\bf e}_{i_5}\in S\big(\alpha({\bf u}_{i_1})+\alpha({\bf u}'_{i_2})+\alpha({\bf u}''_{i_3})\big)$$
and
$$\langle{\bf e}_{i_4}-{\bf e}_{i_5},{\bf u}_{i_1}\rangle=\langle{\bf e}_{i_4}-{\bf e}_{i_5},{\bf u}'_{i_2}\rangle=
\langle{\bf e}_{i_4}-{\bf e}_{i_5},{\bf u}''_{i_3}\rangle=0.$$
Without loss of generality, we assume $h_3\geq h_1,h_2$. Define
$${\bf u}=\mbox{$\frac{1}{2}$}({\bf u}_{i_1}+{\bf u}'_{i_2}-{\bf u}''_{i_3}+{\bf e}_{i_4}-{\bf e}_{i_5}).$$
By Lemma 2.4, we have ${\bf u}\in L$. By expanding, we have
$$Q({\bf u})=\mbox{$\frac{1}{4}$}\big(Q({\bf u}_{i_1})+Q({\bf u}'_{i_2})+Q({\bf u}''_{i_3})+Q({\bf e}_{i_4}-{\bf e}_{i_5})\big)=2.$$
By the definition of ${\bf u}$, we have
$$\langle{\bf u},{\bf e}_{i_3}\rangle=\mbox{$\frac{1}{2}$}\big(-(1-h_1)-(1-h_2)-h_3\big)=\mbox{$\frac{1}{2}$}(h_1+h_2-h_3-2)$$
and
$$\langle{\bf u},{\bf e}_{i_5}\rangle=\mbox{$\frac{1}{2}$}\big(-(1-h_1)-(1-h_2)+(1-h_3)-1\big)=\mbox{$\frac{1}{2}$}(h_1+h_2-h_3-2),$$
which yields
\begin{eqnarray*}
Q({\bf u}+{\bf e}_{i_3}+{\bf e}_{i_5})-Q({\bf u})\hspace{-0.2cm} &= \hspace{-0.2cm}
&2\langle{\bf u},{\bf e}_{i_3}+{\bf e}_{i_5}\rangle+Q({\bf e}_{i_3}+{\bf e}_{i_5})\\
\hspace{-0.2cm} &= \hspace{-0.2cm}&2(h_1+h_2-h_3-2)+2\\
\hspace{-0.2cm} &\leq \hspace{-0.2cm}&2(h_3-1)\\
\hspace{-0.2cm} &< \hspace{-0.2cm}&0.
\end{eqnarray*}
Since 
$$\pi_{\scriptscriptstyle K}({\bf u}+{\bf e}_{i_3}+{\bf e}_{i_5})=\mbox{$\frac{1}{2}$}({\bf p}_1+{\bf p}_2-{\bf p}_3)\neq{\bf o},$$ 
we have ${\bf u}+{\bf e}_{i_3}+{\bf e}_{i_5}\in L\setminus\{{\bf o}\}$, which is contradicts
$$Q({\bf u}+{\bf e}_{i_3}+{\bf e}_{i_5})<Q({\bf u})=2.$$

As a conclusion, we have (5.5) is impossible. In other words, by choose the signs of ${\bf p}_1,{\bf p}_2,{\bf p}_3$, we can make them satisfy
$${\bf p}_1+{\bf p}_2+{\bf p}_3={\bf o}.\eqno(5.7)$$

Suppose (5.7) holds. For an arbitrary number $i\in\{1,\ldots,5\}$, we have
$${\bf u}_i+{\bf u}'_i+{\bf u}''_i=(\epsilon_i+\epsilon'_i+\epsilon''_i){\bf e}_i-\big((1-h_1)\boldsymbol{\epsilon}+(1-h_2)\boldsymbol{\epsilon}'+(1-h_3)\boldsymbol{\epsilon}''\big)$$
and
$$\pi_{\scriptscriptstyle K}({\bf u}_i+{\bf u}'_i+{\bf u}''_i)={\bf o}.$$
Therefore, we have ${\bf u}_i+{\bf u}'_i+{\bf u}''_i\in K$, which yields
$$(1-h_1)\boldsymbol{\epsilon}+(1-h_2)\boldsymbol{\epsilon}'+(1-h_3)\boldsymbol{\epsilon}''\in K+{\bf e}_1.\eqno(5.8)$$

If there exist a number $j\in\{1,\ldots,5\}$ such that
$$\epsilon_j=\epsilon'_j=\epsilon''_j$$
does not hold, then by choose the signs of ${\bf e}_j$, we assume 
$$\epsilon_j=\epsilon'_j=1,\quad \epsilon''_j=-1,$$
without loss of generality. By (5.8), we have
$$\big\langle(1-h_1)\boldsymbol{\epsilon}+(1-h_2)\boldsymbol{\epsilon}'+(1-h_3)\boldsymbol{\epsilon}'',{\bf e}_j\big\rangle=1-h_1+1-h_2-(1-h_3)\in\mathbb{Z}.$$
Combining with $\frac{1}{2}<h_1,h_2,h_3<1$, we have
$$\big\langle(1-h_1)\boldsymbol{\epsilon}+(1-h_2)\boldsymbol{\epsilon}'+(1-h_3)\boldsymbol{\epsilon}'',{\bf e}_j\big\rangle=1+h_3-h_1-h_2=0,\eqno(5.9)$$
which yields
$$(1-h_1)+(1-h_2)+(1-h_3)=2-2h_3.$$
Since $2-2h_3$ cannot be an integer, for each number $i\in\{1,\ldots,5\}$, by (5.8), we have
$$\epsilon_i=\epsilon'_i=\epsilon''_i$$
does not hold. Thus, similar to (5.9), we have
$$\big\langle(1-h_1)\boldsymbol{\epsilon}+(1-h_2)\boldsymbol{\epsilon}'+(1-h_3)\boldsymbol{\epsilon}'',{\bf e}_i\big\rangle=0$$
holds for all $i\in\{1,\ldots,5\}$. Therefore, we have
$$(1-h_1)\boldsymbol{\epsilon}+(1-h_2)\boldsymbol{\epsilon}'+(1-h_3)\boldsymbol{\epsilon}''={\bf o},$$
which contradicts (5.8).

Therefore, we have
$$\boldsymbol{\epsilon}=\boldsymbol{\epsilon}'=\boldsymbol{\epsilon}''.$$
Thus, for arbitrary $i\in\{1,\ldots,5\}$, by (5.8) we have
$$\big\langle(1-h_1)\boldsymbol{\epsilon}+(1-h_2)\boldsymbol{\epsilon}'+(1-h_3)\boldsymbol{\epsilon}'',{\bf e}_i\big\rangle=\pm\big((1-h_1)+(1-h_2)+(1-h_3)\big)\in\mathbb{Z}.$$
Combining with $\frac{1}{2}<h_1,h_2,h_3<1$, we have
$$h_1+h_2+h_3=2.$$

As a conclusion, Lemma 5.4 is proved.
\end{proof}

For a point $\boldsymbol{\epsilon}=\sum_{i=1}^{5}\epsilon_i{\bf e}_i\in\{-1,1\}^5$, define
$$\tau_j(\boldsymbol{\epsilon})=-\epsilon_j{\bf e}_j+\sum_{i\neq j}\epsilon_i{\bf e}_i.$$

\medskip
\noindent
{\bf Lemma 5.5.} {\it If there exist two projected points ${\bf p}_1,{\bf p}_2\in P_K\setminus\{{\bf o}\}$, a number $j\in\{1,\ldots,5\}$, a number $\delta\in\{-1,1\}$, a point $\boldsymbol{\epsilon}\in\{-1,1\}^5$ and two real numbers $-\frac{1}{2}<t<\frac{1}{2}$ and $\frac{1}{2}<h<1$ such that
$$F_{{\bf p}_1}=V_{\boldsymbol{\epsilon},h}({\bf p}_1),\quad F_{{\bf p}_2}=T_{j,\delta,t}({\bf p}_2)$$
and
$$c_{\scriptscriptstyle [{\bf p}_1+{\bf p}_2]_{P_K}}\neq0,$$
then by choose the signs of ${\bf p}_1$ and ${\bf p}_2$, we can make them satisfy
$$c_{\scriptscriptstyle [{\bf p}_1+{\bf p}_2]_{P_K}}=f({\bf p}_3),$$
where ${\bf p}_3=-({\bf p}_1+{\bf p}_2)$. Furthermore, if $c_{\scriptscriptstyle [{\bf p}_1+{\bf p}_2]_{P_K}}=5$, then there exist a real number $\frac{1}{2}<h'<1$ such that
$$F_{{\bf p}_3}=V_{\tau_j(\boldsymbol{\epsilon}),h'}({\bf p}_3)$$
and
$$\prod_{i\neq j}\epsilon_i=\delta.$$
If 
$$\prod_{i\neq j}\epsilon_i\neq\delta,$$
then we have
$$c_{\scriptscriptstyle [{\bf p}_1+{\bf p}_2]_{P_K}}=1.$$}
\begin{proof}
By (5.1), we have
$$\big\{\varphi_5\big(\alpha({\bf u})\big):\ {\bf u}\in F_{{\bf p}_1}\big\}=\big\{\varphi_5\big(\alpha({\bf u}_1)\big)\oplus{\bf e}_1\oplus{\bf e}_i:\ 1\leq i\leq5\big\},$$
where ${\bf u}_1=\epsilon_1{\bf e}_1-(1-h)\boldsymbol{\epsilon}+{\bf p}_1\in F_{{\bf p}_1}$. Thus, we have
$$\big\{\varphi_5\big(\alpha({\bf u})\big):\ {\bf u}\in F_{{\bf p}_1}\big\}\cap\big\{{\bf b}\in\mathbb{F}_2^5:\ b_j=0\big\}\neq\emptyset$$
and
$$\big\{\varphi_5\big(\alpha({\bf u})\big):\ {\bf u}\in F_{{\bf p}_1}\big\}\cap\big\{{\bf b}\in\mathbb{F}_2^5:\ b_j=1\big\}\neq\emptyset.$$
By (5.2) and (5.3), we have
$$\big\{\varphi_5\big(\alpha({\bf u})\big):\ {\bf u}\in F_{{\bf p}_2}\big\}=\big\{{\bf b}\in\mathbb{F}_2^5:\ b_j=0,\ {\rm wt}({\bf b})\ {\rm is\ even}\big\}$$
or
$$\big\{\varphi_5\big(\alpha({\bf u})\big):\ {\bf u}\in F_{{\bf p}_2}\big\}=\big\{{\bf b}\in\mathbb{F}_2^5:\ b_j=1,\ {\rm wt}({\bf b})\ {\rm is\ even}\big\}.$$
Therefore, we have
$$\big\{\varphi_5\big(\alpha({\bf u})+\alpha({\bf u}')\big):\ {\bf u}\in F_{{\bf p}_1},\ {\bf u}'\in F_{{\bf p}_2}\big\}=\big\{{\bf b}\in\mathbb{F}_2^5:\ {\rm wt}({\bf b})\ {\rm is\ even}\big\}.\eqno(5.10)$$

Since $c_{\scriptscriptstyle [{\bf p}_1+{\bf p}_2]_{P_K}}\neq0$, there exist a projected point ${\bf p}_3\in[{\bf p}_1+{\bf p}_2]_{P_K}$ such that $F_{{\bf p}_3}\neq\emptyset$. For an arbitrary lattice point ${\bf u}''\in F_{{\bf p}_3}$ and an arbitrary number $k\in\{1,\ldots,5\}\setminus\{j\}$, by (5.10), there exist two lattice points ${\bf u}\in F_{{\bf p}_1}$ and ${\bf u}'\in F_{{\bf p}_2}$ such that
$$\varphi_5\big(\alpha({\bf u})+\alpha({\bf u}')+\alpha({\bf u}'')\big)={\bf e}_j+{\bf e}_k.$$
By Lemma 4.2, we have
$${\bf e}_j+{\bf e}_k\in\alpha({\bf u})+\alpha({\bf u}')+\alpha({\bf u}'')$$
or
$${\bf e}_j-{\bf e}_k\in\alpha({\bf u})+\alpha({\bf u}')+\alpha({\bf u}'').$$

If $\pm{\bf p}_1\pm{\bf p}_2\pm{\bf p}_3\neq{\bf o}$, then by Lemma 2.4, we have
$$\mu\big(\alpha({\bf u})+\alpha({\bf u}')+\alpha({\bf u}'')\big)=2$$
and
$$\langle{\bf u}',{\bf k}\rangle=0$$
holds for all lattice points ${\bf k}\in S\big(\alpha({\bf u})+\alpha({\bf u}')+\alpha({\bf u}'')\big)$. However, by the definition of $F_{{\bf p}_2}$, we have
$$\langle{\bf u}',{\bf e}_j\pm{\bf e}_k\rangle\in\{t-\mbox{$\frac{1}{2}$},t+\mbox{$\frac{1}{2}$}\}.$$
Combining with $-\frac{1}{2}<t<\frac{1}{2}$, we have
$$\langle{\bf u}',{\bf e}_j\pm{\bf e}_k\rangle\neq0,$$
which is a contradiction. Therefore, by choose the signs of ${\bf p}_1$ and ${\bf p}_2$, we can make them satisfy
$${\bf p}_1+{\bf p}_2+{\bf p}_3={\bf o}.\eqno(5.11)$$
By Lemma 5.1, we have
$$c_{\scriptscriptstyle [{\bf p}_1+{\bf p}_2]_{P_K}}=f({\bf p}_3)=f({\bf p}_1+{\bf p}_2).$$

Suppose (5.11) holds. If $c_{\scriptscriptstyle [{\bf p}_1+{\bf p}_2]_{P_K}}=5$, then by Lemma 5.2, there exist a point $\boldsymbol{\epsilon}'=(\epsilon'_1,\ldots,\epsilon'_5)\in\{-1,1\}^5$ and a real number $\frac{1}{2}<h'<1$ such that
$$F_{{\bf p}_3}=V_{\boldsymbol{\epsilon}',h'}({\bf p}_3).$$
For arbitrary lattice points ${\bf u}\in F_{{\bf p}_1}$, ${\bf u}'\in F_{{\bf p}_2}$ and ${\bf u}''\in F_{{\bf p}_3}$, since
$$\pi_{\scriptscriptstyle K}({\bf u}+{\bf u}'+{\bf u}'')={\bf p}_1+{\bf p}_2+{\bf p}_3={\bf o},$$
we have
$${\bf u}+{\bf u}'+{\bf u}''\in K.\eqno(5.12)$$
For an arbitrary number $k\in\{1,\ldots,5\}\setminus\{j\}$, choose lattice points 
$${\bf u}=\epsilon_k{\bf e}_k-(1-h)\boldsymbol{\epsilon}+{\bf p}_1\in F_{{\bf p}_1},$$ 
$${\bf u}'=t{\bf e}_j+\frac{1}{2}\sum_{i\neq j}\delta_i{\bf e}_i+{\bf p}_2\in F_{{\bf p}_2}$$
and 
$${\bf u}''=\epsilon'_k{\bf e}_k-(1-h')\boldsymbol{\epsilon}'+{\bf p}_3\in F_{{\bf p}_3},$$
where $\delta_i\in\{-1,1\}$. By (5.12), we have
$$\langle{\bf u}+{\bf u}'+{\bf u}'',{\bf e}_k\rangle=h\epsilon_k+\mbox{$\frac{1}{2}$}\delta_k+h'\epsilon'_k\in\mathbb{Z}.$$
Combining with $\epsilon_k,\epsilon'_k\in\{-1,1\}$, $-\frac{1}{2}<h'-h<\frac{1}{2}$ and $1<h'+h<2$, we have
$$\epsilon_k=\epsilon'_k\eqno(5.13)$$
holds for all $k\in\{1,\ldots,5\}\setminus\{j\}$ and
$$h+h'=\mbox{$\frac{3}{2}$}.\eqno(5.14)$$

Choose lattice points 
$${\bf u}=\epsilon_j{\bf e}_j-(1-h)\boldsymbol{\epsilon}+{\bf p}_1\in F_{{\bf p}_1},$$
$${\bf u}'=t{\bf e}_j+\frac{1}{2}\sum_{i\neq j}\delta_i{\bf e}_i+{\bf p}_2\in F_{{\bf p}_2}$$
and 
$${\bf u}''=\epsilon'_j{\bf e}_j-(1-h')\boldsymbol{\epsilon}'+{\bf p}_3\in F_{{\bf p}_3},$$ 
where $\delta_i\in\{-1,1\}$. By (5.12), we have
$$\langle{\bf u}+{\bf u}'+{\bf u}'',{\bf e}_j\rangle=h\epsilon_j+t+h'\epsilon'_j\in\mathbb{Z}.$$
Combining with $\epsilon_j,\epsilon'_j\in\{-1,1\}$, $-\frac{1}{2}<t<\frac{1}{2}$, $-\frac{1}{2}<h'-h<\frac{1}{2}$ and (5.14), we have
$$\epsilon_j=-\epsilon'_j$$
and
$$\langle{\bf u}+{\bf u}'+{\bf u}'',{\bf e}_j\rangle=0.\eqno(5.15)$$
Combining with (5.13), we have $\boldsymbol{\epsilon}'=\tau_j(\boldsymbol{\epsilon})$, which yields
$$F_{{\bf p}_3}=V_{\tau_j(\boldsymbol{\epsilon}),h'}({\bf p}_3).$$
Furthermore, by the definition of lattice points ${\bf u}$, ${\bf u}'$ and ${\bf u}''$, (5.14) and (5.15), we have
\begin{eqnarray*}
{\bf u}+{\bf u}'+{\bf u}''\hspace{-0.2cm} &= \hspace{-0.2cm}
&0\cdot{\bf e}_j+\sum_{i\neq j}(h'+h-2)\epsilon_i{\bf e}_i+\frac{1}{2}\sum_{i\neq j}\delta_i{\bf e}_i\\
\hspace{-0.2cm} &= \hspace{-0.2cm}&\frac{1}{2}\sum_{i\neq j}(\delta_i-\epsilon_i){\bf e}_i.
\end{eqnarray*}
Combining with $\delta_i-\epsilon_i\in\{0,-2,2\}$ and (5.12), we have the numbers of $i\in\{1,\ldots,5\}\setminus\{j\}$ such that $\delta_i-\epsilon_i\in\{-2,2\}$ is even, which yields
$$\prod_{i\neq j}\epsilon_i=\prod_{i\neq j}\delta_i=\delta.$$

As a conclusion, if $c_{\scriptscriptstyle [{\bf p}_1+{\bf p}_2]_{P_K}}=5$, then there exist a real number $\frac{1}{2}<h'<1$ such that
$$F_{{\bf p}_3}=V_{\tau_j(\boldsymbol{\epsilon}),h'}({\bf p}_3)$$
and
$$\prod_{i\neq j}\epsilon_i=\delta.$$

\bigskip
Suppose $\prod_{i\neq j}\epsilon_i\neq\delta$. Choose a number $i_1\in\{1,\ldots,5\}\setminus\{j\}$, then we have
$$\Big(\prod_{i\neq j,i_1}\epsilon_i\Big)\cdot(-\epsilon_{i_1})=\delta.$$
Choose two lattice points
$${\bf u}=\epsilon_{i_1}{\bf e}_{i_1}-(1-h)\boldsymbol{\epsilon}+{\bf p}_1\in F_{{\bf p}_1}$$
and
$${\bf u}'=t{\bf e}_j+\mbox{$\frac{1}{2}$}\Big(\sum_{i\neq j,i_1}\epsilon_i{\bf e}_i\Big)-\mbox{$\frac{1}{2}$}\epsilon_{i_1}{\bf e}_{i_1}\in F_{{\bf p}_2},$$
then we have
$$({\bf u}+{\bf u}')_{||}=\big(t-(1-h)\epsilon_j\big){\bf e}_j+(h-\mbox{$\frac{1}{2}$})\sum_{i\neq j}\epsilon_i{\bf e}_i.$$
Since $\epsilon_i,\epsilon_j\in\{-1,1\}$, $\frac{1}{2}<h<1$ and $-\frac{1}{2}<t<\frac{1}{2}$, we have
$$|(h-\mbox{$\frac{1}{2}$})\epsilon_i|=h-\mbox{$\frac{1}{2}$}<\mbox{$\frac{1}{2}$}$$
and
$$|t-(1-h)\epsilon_j|+|(h-\mbox{$\frac{1}{2}$})\epsilon_i|\leq|t|+1-h+h-\mbox{$\frac{1}{2}$}<1.$$
By (4.3), we have
$$({\bf u}+{\bf u}')_{||}\in{\rm int}\big({\rm Vor}(K)\big),$$
which yields
$$N_K({\bf u}+{\bf u}')_{||}=\{{\bf o}\}.$$
By (5.11), we have
$$\pi_{\scriptscriptstyle K}\big(({\bf u}+{\bf u}')\big)={\bf p}_1+{\bf p}_2=-{\bf p}_3.$$
Combining with (2.15), we have
$$c_{\scriptscriptstyle [{\bf p}_1+{\bf p}_2]_{P_K}}=f(-{\bf p}_3)={\rm card}\{N_K({\bf u}+{\bf u}')_{||}\}=1.$$

Therefore, if 
$$\prod_{i\neq j}\epsilon_i\neq\delta,$$
then we have
$$c_{\scriptscriptstyle [{\bf p}_1+{\bf p}_2]_{P_K}}=1.$$

As a conclusion, Lemma 5.5 is proved.
\end{proof}

\medskip
\noindent
{\bf Lemma 5.6.} {\it If there exist two projected points ${\bf p}_1,{\bf p}_2\in P_K\setminus\{{\bf o}\}$, two numbers $j_1,j_2\in\{1\ldots,5\}$, two numbers $\delta,\delta'\in\{-1,1\}$ and two real numbers $-\frac{1}{2}<t_1,t_2<\frac{1}{2}$ such that ${\bf p}_1\neq\pm{\bf p}_2$,
$$F_{{\bf p}_1}=T_{j_1,\delta,t_1}({\bf p}_1),\quad F_{{\bf p}_2}=T_{j_2,\delta',t_2}({\bf p}_2)$$
and
$$c_{\scriptscriptstyle [{\bf p}_1+{\bf p}_2]_{P_K}}\neq0,$$
then by choose the signs of ${\bf p}_1$ and ${\bf p}_2$, we can make them satisfy
$$c_{\scriptscriptstyle [{\bf p}_1+{\bf p}_2]_{P_K}}=f({\bf p}_3)\leq2,$$
where ${\bf p}_3={\bf p}_1+{\bf p}_2$. Furthermore, if $j_1=j_2$, then there exist a real number $\lambda\neq0$ such that
$$F_{{\bf p}_3}=\{\lambda{\bf e}_{j_1}+{\bf p}_3\}$$
and
$$c_{\scriptscriptstyle [{\bf p}_1+{\bf p}_2]_{P_K}}=f({\bf p}_3)=1.$$}
\begin{proof}
Since $c_{\scriptscriptstyle [{\bf p}_1+{\bf p}_2]_{P_K}}\neq0$, there exist a projected point ${\bf p}_3\in[{\bf p}_1+{\bf p}_2]_{P_K}$ such that $F_{{\bf p}_3}\neq\emptyset$. By Lemma 5.1, we have
$$c_{\scriptscriptstyle [{\bf p}_1+{\bf p}_2]_{P_K}}=f({\bf p}_3).\eqno(5.16)$$

By (5.2) and (5.3), we have
$$\big\{\varphi_5\big(\alpha({\bf u})\big):\ {\bf u}\in F_{{\bf p}_1}\big\}=\big\{{\bf b}\in\mathbb{F}_2^5:\ b_{j_1}=0,\ {\rm wt}({\bf b})\ {\rm is\ even}\big\}$$
or
$$\big\{\varphi_5\big(\alpha({\bf u})\big):\ {\bf u}\in F_{{\bf p}_1}\big\}=\big\{{\bf b}\in\mathbb{F}_2^5:\ b_{j_1}=1,\ {\rm wt}({\bf b})\ {\rm is\ even}\big\}$$
and
$$\big\{\varphi_5\big(\alpha({\bf u})\big):\ {\bf u}\in F_{{\bf p}_2}\big\}=\big\{{\bf b}\in\mathbb{F}_2^5:\ b_{j_2}=0,\ {\rm wt}({\bf b})\ {\rm is\ even}\big\}$$
or
$$\big\{\varphi_5\big(\alpha({\bf u})\big):\ {\bf u}\in F_{{\bf p}_2}\big\}=\big\{{\bf b}\in\mathbb{F}_2^5:\ b_{j_2}=1,\ {\rm wt}({\bf b})\ {\rm is\ even}\big\}.$$

If $j_1\neq j_2$, then clearly we have
$$\big\{\varphi_5\big(\alpha({\bf u})+\alpha({\bf u}')\big):\ {\bf u}\in F_{{\bf p}_1},\ {\bf u}'\in F_{{\bf p}_2}\big\}=\big\{{\bf b}\in\mathbb{F}_2^5:\ {\rm wt}({\bf b})\ {\rm is\ even}\big\}.\eqno(5.17)$$
For an arbitrary lattice point ${\bf u}''\in F_{{\bf p}_3}$ and an arbitrary number $k\in\{1,\ldots,5\}\setminus\{j_1\}$, by (5.17), there exist two lattice points ${\bf u}\in F_{{\bf p}_1}$ and ${\bf u}'\in F_{{\bf p}_2}$ such that
$$\varphi_5\big(\alpha({\bf u})+\alpha({\bf u}')+\alpha({\bf u}'')\big)={\bf e}_{j_1}+{\bf e}_k.$$
By Lemma 4.2, we have
$${\bf e}_{j_1}+{\bf e}_k\in\alpha({\bf u})+\alpha({\bf u}')+\alpha({\bf u}'')$$
or
$${\bf e}_{j_1}-{\bf e}_k\in\alpha({\bf u})+\alpha({\bf u}')+\alpha({\bf u}'').$$
If $\pm{\bf p}_1\pm{\bf p}_2\pm{\bf p}_3\neq{\bf o}$, then by Lemma 2.4, we have
$$\mu\big(\alpha({\bf u})+\alpha({\bf u}')+\alpha({\bf u}'')\big)=2$$
and
$$\langle{\bf u},{\bf k}\rangle=0$$
holds for all lattice points ${\bf k}\in S\big(\alpha({\bf u})+\alpha({\bf u}')+\alpha({\bf u}'')\big)$. By the definition of $F_{{\bf p}_1}$, we have
$$\langle{\bf u},{\bf e}_{j_1}\pm{\bf e}_k\rangle\in\{t_1-\mbox{$\frac{1}{2}$},t_1+\mbox{$\frac{1}{2}$}\}.$$
Combining with $-\frac{1}{2}<t_1<\frac{1}{2}$, we have
$$\langle{\bf u},{\bf e}_{j_1}\pm{\bf e}_k\rangle\neq0,$$
which is a contradiction. Therefore, by choose the signs of ${\bf p}_1$ and ${\bf p}_2$, we can make them satisfy
$${\bf p}_1+{\bf p}_2={\bf p}_3.\eqno(5.18)$$

Suppose (5.18) holds. For two lattice points 
$${\bf u}=t_1{\bf e}_{j_1}+\frac{1}{2}\sum_{i\neq j_1}\delta_i{\bf e}_i+{\bf p}_1\in F_{{\bf p}_1}$$
and
$${\bf u}'=t_2{\bf e}_{j_2}+\frac{1}{2}\sum_{i\neq j_2}\delta'_i{\bf e}_i+{\bf p}_2\in F_{{\bf p}_2},$$
since
$$\pi_{\scriptscriptstyle K}({\bf u}+{\bf u}')={\bf p}_1+{\bf p}_2={\bf p}_3,$$
by (2.15) and (5.16), we have
$$c_{\scriptscriptstyle [{\bf p}_1+{\bf p}_2]_{P_K}}=f({\bf p}_3)={\rm card}\big\{N_K({\bf u}+{\bf u}')_{||}\big\}.\eqno(5.19)$$
By routine computation, we have
$$({\bf u}+{\bf u}')_{||}=(t_1+\mbox{$\frac{1}{2}$}\delta'_{j_1}){\bf e}_{j_1}+(t_2+\mbox{$\frac{1}{2}$}\delta_{j_2}){\bf e}_{j_2}+\frac{1}{2}\sum_{i\neq j_1,j_2}(\delta_i+\delta'_i){\bf e}_i.$$
It is clear that $\frac{1}{2}(\delta_i+\delta'_i)\in\{0,-1,1\}$,
$$0<t_1+\mbox{$\frac{1}{2}$}\delta'_{j_1}<1\ {\rm or}\ -1<t_1+\mbox{$\frac{1}{2}$}\delta'_{j_1}<0$$
and
$$0<t_2+\mbox{$\frac{1}{2}$}\delta_{j_2}<1\ {\rm or}\ -1<t_2+\mbox{$\frac{1}{2}$}\delta_{j_2}<0.$$

If both $t_1+\frac{1}{2}\delta'_{j_1}$, $t_2+\frac{1}{2}\delta_{j_2}\notin\{-\frac{1}{2},\frac{1}{2}\}$, then clearly we have
$${\rm card}\big\{N_{\mathbb{Z}^5}({\bf u}+{\bf u}')_{||}\big\}=1.$$
Suppose $N_{\mathbb{Z}^5}({\bf u}+{\bf u}')_{||}=\{{\bf z}\}$. If ${\bf z}\in K$, then we have
$$N_{K}({\bf u}+{\bf u}')_{||}=\{{\bf z}\}.$$
Combining with (5.19), we have
$$c_{\scriptscriptstyle [{\bf p}_1+{\bf p}_2]_{P_K}}=f({\bf p}_3)={\rm card}\big\{N_{K}({\bf u}+{\bf u}')_{||}\big\}=1.$$
If ${\bf z}\in\mathbb{Z}^5\setminus K$, then we have
$$N_{K}({\bf u}+{\bf u}')_{||}\subset\{{\bf z}+{\bf e}_{j_1},{\bf z}-{\bf e}_{j_1},{\bf z}+{\bf e}_{j_2},{\bf z}-{\bf e}_{j_2}\}$$
and
$${\rm card}\big\{N_{K}({\bf u}+{\bf u}')_{||}\cap\{{\bf z}+{\bf e}_{j_1},{\bf z}-{\bf e}_{j_1}\}\big\}\leq1,$$
$${\rm card}\big\{N_{K}({\bf u}+{\bf u}')_{||}\cap\{{\bf z}+{\bf e}_{j_2},{\bf z}-{\bf e}_{j_2}\}\big\}\leq1.$$
Combining with (5.19), we have
$$c_{\scriptscriptstyle [{\bf p}_1+{\bf p}_2]_{P_K}}=f({\bf p}_3)={\rm card}\big\{N_{K}({\bf u}+{\bf u}')_{||}\big\}\leq2.$$
If there are exactly one of $t_1+\frac{1}{2}\delta'_{j_1}$ and $t_2+\frac{1}{2}\delta_{j_2}$ belong to $\{-\frac{1}{2},\frac{1}{2}\}$, then clearly we have
$${\rm card}\big\{N_{\mathbb{Z}^5}({\bf u}+{\bf u}')_{||}\big\}=2$$
and
$${\rm card}\big\{N_{K}({\bf u}+{\bf u}')_{||}\big\}=1.$$
Combining with (5.19), we have
$$c_{\scriptscriptstyle [{\bf p}_1+{\bf p}_2]_{P_K}}=f({\bf p}_3)={\rm card}\big\{N_{K}({\bf u}+{\bf u}')_{||}\big\}=1.$$
If both $t_1+\frac{1}{2}\delta'_{j_1}$ and $t_2+\frac{1}{2}\delta_{j_2}\in\{-\frac{1}{2},\frac{1}{2}\}$, then clearly we have
$${\rm card}\big\{N_{\mathbb{Z}^5}({\bf u}+{\bf u}')_{||}\big\}=4$$
and
$${\rm card}\big\{N_{K}({\bf u}+{\bf u}')_{||}\big\}=2.$$
Combining with (5.19), we have
$$c_{\scriptscriptstyle [{\bf p}_1+{\bf p}_2]_{P_K}}=f({\bf p}_3)={\rm card}\big\{N_{K}({\bf u}+{\bf u}')_{||}\big\}=2.$$

As a conclusion, if $j_1\neq j_2$, then by choose the signs of ${\bf p}_1$ and ${\bf p}_2$, we can make them satisfy
$$c_{\scriptscriptstyle [{\bf p}_1+{\bf p}_2]_{P_K}}=f({\bf p}_3)\leq2,$$
where ${\bf p}_3={\bf p}_1+{\bf p}_2$. 

\bigskip
If $j_1=j_2$, then by Lemma 5.3, we have $\delta\neq\delta'$. Without loss of generality, we assume 
$$\delta=-1,\qquad \delta'=1.$$
Choose a lattice point 
$${\bf u}'=t_2{\bf e}_{j_1}+\frac{1}{2}\sum_{i\neq j_1}{\bf e}_i+{\bf p}_2\in F_{{\bf p}_2}$$ 
and a lattice point ${\bf u}''\in F_{{\bf p}_3}$. By (5.2) and (5.3), we have
$$\scalebox{0.91}{$\displaystyle \big\{\varphi_5\big(\alpha({\bf u})+\alpha({\bf u}')+\alpha({\bf u}'')\big):\ {\bf u}\in F_{{\bf p}_1}\big\}=\varphi_5\big(\alpha({\bf u}')+\alpha({\bf u}'')\big)\oplus\big\{{\bf b}\in\mathbb{F}_2^5:\ b_{j_1}=0,\ {\rm wt}({\bf b})\ {\rm is\ even}\big\}$}$$
or
$$\scalebox{0.91}{$\displaystyle \big\{\varphi_5\big(\alpha({\bf u})+\alpha({\bf u}')+\alpha({\bf u}'')\big):\ {\bf u}\in F_{{\bf p}_1}\big\}=\varphi_5\big(\alpha({\bf u}')+\alpha({\bf u}'')\big)\oplus\big\{{\bf b}\in\mathbb{F}_2^5:\ b_{j_1}=1,\ {\rm wt}({\bf b})\ {\rm is\ even}\big\}.$}$$
Since $\varphi_5\big(\alpha({\bf u}')+\alpha({\bf u}'')\big)\in\big\{{\bf b}\in\mathbb{F}_2^5:\ {\rm wt}({\bf b})\ {\rm is\ even}\big\}$, we have
$$\big\{\varphi_5\big(\alpha({\bf u})+\alpha({\bf u}')+\alpha({\bf u}'')\big):\ {\bf u}\in F_{{\bf p}_1}\big\}=\big\{{\bf b}\in\mathbb{F}_2^5:\ b_{j_1}=0,\ {\rm wt}({\bf b})\ {\rm is\ even}\big\}$$
or
$$\big\{\varphi_5\big(\alpha({\bf u})+\alpha({\bf u}')+\alpha({\bf u}'')\big):\ {\bf u}\in F_{{\bf p}_1}\big\}=\big\{{\bf b}\in\mathbb{F}_2^5:\ b_{j_1}=1,\ {\rm wt}({\bf b})\ {\rm is\ even}\big\}.$$

Suppose 
$$\pm{\bf p}_1\pm{\bf p}_2\pm{\bf p}_3\neq{\bf o}.\eqno(5.20)$$ 

If
$$\big\{\varphi_5\big(\alpha({\bf u})+\alpha({\bf u}')+\alpha({\bf u}'')\big):\ {\bf u}\in F_{{\bf p}_1}\big\}=\big\{{\bf b}\in\mathbb{F}_2^5:\ b_{j_1}=0,\ {\rm wt}({\bf b})\ {\rm is\ even}\big\},$$
then for an arbitrary pair of numbers $\{i_1,i_2\}\subset\{1,\ldots,5\}\setminus\{j_1\}$, there exist a lattice point
$${\bf u}=t_1{\bf e}_{j_1}+\frac{1}{2}\sum_{i\neq j_1}\delta_i{\bf e}_i+{\bf p}_1\in F_{{\bf p}_1},$$
such that
$$\varphi_5\big(\alpha({\bf u})+\alpha({\bf u}')+\alpha({\bf u}'')\big)={\bf e}_{i_1}+{\bf e}_{i_2},$$
where 
$$\prod_{i\neq j_1}\delta_i=\delta=-1.\eqno(5.21)$$
By Lemma 4.2, we have
$${\bf e}_{i_1}+{\bf e}_{i_2}\in\alpha({\bf u})+\alpha({\bf u}')+\alpha({\bf u}'')$$
or
$${\bf e}_{i_1}-{\bf e}_{i_2}\in\alpha({\bf u})+\alpha({\bf u}')+\alpha({\bf u}'').$$
Combining with Lemma 2.4 and (5.20), we have
$$\mu\big(\alpha({\bf u})+\alpha({\bf u}')+\alpha({\bf u}'')\big)=2$$
and
$$\langle{\bf u},{\bf k}\rangle=\langle{\bf u}',{\bf k}\rangle=0$$
holds for all lattice points ${\bf k}\in S\big(\alpha({\bf u})+\alpha({\bf u}')+\alpha({\bf u}'')\big)$. Since
$$\langle{\bf u}',{\bf e}_{i_1}+{\bf e}_{i_2}\rangle=\mbox{$\frac{1}{2}$}+\mbox{$\frac{1}{2}$}\neq0,$$
we have
$${\bf e}_{i_1}-{\bf e}_{i_2}\in S\big(\alpha({\bf u})+\alpha({\bf u}')+\alpha({\bf u}'')\big).$$
Thus, we have
$$\langle{\bf u},{\bf e}_{i_1}-{\bf e}_{i_2}\rangle=\mbox{$\frac{1}{2}$}(\delta_{i_1}-\delta_{i_2})=0,$$
which yields
$$\delta_{i_1}=\delta_{i_2}$$
holds for all pair of numbers $\{i_1,i_2\}\subset\{1,\ldots,5\}\setminus\{j_1\}$. Therefore, we have
$$\prod_{i\neq j_1}\delta_i=1,$$
which contradicts (5.21).

If
$$\big\{\varphi_5\big(\alpha({\bf u})+\alpha({\bf u}')+\alpha({\bf u}'')\big):\ {\bf u}\in F_{{\bf p}_1}\big\}=\big\{{\bf b}\in\mathbb{F}_2^5:\ b_{j_1}=1,\ {\rm wt}({\bf b})\ {\rm is\ even}\big\},$$
then for an arbitrary number $k\in\{1,\ldots,5\}\setminus\{j_1\}$, there exist a lattice point ${\bf u}\in F_{{\bf p}_1}$ such that
$$\varphi_5\big(\alpha({\bf u})+\alpha({\bf u}')+\alpha({\bf u}'')\big)={\bf e}_{j_1}+{\bf e}_k.$$
By Lemma 4.2, we have
$${\bf e}_{j_1}+{\bf e}_k\in\alpha({\bf u})+\alpha({\bf u}')+\alpha({\bf u}'')$$
or
$${\bf e}_{j_1}-{\bf e}_k\in\alpha({\bf u})+\alpha({\bf u}')+\alpha({\bf u}'').$$
Combining with Lemma 2.4 and (5.20), we have
$$\mu\big(\alpha({\bf u})+\alpha({\bf u}')+\alpha({\bf u}'')\big)=2$$
and
$$\langle{\bf u}',{\bf k}\rangle=0$$
holds for all lattice points ${\bf k}\in S\big(\alpha({\bf u})+\alpha({\bf u}')+\alpha({\bf u}'')\big)$. However, since $-\frac{1}{2}<t_2<\frac{1}{2}$, we have
$$\langle{\bf u}',{\bf e}_{j_1}\pm{\bf e}_k\rangle=t_2\pm\mbox{$\frac{1}{2}$}\neq0,$$
which is a contradiction. 

Therefore, by choose the signs of ${\bf p}_1$ and ${\bf p}_2$, we can make them satisfy
$${\bf p}_1+{\bf p}_2={\bf p}_3.\eqno(5.22)$$

Suppose (5.22) holds. Choose two lattice points
$${\bf u}=t_1{\bf e}_{j_1}+\frac{1}{2}\sum_{i\neq j_1}\delta_i{\bf e}_i+{\bf p}_1\in F_{{\bf p}_1}$$
and
$${\bf u}'=t_2{\bf e}_{j_1}+\frac{1}{2}\sum_{i\neq j_1}\delta'_i{\bf e}_i+{\bf p}_2\in F_{{\bf p}_2},$$
where 
$$\prod_{i\neq j_1}\delta_i=\delta=-1,\qquad \prod_{i\neq j_1}\delta'_i=\delta'=1.$$

Since
$$\pi_{\scriptscriptstyle K}({\bf u}+{\bf u}')={\bf p}_1+{\bf p}_2={\bf p}_3,$$
by (2.15) and (5.16), we have
$$c_{\scriptscriptstyle [{\bf p}_1+{\bf p}_2]_{P_K}}=f({\bf p}_3)={\rm card}\big\{N_K({\bf u}+{\bf u}')_{||}\big\}.\eqno(5.23)$$
By the definition of ${\bf u}$ and ${\bf u}'$, we have
$$({\bf u}+{\bf u}')_{||}=(t_1+t_2){\bf e}_{j_1}+\frac{1}{2}\sum_{i\neq j_1}(\delta_i+\delta'_i){\bf e}_i.$$
Since $\prod_{i\neq j_1}(\delta_i\delta'_i)=-1$, we have both ${\rm card}\{i\neq j_1: \delta_i\neq\delta'_i\}$ and ${\rm card}\{i\neq j_1: \delta_i=\delta'_i\}$ are odd, which yields
$$\frac{1}{2}\sum_{i\neq j_1}(\delta_i+\delta'_i)$$
is odd. Therefore, if $t_1+t_2=0$, by Lemma 4.1 and (5.23), we have
$$f({\bf p}_3)={\rm card}\big\{N_K({\bf u}+{\bf u}')_{||}\big\}=10,$$
which contradicts Lemma 5.2. Thus, we have $t_1+t_2\neq0$. Combining with $-1<t_1+t_2<1$, we have
$$N_K({\bf u}+{\bf u}')_{||}\ {=}\left\{
\begin{aligned}
&{\bf e}_{j_1}+\frac{1}{2}\sum_{i\neq j_1}(\delta_i+\delta'_i){\bf e}_i,\quad & {\rm if}&\ t_1+t_2>0,\\
&-{\bf e}_{j_1}+\frac{1}{2}\sum_{i\neq j_1}(\delta_i+\delta'_i){\bf e}_i,\quad & {\rm if}&\ t_1+t_2<0.\\
\end{aligned}
\right .$$
By Lemma 2.1, we have
$$F_{{\bf p}_3}=-N_K({\bf u}+{\bf u}')_{||}+({\bf u}+{\bf u}')\ {=}\left\{
\begin{aligned}
&-{\bf e}_{j_1}+(t_1+t_2){\bf e}_{j_1}+{\bf p}_3,\quad & {\rm if}&\ t_1+t_2>0,\\
&{\bf e}_{j_1}+(t_1+t_2){\bf e}_{j_1}+{\bf p}_3,\quad & {\rm if}&\ t_1+t_2<0.\\
\end{aligned}
\right .$$
By (5.23), we have
$$c_{\scriptscriptstyle [{\bf p}_1+{\bf p}_2]_{P_K}}=f({\bf p}_3)={\rm card}\big\{N_K({\bf u}+{\bf u}')_{||}\big\}=1.$$

As a conclusion, if $j_1=j_2$, by choose the signs of ${\bf p}_1$ and ${\bf p}_2$, we can make them satisfy
$$c_{\scriptscriptstyle [{\bf p}_1+{\bf p}_2]_{P_K}}=f({\bf p}_3)=1,$$
where ${\bf p}_3={\bf p}_1+{\bf p}_2$. Furthermore, there exist a real number $\lambda\neq0$ such that
$$F_{{\bf p}_3}=\{\lambda{\bf e}_{j_1}+{\bf p}_3\}.$$

Lemma 5.6 is proved.
\end{proof}

\medskip
For a class $\mathcal{A}\in(P_K/2P_K)\setminus\{{\bf o}\}$, define a collection of sets
$$U_\mathcal{A}=\big\{\{\mathcal{B},\mathcal{A}+\mathcal{B}\}:\ \mathcal{B}\in(P_K/2P_K)\setminus\{{\bf o},\mathcal{A}\}\big\}.$$
By Lemma 2.2 and (4.4), we have 
$$m(P_K)\geq2-\mbox{$\frac{5}{4}$}=\mbox{$\frac{3}{4}$}.$$
Therefore, by (2.10), we have
$$s(L)=s(K)+c_{\scriptscriptstyle \mathcal{A}}+\sum_{\{\mathcal{B},\mathcal{A}+\mathcal{B}\}\in U_\mathcal{A}}(c_{\scriptscriptstyle \mathcal{B}}+c_{\scriptscriptstyle \mathcal{A}+\mathcal{B}}).\eqno(5.24)$$

\medskip
\noindent
{\bf Lemma 5.7.} {\it If there exist a class $\mathcal{A}\in(P_K/2P_K)\setminus\{{\bf o}\}$ such that $\mathcal{A}$ is a $T$-class, then we have
$$s(L)\leq164.$$}
\begin{proof}
By the definition of $T$-class, there exist a projected point ${\bf p}_0\in\mathcal{A}$, a number $j\in\{1,\ldots,5\}$, a number $\delta\in\{-1,1\}$ and a real number $-\frac{1}{2}<t<\frac{1}{2}$ such that
$$F_{{\bf p}_0}=T_{j,\delta,t}({\bf p}_0).$$ 
Define 
$$U_{\mathcal{A},10}=\big\{\{\mathcal{B},\mathcal{A}+\mathcal{B}\}\in U_\mathcal{A}:\ c_{\scriptscriptstyle \mathcal{B}}+c_{\scriptscriptstyle \mathcal{A}+\mathcal{B}}=10\big\}.$$
For an arbitrary class $\mathcal{B}\in(P_K/2P_K)\setminus\{{\bf o},\mathcal{A}\}$, if $\mathcal{B}$ is a $T$-class, then by Lemma 5.1, we have
$$c_{\scriptscriptstyle \mathcal{B}}=8.$$
By Lemma 5.6, we have
$$c_{\scriptscriptstyle \mathcal{A}+\mathcal{B}}\leq2,$$
which yields
$$c_{\scriptscriptstyle \mathcal{B}}+c_{\scriptscriptstyle \mathcal{A}+\mathcal{B}}\leq10,$$
and the equality holds if and only if $c_{\scriptscriptstyle \mathcal{A}+\mathcal{B}}=2$. If neither $\mathcal{B}$ and $\mathcal{A}+\mathcal{B}$ is a $T$-class, then by Lemma 5.2, we have
$$c_{\scriptscriptstyle \mathcal{B}}+c_{\scriptscriptstyle \mathcal{A}+\mathcal{B}}\leq10,$$
and the equality holds if and only if both $\mathcal{B}$ and $\mathcal{A}+\mathcal{B}$ are $V$-classes. If neither $\mathcal{B}$ and $\mathcal{A}+\mathcal{B}$ is a $V$-class or a $T$-class, then by Lemma 5.1 and Lemma 5.2, we have
$$c_{\scriptscriptstyle \mathcal{B}}+c_{\scriptscriptstyle \mathcal{A}+\mathcal{B}}\leq8.$$

As a conclusion, for each element $\{\mathcal{B},\mathcal{A}+\mathcal{B}\}\in U_\mathcal{A}$, we have
$$c_{\scriptscriptstyle \mathcal{B}}+c_{\scriptscriptstyle \mathcal{A}+\mathcal{B}}\leq10.\eqno(5.25)$$
Furthermore, for arbitrary two different elements $\{\mathcal{B}_1,\mathcal{A}+\mathcal{B}_1\}$, $\{\mathcal{B}_2,\mathcal{A}+\mathcal{B}_2\}\in U_{\mathcal{A},10}$, we have the following three cases.

\medskip
\noindent
{\bf Case 1.} Both $\mathcal{B}_1$ and $\mathcal{B}_2$ are $T$-classes and $\mathcal{A}+\mathcal{B}_1$, $\mathcal{A}+\mathcal{B}_2$ satisfy $c_{\scriptscriptstyle \mathcal{A}+\mathcal{B}_1}=c_{\scriptscriptstyle \mathcal{A}+\mathcal{B}_2}=2.$

By the definition of $T$-class, there exist two projected points ${\bf p}_1\in\mathcal{B}_1$, ${\bf p}_2\in\mathcal{B}_2$, two numbers $j_1,j_2\in\{1,\ldots,5\}$, two numbers $\delta',\delta''\in\{-1,1\}$ and two real numbers $-\frac{1}{2}<t_1,t_2<\frac{1}{2}$ such that
$$F_{{\bf p}_1}=T_{j_1,\delta',t_1}({\bf p}_1),\qquad F_{{\bf p}_2}=T_{j_2,\delta'',t_2}({\bf p}_2).$$ 
By Lemma 5.6, we have
$$c_{\scriptscriptstyle \mathcal{B}_1+\mathcal{B}_2}\leq2.$$
Therefore, if $\mathcal{A}+\mathcal{B}_1+\mathcal{B}_2$ is not a $T$-class, then by Lemma 5.1 and Lemma 5.2, we have
$$c_{\scriptscriptstyle \mathcal{B}_1+\mathcal{B}_2}+c_{\scriptscriptstyle \mathcal{A}+\mathcal{B}_1+\mathcal{B}_2}\leq2+5=7.$$

If $\mathcal{A}+\mathcal{B}_1+\mathcal{B}_2$ is a $T$-class, by the definition, there exist a projected point ${\bf p}_3\in\mathcal{A}+\mathcal{B}_1+\mathcal{B}_2$, a number $j_3\in\{1,\ldots,5\}$, a number $\delta'''\in\{-1,1\}$ and a real number $-\frac{1}{2}<t_3<\frac{1}{2}$ such that such that
$$F_{{\bf p}_3}=T_{j_3,\delta''',t_3}({\bf p}_3).$$
By Lemma 5.1, there exist a projected point ${\bf p}'\in\mathcal{A}+\mathcal{B}_1$ such that 
$$f({\bf p}')=c_{\scriptscriptstyle \mathcal{A}+\mathcal{B}_1}=2.$$ 
Combining with both 
$$\mathcal{A}+\mathcal{B}_1+\mathcal{B}_2,\ \mathcal{B}_2,\ \mathcal{A},\ \mathcal{B}_1$$ 
are $T$-classes and
$$(\mathcal{A}+\mathcal{B}_1+\mathcal{B}_2)+\mathcal{B}_2=\mathcal{A}+\mathcal{B}_1,$$ 
by Lemma 5.6, there exist $(\epsilon_0,\epsilon_1),(\epsilon_2,\epsilon_3)\in\{-1,1\}^2$ such that
$$\epsilon_0{\bf p}_0+\epsilon_1{\bf p}_1={\bf p}',\quad \epsilon_2{\bf p}_2+\epsilon_3{\bf p}_3=-{\bf p}',$$
which yields
$$\epsilon_0{\bf p}_0+\epsilon_1{\bf p}_1+\epsilon_2{\bf p}_2+\epsilon_3{\bf p}_3={\bf o}.$$
Therefore, for arbitrary lattice points ${\bf u}_0\in F_{\bf p}$, ${\bf u}_1\in F_{{\bf p}_1}$, ${\bf u}_2\in F_{{\bf p}_2}$ and ${\bf u}_3\in F_{{\bf p}_3}$, we have the lattice point
\begin{eqnarray*}
\epsilon_0{\bf u}_0+\epsilon_1{\bf u}_1+\epsilon_2{\bf u}_2+\epsilon_3{\bf u}_3\hspace{-0.2cm} &= \hspace{-0.2cm}
&\epsilon_0({\bf u}_0)_{||}+\epsilon_1({\bf u}_1)_{||}+\epsilon_2({\bf u}_2)_{||}+\epsilon_3({\bf u}_3)_{||}\\
\hspace{-0.2cm} &\in \hspace{-0.2cm}&L\cap V_K=K,
\end{eqnarray*}
which yields
$$\langle\epsilon_0{\bf u}_0+\epsilon_1{\bf u}_1+\epsilon_2{\bf u}_2+\epsilon_3{\bf u}_3,{\bf e}_i\rangle\in\mathbb{Z},\qquad 1\leq i\leq5.$$

Suppose $j\notin\{j_1,j_2,j_3\}$, by the definition of $F_{{\bf p}_0}, F_{{\bf p}_1}, F_{{\bf p}_2}$ and $F_{{\bf p}_3}$ and, we have
$$\langle\epsilon_0{\bf u}_0+\epsilon_1{\bf u}_1+\epsilon_2{\bf u}_2+\epsilon_3{\bf u}_3,{\bf e}_j\rangle\in\big\{\epsilon_0t\pm\mbox{$\frac{1}{2}$}\epsilon_1\pm\mbox{$\frac{1}{2}$}\epsilon_2\pm\mbox{$\frac{1}{2}$}\epsilon_3\big\}.$$
Since $-\frac{1}{2}<t<\frac{1}{2}$ and $\epsilon_0,\epsilon_1,\epsilon_2,\epsilon_3\in\{-1,1\}$, we have
$$\langle\epsilon_0{\bf u}_0+\epsilon_1{\bf u}_1+\epsilon_2{\bf u}_2+\epsilon_3{\bf u}_3,{\bf e}_j\rangle\neq0,$$
which is a contradiction. Therefore, we have
$$j\in\{j_1,j_2,j_3\}.$$
Similarly, one can deduce that 
$$j_1\in\{j,j_2,j_3\}.$$

Since both $\mathcal{A},\mathcal{B}_1$ and $\mathcal{B}_2$ are $T$-classes and
$$c_{\scriptscriptstyle \mathcal{A}+\mathcal{B}_1}=c_{\scriptscriptstyle \mathcal{A}+\mathcal{B}_2}=2,$$
by Lemma 5.6, we have
$$j\neq j_1,\qquad j\neq j_2,$$
which yields 
$$j=j_3,\qquad j_1=j_2.$$

Suppose $c_{\scriptscriptstyle\mathcal{B}_1+\mathcal{B}_2}\neq0$, then by Lemma 5.1, there exist a projected point ${\bf p}''\in\mathcal{B}_1+\mathcal{B}_2$ such that
$$f({\bf p}'')=c_{\scriptscriptstyle \mathcal{B}_1+\mathcal{B}_2}.$$
Since both $\mathcal{B}_1$ and $\mathcal{B}_2$ are $T$-classes and $j_1=j_2$, by Lemma 5.6, there exist a real number $\lambda\neq0$ such that
$$F_{{\bf p}''}=\{\lambda{\bf e}_{j_1}+{\bf p}''\}.$$
However, since both $\mathcal{A}$ and $\mathcal{A}+\mathcal{B}_1+\mathcal{B}_2$ are $T$-classes and $j=j_3$, by Lemma 5.6, there exist a real number $\lambda'\neq0$ such that
$$F_{{\bf p}''}=\{\lambda'{\bf e}_j+{\bf p}''\},$$
which contradicts $j\neq j_1$. Therefore, if $\mathcal{A}+\mathcal{B}_1+\mathcal{B}_2$ is a $T$-class, then we have $c_{\scriptscriptstyle \mathcal{B}_1+\mathcal{B}_2}=0$ and
$$c_{\scriptscriptstyle \mathcal{B}_1+\mathcal{B}_2}+c_{\scriptscriptstyle \mathcal{A}+\mathcal{B}_1+\mathcal{B}_2}=8.$$

As a conclusion, in this case, we have
$$c_{\scriptscriptstyle \mathcal{B}_1+\mathcal{B}_2}+c_{\scriptscriptstyle \mathcal{A}+\mathcal{B}_1+\mathcal{B}_2}\leq8.$$

\medskip
\noindent
{\bf Case 2.} Both $\mathcal{B}_1$ and $\mathcal{A}+\mathcal{B}_1$ are $V$-classes, $\mathcal{B}_2$ is $T$-classes and $\mathcal{A}+\mathcal{B}_2$ satisfy $c_{\scriptscriptstyle \mathcal{A}+\mathcal{B}_2}=2$.

Assume the coefficients of $\mathcal{B}_1$, $\mathcal{A}+\mathcal{B}_1$ and $\mathcal{B}_2$ are $(\boldsymbol{\epsilon},h_1)$, $(\boldsymbol{\epsilon}',h'_1)$ and $(j',\delta',t')$, respectively. Since $\mathcal{A}$ is a $T$-class, $\mathcal{B}_1$ and $\mathcal{A}+\mathcal{B}_1$ is a $V$-class, by Lemma 5.5, we have
$$\boldsymbol{\epsilon}'=\tau_j(\boldsymbol{\epsilon}),\quad \prod_{i\neq j}\epsilon_i=\delta.\eqno(5.26)$$

If $\mathcal{B}_1+\mathcal{B}_2$ is a $T$-class, since $(\mathcal{B}_1+\mathcal{B}_2)+\mathcal{B}_2=\mathcal{B}_1$, by Lemma 5.6, we have
$$c_{\scriptscriptstyle \mathcal{B}_1}\leq2,$$
which contradicts Lemma 5.2. Therefore, $\mathcal{B}_1+\mathcal{B}_2$ is not a $T$-class. Similarly, one can deduce that $\mathcal{A}+\mathcal{B}_1+\mathcal{B}_2$ is not a $T$-class.

If $\mathcal{B}_1+\mathcal{B}_2$ is a $V$-class, assume its coefficients are $(\boldsymbol{\eta},h_2)$. Since $(\mathcal{B}_1+\mathcal{B}_2)+\mathcal{B}_2=\mathcal{B}_1$, by Lemma 5.5, we have
$$\boldsymbol{\epsilon}=\tau_{j'}(\boldsymbol{\eta}),\quad \prod_{i\neq j'}\eta_i=\delta'.\eqno(5.27)$$
If $j'=j$, then by (5.26) and (5.27), we have
$$\delta=\prod_{i\neq j}\epsilon_i=\prod_{i\neq j'}\epsilon_i=\prod_{i\neq j'}\eta_i=\delta'.$$
Thus, by Lemma 5.3, we have
$$\mathcal{B}_2=\mathcal{A},$$
which contradicts $\{\mathcal{B}_2,\mathcal{A}+\mathcal{B}_2\}\in U_\mathcal{A}$. Therefore, we have 
$$j'\neq j.$$
By (5.26) and (5.27), we have
$$\prod_{i\neq j}\eta_i=\eta_{j'}\cdot\prod_{i\neq j,j'}\eta_i=(-\epsilon_{j'})\cdot\prod_{i\neq j,j'}\epsilon_i=-\prod_{i\neq j}\epsilon_i=-\delta.$$
Since $\mathcal{A}$ is a $T$-class with coefficients $(j,\delta,t)$, by Lemma 5.5, we have
$$c_{\scriptscriptstyle \mathcal{A}+\mathcal{B}_1+\mathcal{B}_2}\leq1.$$

Therefore, if one of $\mathcal{B}_1+\mathcal{B}_2$ and $\mathcal{A}+\mathcal{B}_1+\mathcal{B}_2$ is a $V$-class, then we have
$$c_{\scriptscriptstyle \mathcal{B}_1+\mathcal{B}_2}+c_{\scriptscriptstyle \mathcal{A}+\mathcal{B}_1+\mathcal{B}_2}\leq5+1=6.$$

If both $\mathcal{B}_1+\mathcal{B}_2$ and $\mathcal{A}+\mathcal{B}_1+\mathcal{B}_2$ are not $T$-class or $V$-class, then by Lemma 5.1 and Lemma 5.2, we have
$$c_{\scriptscriptstyle \mathcal{B}_1+\mathcal{B}_2}+c_{\scriptscriptstyle \mathcal{A}+\mathcal{B}_1+\mathcal{B}_2}\leq4+4=8.$$

As a conclusion, in this case, we have
$$c_{\scriptscriptstyle \mathcal{B}_1+\mathcal{B}_2}+c_{\scriptscriptstyle \mathcal{A}+\mathcal{B}_1+\mathcal{B}_2}\leq8.$$

\medskip
\noindent
{\bf Case 3.} Both $\mathcal{B}_1, \mathcal{A}+\mathcal{B}_1, \mathcal{B}_2$ and $\mathcal{A}+\mathcal{B}_2$ are $V$-classes.

Assume their coefficients are $(\boldsymbol{\epsilon},h_1)$, $(\boldsymbol{\epsilon}',h'_1)$, $(\boldsymbol{\eta},h_2)$ and $(\boldsymbol{\eta}',h'_2)$, respectively. Since $\mathcal{A}$ is a $T$-class with coefficients $(j,\delta,t)$, $\mathcal{B}_1$ and $\mathcal{A}+\mathcal{B}_1$ are $V$-classes, by Lemma 5.5, we have
$$\boldsymbol{\epsilon}'=\tau_j(\boldsymbol{\epsilon}),\quad \prod_{i\neq j}\epsilon_i=\delta.\eqno(5.28)$$

If $\mathcal{B}_1+\mathcal{B}_2$ is a $T$-class, assume its coefficients are $(j',\delta',t')$. Since both 
$$(\mathcal{B}_1+\mathcal{B}_2)+\mathcal{B}_1=\mathcal{B}_2$$ 
and 
$$(\mathcal{B}_1+\mathcal{B}_2)+(\mathcal{A}+\mathcal{B}_1)=\mathcal{A}+\mathcal{B}_2$$ 
are $V$-classes, by Lemma 5.5, we have
$$\prod_{i\neq j'}\epsilon_i=\delta',\quad \prod_{i\neq j'}\epsilon'_i=\delta'.\eqno(5.29)$$
If $j'\neq j$, then by (5.28) and (5.29), we have
$$\delta'=\prod_{i\neq j'}\epsilon_i=\epsilon_j\cdot\prod_{i\neq j,j'}\epsilon_i=(-\epsilon'_j)\cdot\prod_{i\neq j,j'}\epsilon'_i=-\prod_{i\neq j'}\epsilon'_i=-\delta',$$
which is a contradiction. If $j'=j$, by (5.28) and (5.29), we have
$$\delta=\delta'.$$
Thus, by Lemma 5.3, we have
$$\mathcal{B}_1+\mathcal{B}_2=\mathcal{A},$$
which contradicts $\{\mathcal{B}_1,\mathcal{A}+\mathcal{B}_1\}$ and $\{\mathcal{B}_2,\mathcal{A}+\mathcal{B}_2\}$ are two different sets. Therefore, $\mathcal{B}_1+\mathcal{B}_2$ cannot be a $T$-class. Similarly, $\mathcal{A}+\mathcal{B}_1+\mathcal{B}_2$ also cannot be a $T$-class.

If $\mathcal{B}_1+\mathcal{B}_2$ is a $V$-class, assume its coefficients are $(\boldsymbol{\xi},h_3)$. Since both $\mathcal{B}_1,\mathcal{B}_2$ and $\mathcal{B}_1+\mathcal{B}_2$ are $V$-classes, both $\mathcal{B}_1+\mathcal{B}_2,\mathcal{A}+\mathcal{B}_1$ and $\mathcal{A}+\mathcal{B}_2$ are $V$-classes, by Lemma 5.4, we have
$$\{\pm\boldsymbol{\epsilon}\}=\{\pm\boldsymbol{\eta}\}=\{\pm\boldsymbol{\xi}\},\quad \{\pm\boldsymbol{\epsilon}'\}=\{\pm\boldsymbol{\eta}'\}=\{\pm\boldsymbol{\xi}\},$$
which yields $\{\pm\boldsymbol{\epsilon}\}=\{\pm\boldsymbol{\epsilon}'\}$, contradicts (5.27). Therefore, $\mathcal{B}_1+\mathcal{B}_2$ cannot be a $V$-class. Similarly, $\mathcal{A}+\mathcal{B}_1+\mathcal{B}_2$ also cannot be a $V$-class.

Therefore, both $\mathcal{B}_1+\mathcal{B}_2$ and $\mathcal{A}+\mathcal{B}_1+\mathcal{B}_2$ are not $T$-class or $V$-class. Thus, in this case, by Lemma 5.1 and Lemma 5.2, we have
$$c_{\scriptscriptstyle \mathcal{B}_1+\mathcal{B}_2}+c_{\scriptscriptstyle \mathcal{A}+\mathcal{B}_1+\mathcal{B}_2}\leq4+4=8.$$

\bigskip
As a conclusion of the above three cases, for every two different elements
$$\{\mathcal{B}_1,\mathcal{A}+\mathcal{B}_1\},\ \{\mathcal{B}_2,\mathcal{A}+\mathcal{B}_2\}\in U_{\mathcal{A},10},$$
we have
$$c_{\scriptscriptstyle \mathcal{B}_1+\mathcal{B}_2}+c_{\scriptscriptstyle \mathcal{A}+\mathcal{B}_1+\mathcal{B}_2}\leq8.\eqno(5.30)$$
Thus, we have the element
$$\{\mathcal{B}_1+\mathcal{B}_2,\mathcal{A}+\mathcal{B}_1+\mathcal{B}_2\}\in U_\mathcal{A}\setminus U_{\mathcal{A},10}.\eqno(5.31)$$

If $U_{\mathcal{A},10}=\emptyset$, then by (4.2), (5.24) and (5.25), we have
$$s(L)\leq20+8+(2^4-1)\cdot9=163.$$
Otherwise, assume ${\rm card}\{U_{\mathcal{A},10}\}=k>0$ and
$$U_{\mathcal{A},10}=\big\{\{\mathcal{B}_1,\mathcal{A}+\mathcal{B}_1\},\ldots,\{\mathcal{B}_k,\mathcal{A}+\mathcal{B}_k\}\big\}.$$
Then by (5.30) and (5.31), there exist $(k-1)$ different elements
$$\{\mathcal{B}_1+\mathcal{B}_2,\mathcal{A}+\mathcal{B}_1+\mathcal{B}_2\},\ldots,\{\mathcal{B}_1+\mathcal{B}_k,\mathcal{A}+\mathcal{B}_1+\mathcal{B}_k\}\in U_\mathcal{A}\setminus U_{\mathcal{A},10}$$
such that
$$c_{\scriptscriptstyle \mathcal{B}_1+\mathcal{B}_2}+c_{\scriptscriptstyle \mathcal{A}+\mathcal{B}_1+\mathcal{B}_2},\ldots,c_{\scriptscriptstyle \mathcal{B}_1+\mathcal{B}_k}+c_{\scriptscriptstyle \mathcal{A}+\mathcal{B}_1+\mathcal{B}_k}\leq8.$$
Therefore, by (4.2), (5.24) and (5.25), we have
$$s(L)\leq20+8+(2^4-1)\cdot9+k\cdot(10-9)-(k-1)(9-8)=164.$$
Lemma 5.7 is proved.
\end{proof}

\medskip
\noindent
{\bf Lemma 5.8.} {\it If there exist a class $\mathcal{A}\in(P_K/2P_K)\setminus\{{\bf o}\}$ such that $\mathcal{A}$ is a $V$-class and there does not exist a class $\mathcal{B}\in(P_K/2P_K)\setminus\{{\bf o}\}$ such that $\mathcal{B}$ is a $T$-class, then we have
$$s(L)\leq161.$$}
\begin{proof}
By the definition of $V$-class, there exist a projected point ${\bf p}_1\in\mathcal{A}$, a point $\boldsymbol{\epsilon}=(\epsilon_1,\ldots,\epsilon_5)\in\{-1,1\}^5$ and a real number $\frac{1}{2}<h_1<1$ such that
$$F_{{\bf p}_1}=V_{\boldsymbol{\epsilon},h_1}({\bf p}_1)=\{{\bf u}_i:\ {\bf u}_i=\epsilon_i{\bf e}_i-(1-h_1)\boldsymbol{\epsilon}+{\bf p}_1,\ 1\leq i\leq5\}.$$
By Lemma 5.1 and Lemma 5.2, for every element $\{\mathcal{B},\mathcal{A}+\mathcal{B}\}\in U_\mathcal{A}$, we have
$$c_{\scriptscriptstyle \mathcal{B}}+c_{\scriptscriptstyle \mathcal{A}+\mathcal{B}}\leq10,\eqno(5.32)$$
and the equality holds if and only if both $\mathcal{B}$ and $\mathcal{A}+\mathcal{B}$ are $V$-classes.

If for every element $\{\mathcal{B},\mathcal{A}+\mathcal{B}\}\in U_\mathcal{A}$, we have
$$c_{\scriptscriptstyle \mathcal{B}}+c_{\scriptscriptstyle \mathcal{A}+\mathcal{B}}\leq9,$$
then by (4.2) and (5.24), we have
$$s(L)\leq20+5+(2^4-1)\cdot9=160.$$

Otherwise, suppose there exist an element $\{\mathcal{B},\mathcal{A}+\mathcal{B}\}\in U_\mathcal{A}$ such that both $\mathcal{B}$ and $\mathcal{A}+\mathcal{B}$ are $V$-classes. By the definition of $V$-class and Lemma 5.4, there exists two projected points ${\bf p}_2\in\mathcal{B}$, ${\bf p}_3\in\mathcal{A}+\mathcal{B}$ and two real numbers $\frac{1}{2}<h_2,h_3<1$ such that
$$F_{{\bf p}_2}=V_{\boldsymbol{\epsilon},h_2}({\bf p}_2)=\{{\bf u}'_i:\ {\bf u}'_i=\epsilon_i{\bf e}_i-(1-h_2)\boldsymbol{\epsilon}+{\bf p}_2,\ 1\leq i\leq5\},$$
$$F_{{\bf p}_3}=V_{\boldsymbol{\epsilon},h_3}({\bf p}_3)=\{{\bf u}''_i:\ {\bf u}''_i=\epsilon_i{\bf e}_i-(1-h_3)\boldsymbol{\epsilon}+{\bf p}_3,\ 1\leq i\leq5\}$$
and
$${\bf p}_1+{\bf p}_2+{\bf p}_3={\bf o},\qquad h_1+h_2+h_3=2.$$ 
Therefore, for the lattice points ${\bf u}'_1\in F_{{\bf p}_2}$ and ${\bf u}''_1\in F_{{\bf p}_3}$, we have
\begin{align}
{\bf u}'_1+{\bf u}''_1
&=2\epsilon_1{\bf e}_1-(2-h_2-h_3)\boldsymbol{\epsilon}+{\bf p}_2+{\bf p}_3\notag\\
&=2\epsilon_1{\bf e}_1-h_1\boldsymbol{\epsilon}-{\bf p}_1,\notag
\end{align}
which can be determined by the class $\mathcal{A}$. Since 
$$Q({\bf p}_1)=2-\big(h_1^2+4(1-h_1)^2\big)=-5h_1^2+8h_1-2,$$ 
by expanding, we have
\begin{eqnarray*}
Q({\bf u}'_1+{\bf u}''_1)\hspace{-0.2cm} &= \hspace{-0.2cm}
&Q(2\epsilon_1{\bf e}_1-h_1\boldsymbol{\epsilon})+Q({\bf p}_1)\\
\hspace{-0.2cm} &= \hspace{-0.2cm}&(2-h_1)^2+4h_1^2-5h_1^2+8h_1-2\\
\hspace{-0.2cm} &= \hspace{-0.2cm}&2+4h_1.
\end{eqnarray*}
Thus, we have
\begin{align}
Q({\bf u}'_1-{\bf u}''_1)
&=2\big(Q({\bf u}'_1)+Q({\bf u}''_1)\big)-Q({\bf u}'_1+{\bf u}''_1)\notag\\
&=8-(2+4h_1)\notag\\
&=6-4h_1,\tag{5.33}
\end{align}
which can be determined by the class $\mathcal{A}$.

If there exist another element $\{\mathcal{B}',\mathcal{A}+\mathcal{B}'\}\in U_\mathcal{A}$ such that both $\mathcal{B}'$ and $\mathcal{A}+\mathcal{B}'$ are $V$-classes, then similar to (5.33) and (5.34), there exist two lattice points ${\bf v}'_1,{\bf v}''_1\in{\rm Min}(L)$ such that
$$\pi_{\scriptscriptstyle K}({\bf v}'_1)\in\mathcal{B}',\qquad \pi_{\scriptscriptstyle K}({\bf v}''_1)\in\mathcal{A}+\mathcal{B}'$$
and
$${\bf v}'_1+{\bf v}''_1={\bf u}'_1+{\bf u}''_1,\qquad Q({\bf v}'_1-{\bf v}''_1)=Q({\bf u}'_1-{\bf u}''_1).\eqno(5.34)$$
Since $\pi_{\scriptscriptstyle K}({\bf u}'_1)={\bf p}_2\in\mathcal{B}$, we have 
$${\bf u}'_1\neq{\bf v}'_1,\ {\bf v}''_1,$$ 
which yields
$$Q({\bf u}'_1-{\bf v}'_1)+Q({\bf u}'_1-{\bf v}''_1)\geq2m(L)=4.$$
On the other hand, since $\frac{1}{2}<h_1<1$, by (5.33) and (5.34), we have
\begin{eqnarray*}
Q({\bf u}'_1-{\bf v}'_1)+Q({\bf u}'_1-{\bf v}''_1)\hspace{-0.2cm} &= \hspace{-0.2cm}
&\frac{1}{2}\Big(Q\big(({\bf u}'_1-{\bf v}'_1)+({\bf u}'_1-{\bf v}''_1)\big)+Q\big(({\bf u}'_1-{\bf v}'_1)-({\bf u}'_1-{\bf v}''_1)\big)\Big)\\
\hspace{-0.2cm} &= \hspace{-0.2cm}&\frac{1}{2}\big(Q({\bf u}'_1-{\bf u}''_1)+Q({\bf v}'_1-{\bf v}''_1)\big)\\
\hspace{-0.2cm} &= \hspace{-0.2cm}&6-4h_1<4,
\end{eqnarray*}
which is a contradiction.

Therefore, there are at most one element $\{\mathcal{B},\mathcal{A}+\mathcal{B}\}\in U_\mathcal{A}$ satisfy
$$c_{\scriptscriptstyle \mathcal{B}}+c_{\scriptscriptstyle {\mathcal{A}+\mathcal{B}}}=10.$$
Combining with (4.2), (5.24) and (5.32), we have
$$s(L)\leq20+5+1\cdot10+(2^4-1-1)\cdot9=161.$$

As a conclusion, Lemma 5.8 is proved.
\end{proof}

\medskip
\noindent
{\bf Theorem 1.3.} {\it If $L$ contains $D_5$ and does not contain $E_6$ or $D_6$, then
$$s(L)\leq164.$$}
\begin{proof}
Let $K=D_5\subset L$ and $L$ does not contain $E_6$ or $D_6$. By Lemma 5.7 and Lemma 5.8, if there exist a class $\mathcal{B}\in(P_K/2P_K)\setminus\{{\bf o}\}$ such that $\mathcal{B}$ is a $T$-class or a $V$-class, then we have
$$s(L)\leq164.$$

On the other hand, if for all classes $\mathcal{B}\in(P_K/2P_K)\setminus\{{\bf o}\}$, $\mathcal{B}$ is not a $T$-class or a $V$-class, then by Lemma 5.2, we have
$$c_{\scriptscriptstyle \mathcal{B}}\leq4,\qquad \mathcal{B}\in(P_K/2P_K)\setminus\{{\bf o}\}.$$
By Lemma 2.2 and (4.4), we have
$$m(P_K)\geq2-\mbox{$\frac{5}{4}$}=\mbox{$\frac{3}{4}$}.$$
Thus, by (2.10) and (4.2), we have
$$s(L)\leq20+(2^5-1)\cdot4=144.$$

As a conclusion, Theorem 1.3 is proved.
\end{proof}

\vspace{1cm}
\noindent
{\LARGE\bf 6. Proof of Theorem 1.4}

\bigskip
\noindent
In this section, we assume $L$ does not contain $D_5$.

For the lattice $L$, define $[{\rm Min}(L)]=\{[{\bf u}]_L:\ {\bf u}\in{\rm Min}(L)\}$. By Lemma 2.7, we have
$${\rm card}\{[{\rm Min}(L)]\}=s(L).$$ 
Denote $[{\rm Min}(L)]=\{\mathcal{B}_1,\ldots,\mathcal{B}_{s(L)}\}.$

For an arbitrary class $\mathcal{B}\in(L/2L)\setminus\{{\bf o}\}$, define 
$$h_\mathcal{B}={\rm card}\big\{\{\mathcal{B}_{i_1},\mathcal{B}_{i_2}\}\subset [{\rm Min}(L)]:\ \mathcal{B}_{i_1}+\mathcal{B}_{i_2}=\mathcal{B}\big\}.$$
Clearly, we have
$$\sum_{\mathcal{B}\in(L/2L)\setminus\{{\bf o}\}}h_\mathcal{B}=\binom{s(L)}{2}.\eqno(6.1)$$

\medskip
\noindent
{\bf Lemma 6.1.} {\it For a class $\mathcal{B}\in(L/2L)\setminus\{{\bf o}\}$ such that $h_\mathcal{B}>0$, if there exist two lattice points ${\bf u},{\bf v}\in{\rm Min}(L)$ such that $[{\bf u}]_L+[{\bf v}]_L=\mathcal{B}$, then we have
$$2\leq \mu(\mathcal{B})=4-2|\langle{\bf u},{\bf v}\rangle|\leq4.\eqno(6.2)$$
Furthermore, if $\mu(\mathcal{B})<4$, then there exist a lattice point ${\bf k}\in L$ such that
$$S(\mathcal{B})=\{\pm{\bf k}\}$$
and ${\bf k}$ is primitive in $L$.}
\begin{proof}
By choosing the signs of ${\bf u}$ and ${\bf v}$, we assume $\langle{\bf u},{\bf v}\rangle\leq0$. Define a lattice point ${\bf k}={\bf u}+{\bf v}$. Then we have ${\bf k}\in\mathcal{B}$ and
$$Q({\bf k})=Q({\bf u})+Q({\bf v})-2|\langle{\bf u},{\bf v}\rangle|\leq4.$$
If there exists another lattice point ${\bf k}'\in\mathcal{B}$ such that $Q({\bf k}')<Q({\bf k})$, then we have
$$Q({\bf k}')+Q({\bf k})<8,$$
which contradicts Lemma 2.7. Therefore, we have
$$2\leq \mu(\mathcal{B})=Q({\bf k})=4-2|\langle{\bf u},{\bf v}\rangle|\leq4.$$

Furthermore, if $\mu(\mathcal{B})<4$, then by Lemma 2.7, we have
$$S(\mathcal{B})=\{\pm{\bf k}\}.$$
If ${\bf k}$ is not primitive in $L$, we have
$$Q({\bf k})\geq4\cdot m(L)=8,$$
which is a contradiction.

As a conclusion, Lemma 6.1 is proved.
\end{proof}

\medskip
\noindent
{\bf Lemma 6.2.} {\it For four points ${\bf x}_1,{\bf x}_2,{\bf x}_3,{\bf x}_4\in\mathbb{E}^n$ such that 
$$Q({\bf x}_i)=\rho,\qquad 1\leq i\leq4$$ 
and 
$${\bf x}_1+{\bf x}_2+{\bf x}_3+{\bf x}_4={\bf o},$$
we have
$$Q({\bf x}_1+{\bf x}_2)+Q({\bf x}_1+{\bf x}_3)+Q({\bf x}_1+{\bf x}_4)=4\rho$$
and $\{{\bf x}_1+{\bf x}_2,{\bf x}_1+{\bf x}_3,{\bf x}_1+{\bf x}_4\}$ are pairwise orthogonal.}
\begin{proof}
By expanding, we have
\begin{eqnarray*}
Q({\bf x}_1+{\bf x}_2)+Q({\bf x}_1+{\bf x}_3)+Q({\bf x}_1+{\bf x}_4)\hspace{-0.2cm} &= \hspace{-0.2cm}&6\rho+2\langle{\bf x}_1,{\bf x}_2\rangle+2\langle{\bf x}_1,{\bf x}_3\rangle+2\langle{\bf x}_1,{\bf x}_4\rangle\\
\hspace{-0.2cm} &= \hspace{-0.2cm}&6\rho+2\langle{\bf x}_1,-{\bf x}_1\rangle\\
\hspace{-0.2cm} &= \hspace{-0.2cm}&4\rho.
\end{eqnarray*}
Since 
$$Q({\bf x}_1+{\bf x}_2+{\bf x}_3)=Q({\bf x}_4)=\rho,$$
by expanding, we have
$$3\rho+2\langle{\bf x}_1,{\bf x}_2\rangle+2\langle{\bf x}_1,{\bf x}_3\rangle+2\langle{\bf x}_2,{\bf x}_3\rangle=\rho,$$
which yields
$$\langle{\bf x}_1+{\bf x}_2,{\bf x}_1+{\bf x}_3\rangle=0.$$ 
Similarly, one can deduce that 
$$\langle{\bf x}_1+{\bf x}_2,{\bf x}_1+{\bf x}_4\rangle=0,\quad \langle{\bf x}_1+{\bf x}_3,{\bf x}_1+{\bf x}_4\rangle=0.$$

As a conclusion, Lemma 6.2 is proved.
\end{proof}

For the lattice $L$, define
$$n_{\scriptscriptstyle L}={\rm card}\{\Lambda\subset L:\ \Lambda\ {\rm is\ equivalent\ to}\ D_4\}.$$

\medskip
\noindent
{\bf Lemma 6.3.} {\it For the lattice $L$, we have
$$\sum_{\mathcal{B}\in(L/2L)\setminus\{{\bf o}\}}\Big(\mu(\mathcal{B})-\frac{8}{3}\Big)\cdot\binom{h_\mathcal{B}}{2}=12\cdot n_{\scriptscriptstyle L}.$$}
\begin{proof}
Define a collection of sets
$$[{\rm Min}(L,4)]=\big\{\{\mathcal{B}_{i_1},\mathcal{B}_{i_2},\mathcal{B}_{i_3},\mathcal{B}_{i_4}\}\subset [{\rm Min}(L)]:\ \mathcal{B}_{i_1}+\mathcal{B}_{i_2}+\mathcal{B}_{i_3}+\mathcal{B}_{i_4}={\bf o}\big\}.$$

For an arbitrary element $\{\mathcal{B}_{i_1},\mathcal{B}_{i_2},\mathcal{B}_{i_3},\mathcal{B}_{i_4}\}\in [{\rm Min}(L,4)]$, denote it by $T_{\{i_1,i_2,i_3,i_4\}}$. On the one hand, we have
$$\mathcal{B}_{i_1}+\mathcal{B}_{i_2}=\mathcal{B}_{i_3}+\mathcal{B}_{i_4},\quad \mathcal{B}_{i_1}+\mathcal{B}_{i_3}=\mathcal{B}_{i_2}+\mathcal{B}_{i_4}$$
and 
$$\mathcal{B}_{i_1}+\mathcal{B}_{i_4}=\mathcal{B}_{i_2}+\mathcal{B}_{i_3}$$
are three different classes. On the other hand, for arbitrary two different pairs $\{\mathcal{B}_{k_1},\mathcal{B}_{k_2}\}$, $\{\mathcal{B}_{k_3},\mathcal{B}_{k_4}\}\subset[{\rm Min}(L)]$ which satisfy
$$\mathcal{B}_{k_1}+\mathcal{B}_{k_2}=\mathcal{B}_{k_3}+\mathcal{B}_{k_4},$$
we have
$$\{\mathcal{B}_{k_1},\mathcal{B}_{k_2},\mathcal{B}_{k_3},\mathcal{B}_{k_4}\}\in [{\rm Min}(L,4)].$$
Therefore, by the definition of $h_\mathcal{B}$, we have
$$\sum_{\mathcal{B}\in(L/2L)\setminus\{{\bf o}\}}\binom{h_\mathcal{B}}{2}=3\cdot{\rm card}\{[{\rm Min}(L,4)]\}$$
and
$$\sum_{\mathcal{B}\in(L/2L)\setminus\{{\bf o}\}}\mu(\mathcal{B})\cdot\binom{h_\mathcal{B}}{2}=\sum_{T_{\{i_1,i_2,i_3,i_4\}}\in[{\rm Min}(L,4)]}\Big(\sum_{j=2}^{4}\mu(\mathcal{B}_{i_1}+\mathcal{B}_{i_j})\Big),$$
which yields
$$\sum_{\mathcal{B}\in(L/2L)\setminus\{{\bf o}\}}\Big(\mu(\mathcal{B})-\frac{8}{3}\Big)\cdot\binom{h_\mathcal{B}}{2}=\sum_{T_{\{i_1,i_2,i_3,i_4\}}\in[{\rm Min}(L,4)]}\Big(\Big(\sum_{j=2}^{4}\mu(\mathcal{B}_{i_1}+\mathcal{B}_{i_j})\Big)-8\Big).\eqno(6.3)$$

For an element $T_{\{i_1,i_2,i_3,i_4\}}\in [{\rm Min}(L,4)]$, choose lattice points 
$${\bf u}_{i_j}\in\mathcal{B}_{i_j},\qquad 1\leq j\leq4$$
such that ${\bf u}_{i_j}\in{\rm Min}(L)$.

If we can choose the signs of ${\bf u}_{i_1},{\bf u}_{i_2},{\bf u}_{i_3}$ and ${\bf u}_{i_4}$ to make them satisfy
$${\bf u}_{i_1}+{\bf u}_{i_2}+{\bf u}_{i_3}+{\bf u}_{i_4}={\bf o},$$
then by Lemma 6.2, we have
$$Q({\bf u}_{i_1}+{\bf u}_{i_2})+Q({\bf u}_{i_1}+{\bf u}_{i_3})+Q({\bf u}_{i_1}+{\bf u}_{i_4})=8.$$
Clearly, we have
$$2\leq Q({\bf u}_{i_1}+{\bf u}_{i_2}),\ Q({\bf u}_{i_1}+{\bf u}_{i_3}),\ Q({\bf u}_{i_1}+{\bf u}_{i_4})\leq4.$$
Thus, by Lemma 2.7, we have
$$\mu(\mathcal{B}_{i_1}+\mathcal{B}_{i_2})=Q({\bf u}_{i_1}+{\bf u}_{i_2}),\quad \mu(\mathcal{B}_{i_1}+\mathcal{B}_{i_3})=Q({\bf u}_{i_1}+{\bf u}_{i_3})$$
and 
$$\mu(\mathcal{B}_{i_1}+\mathcal{B}_{i_4})=Q({\bf u}_{i_1}+{\bf u}_{i_4}),$$
which yields
$$\Big(\sum_{j=2}^{4}\mu(\mathcal{B}_{i_1}+\mathcal{B}_{i_j})\Big)-8=0.\eqno(6.4)$$

If
$$\epsilon_1{\bf u}_{i_1}+\epsilon_2{\bf u}_{i_2}+\epsilon_3{\bf u}_{i_3}+\epsilon_4{\bf u}_{i_4}\neq{\bf o},\qquad (\epsilon_1,\epsilon_2,\epsilon_3,\epsilon_4)\in\{-1,1\}^4,$$
then combining with
\begin{eqnarray*}
\sum_{(\epsilon_2,\epsilon_3,\epsilon_4)\in\{-1,1\}^3}Q\Big(\frac{{\bf u}_{i_1}+\epsilon_2{\bf u}_{i_2}+\epsilon_3{\bf u}_{i_3}+\epsilon_4{\bf u}_{i_4}}{2}\Big)\hspace{-0.2cm} &= \hspace{-0.2cm}
&2\big(Q({\bf u}_{i_1})+Q({\bf u}_{i_2})+Q({\bf u}_{i_3})+Q({\bf u}_{i_4})\big)\\
\hspace{-0.2cm} &= \hspace{-0.2cm}&16
\end{eqnarray*}
and
$$\frac{{\bf u}_{i_1}+\epsilon_2{\bf u}_{i_2}+\epsilon_3{\bf u}_{i_3}+\epsilon_4{\bf u}_{i_4}}{2}\in L\setminus\{{\bf o}\},$$ 
we have
$$Q\Big(\frac{{\bf u}_{i_1}+\epsilon_2{\bf u}_{i_2}+\epsilon_3{\bf u}_{i_3}+\epsilon_4{\bf u}_{i_4}}{2}\Big)=2,\qquad (\epsilon_2,\epsilon_3,\epsilon_4)\in\{-1,1\}^3.$$
By expanding 
$$\sum_{(\epsilon_3,\epsilon_4)\in\{-1,1\}^2}Q\Big(\frac{{\bf u}_{i_1}+{\bf u}_{i_2}+\epsilon_3{\bf u}_{i_3}+\epsilon_4{\bf u}_{i_4}}{2}\Big)=8,$$
we have 
$$\langle{\bf u}_{i_1},{\bf u}_{i_2}\rangle=0.$$ 
Similarly, one can deduce that $\{{\bf u}_{i_1},{\bf u}_{i_2},{\bf u}_{i_3},{\bf u}_{i_4}\}$ are pairwise orthogonal. Thus, by Lemma 6.1, we have
$$\mu(\mathcal{B}_{i_1}+\mathcal{B}_{i_2})=\mu(\mathcal{B}_{i_1}+\mathcal{B}_{i_3})=\mu(\mathcal{B}_{i_1}+\mathcal{B}_{i_4})=4,$$
which yields
$$\Big(\sum_{j=2}^{4}\mu(\mathcal{B}_{i_1}+\mathcal{B}_{i_j})\Big)-8=4.\eqno(6.5)$$

Define ${\bf u}=\frac{1}{2}({\bf u}_{i_1}+{\bf u}_{i_2}+{\bf u}_{i_3}+{\bf u}_{i_4})$ and
$$\Lambda=\mathbb{Z}{\bf u}_{i_1}+\mathbb{Z}{\bf u}_{i_2}+\mathbb{Z}{\bf u}_{i_3}+\mathbb{Z}{\bf u}_{i_4}+\mathbb{Z}{\bf u}.$$
Since ${\bf u}\in L$, we have $\Lambda$ is a four-dimensional sublattice of $L$. Define
$${\bf v}_1=\mbox{$\frac{{\bf u}_{i_1}+{\bf u}_{i_2}}{2}$},\quad {\bf v}_2=\mbox{$\frac{{\bf u}_{i_1}-{\bf u}_{i_2}}{2}$},\quad {\bf v}_3=\mbox{$\frac{{\bf u}_{i_3}+{\bf u}_{i_4}}{2}$},\quad {\bf v}_4=\mbox{$\frac{{\bf u}_{i_3}-{\bf u}_{i_4}}{2}$}.$$
Clearly, we have
$$Q({\bf v}_1)=Q({\bf v}_2)=Q({\bf v}_3)=Q({\bf v}_4)=1$$
and $\{{\bf v}_1,{\bf v}_2,{\bf v}_3,{\bf v}_4\}$ are pairwise orthogonal. Combining with
$$\big\{\pm{\bf v}_i\pm{\bf v}_j:\ \{i,j\}\subset\{1,2,3,4\}\big\}\subset\Lambda,$$
we have $\Lambda$ is equivalent to $D_4$. Therefore, for an element $T_{\{i_1,i_2,i_3,i_4\}}\in [{\rm Min}(L,4)]$ such that
$$\pm{\bf u}_{i_1}\pm{\bf u}_{i_2}\pm{\bf u}_{i_3}\pm{\bf u}_{i_4}\neq{\bf o},$$
its corresponding to a lattice
$$\Lambda=(\mathbb{R}{\bf u}_{i_1}+\mathbb{R}{\bf u}_{i_2}+\mathbb{R}{\bf u}_{i_3}+\mathbb{R}{\bf u}_{i_4})\cap L,$$
which is equivalent to $D_4$.

On the other hand, for an arbitrary four-dimensional sublattice $\Lambda$ of $L$ which equivalent to $D_4$, one can verify that it has exactly twelve pairs of shortest vectors $\{\pm{\bf u}'_1,\ldots,\pm{\bf u}'_{12}\}$ and there are exactly three subsets $\{\pm{\bf u}'_{i_1},\pm{\bf u}'_{i_2},\pm{\bf u}'_{i_3},\pm{\bf u}'_{i_4}\}$ satisfy
$$[{\bf u}'_{i_1}]_L+[{\bf u}'_{i_2}]_L+[{\bf u}'_{i_3}]_L+[{\bf u}'_{i_4}]_L={\bf o}$$
and
$$\pm{\bf u}'_{i_1}\pm{\bf u}'_{i_2}\pm{\bf u}'_{i_3}\pm{\bf u}'_{i_4}\neq{\bf o}.$$
Therefore, for each four-dimensional sublattice $\Lambda$ of $L$ which equivalent to $D_4$, there are exactly three different elements $T_{\{i_1,i_2,i_3,i_4\}}\in [{\rm Min}(L,4)]$ corresponding to it. Combining with (6.3), (6.4), (6.5) and the definition of $n_{\scriptscriptstyle L}$, we have
$$\sum_{\mathcal{B}\in(L/2L)\setminus\{{\bf o}\}}\Big(\mu(\mathcal{B})-\frac{8}{3}\Big)\cdot\binom{h_\mathcal{B}}{2}=3n_{\scriptscriptstyle L}\cdot4=12\cdot n_L,$$
Lemma 6.3 is proved.
\end{proof}

Suppose there exist a class $\mathcal{B}^{\small\bullet}\in (L/2L)\setminus\{{\bf o}\}$ which satisfying 
$$h_{\mathcal{B}^{\small\bullet}}>0,\qquad \mu(\mathcal{B}^{\small\bullet})<4.$$
By Lemma 6.1, there exist a primitive lattice point ${\bf k}^{\small\bullet}\in L$ such that
$$S(\mathcal{B}^{\small\bullet})=\{\pm{\bf k}^{\small\bullet}\},\qquad \mu(\mathcal{B}^{\small\bullet})=Q({\bf k}^{\small\bullet}).$$
For the one-dimensional lattice $\mathbb{Z}{\bf k}^{\small\bullet}$, since
$$R(\mathbb{Z}{\bf k}^{\small\bullet})^2=Q\big(\mbox{$\frac{{\bf k}^{\small\bullet}}{2}$}\big)=\mbox{$\frac{\mu(\mathcal{B}^{\small\bullet})}{4}$}<1,$$
by Lemma 2.2, we have $\pi_{\mathbb{Z}{\bf k}^{\small\bullet}}(L)$ is a nine-dimensional lattice.

By the definition of $h_{\mathcal{B}^{\small\bullet}}$, there exist exactly $h_{\mathcal{B}^{\small\bullet}}$ pairs of lattice points $\{{\bf u}_i,{\bf v}_i\}\subset {\rm Min}(L)$ such that
$${\bf u}_i+{\bf v}_i={\bf k}^{\small\bullet},\qquad 1\leq i\leq h_{\mathcal{B}^{\small\bullet}}.$$
Since $Q({\bf u}_i)=2$ and $Q({\bf k}^{\small\bullet}-{\bf u}_i)=Q({\bf v}_i)=2$, we have 
$$\langle{\bf u}_i,{\bf k}^{\small\bullet}\rangle=\mbox{$\frac{\mu(\mathcal{B}^{\small\bullet})}{2}$},\qquad 1\leq i\leq h_{\mathcal{B}^{\small\bullet}}.$$
Define
$${\bf w}_i={\bf u}_i-\mbox{$\frac{{\bf k}^{\small\bullet}}{2}$}.$$
Thus, we have 
$$\langle{\bf w}_i,{\bf k}^{\small\bullet}\rangle=0,\qquad 1\leq i\leq h_{\mathcal{B}^{\small\bullet}}\eqno(6.6)$$ 
and
$$Q({\bf w}_i)=2-\mbox{$\frac{\mu(\mathcal{B}^{\small\bullet})}{4}$},\qquad 1\leq i\leq h_{\mathcal{B}^{\small\bullet}}.\eqno(6.7)$$

Define 
$$M=\Big\{\sum_{i=1}^{h_{\mathcal{B}^{\small\bullet}}}z_i{\bf w}_i:\ z_i\in\mathbb{Z}\Big\}.$$
By the definition of ${\bf w}_i$ and (6.6), we have
$${\bf w}_i=\pi_{\mathbb{Z}{\bf k}^{\small\bullet}}({\bf u}_i)\in\pi_{\mathbb{Z}{\bf k}^{\small\bullet}}(L),\qquad 1\leq i\leq h_{\mathcal{B}^{\small\bullet}}$$
which yields
$$M\subset\pi_{\mathbb{Z}{\bf k}^{\small\bullet}}(L)\eqno(6.8)$$
is a lattice.

\medskip
\noindent
{\bf Lemma 6.4.} {\it For the lattice $M$, we have 
$$m(M)=2-\mbox{$\frac{\mu(\mathcal{B}^{\small\bullet})}{4}$}$$ 
and
$$\{\pm{\bf w}_i:\ 1\leq i\leq h_{\mathcal{B}^{\small\bullet}}\}\subset {\rm Min}(M).$$}
\begin{proof}
Since $M\subset\pi_{\mathbb{Z}{\bf k}^{\small\bullet}}(L)$, for each point ${\bf m}\in M\setminus\{{\bf o}\}$, there exists a lattice point ${\bf u}\in L$ such that
$${\bf u}={\bf m}+l{\bf k}^{\small\bullet},\qquad |l|\leq\mbox{$\frac{1}{2}$}.$$
Therefore, we have
$$Q({\bf m})=Q({\bf u})-l^2Q({\bf k}^{\small\bullet})\geq2-\mbox{$\frac{\mu(\mathcal{B}^{\small\bullet})}{4}$}.$$
Combining with (6.7), we have
$$m(M)=2-\mbox{$\frac{\mu(\mathcal{B}^{\small\bullet})}{4}$}$$
and
$$\{\pm{\bf w}_i:\ 1\leq i\leq h_{\mathcal{B}^{\small\bullet}}\}\subset {\rm Min}(M).$$
Lemma 6.4 is proved.
\end{proof}

Define 
$$M_0=\Big\{{\bf m}=\sum_{i=1}^{h_{\mathcal{B}^{\small\bullet}}}z_i{\bf w}_i\in M:\ \sum_{i=1}^{h_{\mathcal{B}^{\small\bullet}}}z_i\ {\rm is\ even}\Big\}.$$
Suppose there exist two representations for a lattice point ${\bf m}\in M$:
$${\bf m}=\sum_{i=1}^{h_{\mathcal{B}^{\small\bullet}}}z_i{\bf w}_i=\sum_{i=1}^{h_{\mathcal{B}^{\small\bullet}}}z'_i{\bf w}_i.$$
By the definition of ${\bf w}_i$, we have
$$\sum_{i=1}^{h_{\mathcal{B}^{\small\bullet}}}(z_i-z'_i){\bf u}_i-\Big(\frac{1}{2}\sum_{i=1}^{h_{\mathcal{B}^{\small\bullet}}}(z_i-z'_i)\Big){\bf k}^{\small\bullet}=\sum_{i=1}^{h_{\mathcal{B}^{\small\bullet}}}(z_i-z'_i){\bf w}_i={\bf o}.$$
Since ${\bf u}_i\in L$ and ${\bf k}^{\small\bullet}$ is a primitive lattice point in $L$, we have
$$\sum_{i=1}^{h_{\mathcal{B}^{\small\bullet}}}z_i\equiv\sum_{i=1}^{h_{\mathcal{B}^{\small\bullet}}}z'_i\ ({\rm mod}\ 2).$$
Thus, $M_0$ is well defined. It is clear that 
$${\bf w}_i\in M\setminus M_0,\qquad 1\leq i\leq h_{\mathcal{B}^{\small\bullet}}$$
and $M_0$ is a sublattice of $M$, whose index is two.

For an arbitrary lattice point 
$${\bf m}=\sum_{i=1}^{h_{\mathcal{B}^{\small\bullet}}}z_i{\bf w}_i\in M_0,$$ 
by the definition of ${\bf w}_i$ and $M_0$, we have
$${\bf m}=\sum_{i=1}^{h_{\mathcal{B}^{\small\bullet}}}z_i{\bf u}_i-\Big(\frac{1}{2}\sum_{i=1}^{h_{\mathcal{B}^{\small\bullet}}}z_i\Big){\bf k}^{\small\bullet}\in L.$$
Therefore, we have
$$M_0\subset L\eqno(6.9)$$
is a sublattice of $L$. Thus, we have
$$m(M_0)\geq m(L)=2.\eqno(6.10)$$

\medskip
\noindent
{\bf Lemma 6.5.} {\it If there exist $r$ numbers of distinct classes $[{\bf w}_{i_1}]_M,\ldots,[{\bf w}_{i_r}]_M\in M/2M$ such that
$$\sum_{j=1}^{r}[{\bf w}_{i_j}]_M={\bf o},$$
where $r=4$ or $6$, then for all the $2^r$ numbers of the signed half-sums
$$\frac{1}{2}\sum_{j=1}^{r}\epsilon_{i_j}{\bf w}_{i_j},\qquad (\epsilon_{i_1},\ldots,\epsilon_{i_r})\in\{-1,1\}^r,$$
there are exactly $2^{r-1}$ numbers of them belong to $M_0$, and the sum of the squared lengths of these $2^{r-1}$ numbers of vectors is $2^{r-3}r\Big(2-\frac{\mu(\mathcal{B}^{\small\bullet})}{4}\Big)$.

Furthermore, if $r=4$, then there are at most one pair of 
$$\frac{1}{2}\sum_{j=1}^{r}\epsilon_{i_j}{\bf w}_{i_j},\qquad (\epsilon_{i_1},\ldots,\epsilon_{i_r})\in\{-1,1\}^r$$ is ${\bf o}$; if $r=6$ and any four of $[{\bf w}_{i_1}]_M,\ldots,[{\bf w}_{i_r}]_M$ have a nonzero sum, then there are at most one pair of 
$$\frac{1}{2}\sum_{j=1}^{r}\epsilon_{i_j}{\bf w}_{i_j},\qquad (\epsilon_{i_1},\ldots,\epsilon_{i_r})\in\{-1,1\}^r$$
is ${\bf o}$.}
\begin{proof}
Since $\sum_{j=1}^{r}[{\bf w}_{i_j}]_M={\bf o}$, we have
$$\sum_{j=1}^{r}{\bf w}_{i_j}\in2M,$$
which yields
$$\frac{1}{2}\sum_{j=1}^{r}\epsilon_{i_j}{\bf w}_{i_j}\in M,\qquad (\epsilon_{i_1},\ldots,\epsilon_{i_r})\in\{-1,1\}^r.$$
For an arbitrary point $(\epsilon_{i_1},\ldots,\epsilon_{i_r})\in\{-1,1\}^r$ such that
$$\frac{1}{2}\sum_{j=1}^{r}\epsilon_{i_j}{\bf w}_{i_j}\in M\setminus M_0,$$ 
by the definition of $M_0$, we have
$$\frac{1}{2}(-\epsilon_{i_1}){\bf w}_{i_1}+\frac{1}{2}\sum_{j=2}^{r}\epsilon_{i_j}{\bf w}_{i_j}\in M_0.$$
Therefore, there are exactly half of
$$\frac{1}{2}\sum_{j=1}^{r}\epsilon_{i_j}{\bf w}_{i_j},\qquad (\epsilon_{i_1},\ldots,\epsilon_{i_r})\in\{-1,1\}^r$$
belong to $M_0$.

By expanding and using (6.7), we have
\begin{align}
\sum_{M_0}Q\Big(\frac{1}{2}\sum_{j=1}^{r}\epsilon_{i_j}{\bf w}_{i_j}\Big)
&=\frac{1}{4}\sum_{M_0}\sum_{j=1}^{r}Q({\bf w}_{i_j})+\frac{1}{2}\sum_{M_0}\sum_{j_1<j_2}\epsilon_{i_{j_1}}\epsilon_{i_{j_2}}\langle{\bf w}_{i_{j_1}},{\bf w}_{i_{j_2}}\rangle\notag\\
&=2^{r-3}r\Big(2-\mbox{$\frac{\mu(\mathcal{B}^{\small\bullet})}{4}$}\Big)+\frac{1}{2}\sum_{j_1<j_2}\langle{\bf w}_{i_{j_1}},{\bf w}_{i_{j_2}}\rangle\sum_{M_0}\epsilon_{i_{j_1}}\epsilon_{i_{j_2}},\tag{6.11}
\end{align}
where $\sum_{M_0}$ denotes the sum over all the $(\epsilon_{i_1},\ldots,\epsilon_{i_r})\in\{-1,1\}^r$ such that 
$$\frac{1}{2}\sum_{j=1}^{r}\epsilon_{i_j}{\bf w}_{i_j}\in M_0.$$

For each pair of number $\{j_1,j_2\}\subset\{1,\ldots,r\}$, there exists a number $j_3\in\{1,\ldots, r\}\setminus\{j_1,j_2\}$. By the definition of $M_0$, we have
$$\frac{1}{2}(\epsilon_{i_{j_1}}{\bf w}_{i_{j_1}}+\epsilon_{i_{j_2}}{\bf w}_{i_{j_2}}+\epsilon_{i_{j_3}}{\bf w}_{i_{j_3}})+\frac{1}{2}\sum_{j\notin\{j_1,j_2,j_3\}}\epsilon_{i_{j}}{\bf w}_{i_{j}}\in M_0$$
if and only if
$$\frac{1}{2}\big(\epsilon_{i_{j_1}}{\bf w}_{i_{j_1}}+(-\epsilon_{i_{j_2}}){\bf w}_{i_{j_2}}+(-\epsilon_{i_{j_3}}){\bf w}_{i_{j_3}}\big)+\frac{1}{2}\sum_{j\notin\{j_1,j_2,j_3\}}\epsilon_{i_{j}}{\bf w}_{i_{j}}\in M_0,$$
which yields
$$\sum_{M_0}\epsilon_{i_{j_1}}\epsilon_{i_{j_2}}=0,\qquad \{j_1,j_2\}\subset\{1,\ldots,r\}.$$
Combining with (6.11), we have
$$\sum_{M_0}Q\Big(\frac{1}{2}\sum_{j=1}^{r}\epsilon_{i_j}{\bf w}_{i_j}\Big)=2^{r-3}r\Big(2-\mbox{$\frac{\mu(\mathcal{B}^{\small\bullet})}{4}$}\Big).$$

Suppose there exist two points $(\epsilon_{i_1},\ldots,\epsilon_{i_r}),(\epsilon'_{i_1},\ldots,\epsilon'_{i_r})\in\{-1,1\}^r$ such that
$$\frac{1}{2}\sum_{j=1}^{r}\epsilon_{i_j}{\bf w}_{i_j}=\frac{1}{2}\sum_{j=1}^{r}\epsilon'_{i_j}{\bf w}_{i_j}={\bf o}$$
and $(\epsilon_{i_1},\ldots,\epsilon_{i_r})\neq\pm(\epsilon'_{i_1},\ldots,\epsilon'_{i_r})$. Without loss of generality, we assume $\epsilon_{i_1}=\epsilon'_{i_1}=1$. Let
$$J=\big\{j:\ \epsilon_{i_j}\neq\epsilon'_{i_j}\big\}.$$
Since 
$$\sum_{j=1}^{r}\frac{\epsilon_{i_j}-\epsilon'_{i_j}}{2}{\bf w}_{i_j}={\bf o}\in M_0,\eqno(6.12)$$
by the definition of $M_0$, we have ${\rm card}\{J\}$ is even. Combining with $1\notin J,$ we have
$${\rm card}\{J\}\ {=}\left\{
\begin{aligned}
&2,\quad & {\rm if}&\ r=4,\\
&2\ {\rm or}\ 4\quad & {\rm if}&\ r=6.\\
\end{aligned}
\right .$$

If ${\rm card}\{J\}=2$, denote $J=\{j_1,j_2\}$. By (6.12), we have
$$[{\bf w}_{i_{j_1}}]_M+[{\bf w}_{i_{j_2}}]_M={\bf o},$$
which contradicts that $[{\bf w}_{i_{j_1}}]_M$ and $[{\bf w}_{i_{j_2}}]_M$ are two distinct classes.

If $r=6$ and ${\rm card}\{J\}=4$, denote $J=\{j_1,j_2,j_3,j_4\}$. By (6.12), we have
$$[{\bf w}_{i_{j_1}}]_M+[{\bf w}_{i_{j_2}}]_M+[{\bf w}_{i_{j_3}}]_M+[{\bf w}_{i_{j_4}}]_M={\bf o},$$
which contradicts the assumption.

As a conclusion, if $r=4$, then there are at most one pair of 
$$\frac{1}{2}\sum_{j=1}^{r}\epsilon_{i_j}{\bf w}_{i_j},\qquad (\epsilon_{i_1},\ldots,\epsilon_{i_r})\in\{-1,1\}^r$$
is ${\bf o}$; if $r=6$ and any four of $[{\bf w}_{i_1}]_M,\ldots,[{\bf w}_{i_r}]_M$ have a nonzero sum, then there are at most one pair of 
$$\frac{1}{2}\sum_{j=1}^{r}\epsilon_{i_j}{\bf w}_{i_j},\qquad (\epsilon_{i_1},\ldots,\epsilon_{i_r})\in\{-1,1\}^r$$
is ${\bf o}$. Lemma 6.5 is proved.
\end{proof}

For a lattice point ${\bf k}\in L$, define
$$n_{\scriptscriptstyle L}({\bf k})={\rm card}\{\Lambda\subset L:\ \Lambda\ {\rm is\ equivalent\ to}\ D_4,\ {\bf k}\in\Lambda\}.$$

\medskip
\noindent
{\bf Lemma 6.6.} {\it If $2<\mu(\mathcal{B}^{\small\bullet})<4$, then for arbitrary four different classes $[{\bf w}_{i_1}]_M$, $[{\bf w}_{i_2}]_M$, $[{\bf w}_{i_3}]_M$ and $[{\bf w}_{i_4}]_M$, where $\{i_1,\ldots,i_4\}\subset\{1,\ldots,h_{\mathcal{B}^{\small\bullet}}\}$, we have
$$[{\bf w}_{i_1}]_M+[{\bf w}_{i_2}]_M+[{\bf w}_{i_3}]_M+[{\bf w}_{i_4}]_M\neq{\bf o}.$$
If $\mu(\mathcal{B}^{\small\bullet})=2$, then we have
\begin{eqnarray*}
{\rm card}\big\{\{[{\bf w}_{i_1}]_M,[{\bf w}_{i_2}]_M,[{\bf w}_{i_3}]_M,[{\bf w}_{i_4}]_M\}:\hspace{-0.30cm} &[ \hspace{-0.42cm}&{\bf w}_{i_1}]_M+[{\bf w}_{i_2}]_M+[{\bf w}_{i_3}]_M+[{\bf w}_{i_4}]_M={\bf o},\\
\hspace{-0.42cm} &\{ \hspace{-0.35cm}&i_1,\ldots,i_4\}\subset\{1,\ldots,h_{\mathcal{B}^{\small\bullet}}\}\big\}=n_{\scriptscriptstyle L}({\bf k}^{\small\bullet}).
\end{eqnarray*}}
\begin{proof}
Suppose there exist four different classes $[{\bf w}_{i_1}]_M$, $[{\bf w}_{i_2}]_M$, $[{\bf w}_{i_3}]_M$ and $[{\bf w}_{i_4}]_M$, where $\{i_1,\ldots,i_4\}\subset\{1,\ldots,h_{\mathcal{B}^{\small\bullet}}\}$, such that
$$[{\bf w}_{i_1}]_M+[{\bf w}_{i_2}]_M+[{\bf w}_{i_3}]_M+[{\bf w}_{i_4}]_M={\bf o}.$$
By Lemma 6.5, there exist four elements of $(\epsilon_{i_2},\epsilon_{i_3},\epsilon_{i_4})\in\{-1,1\}^3$ such that
$$\mbox{$\frac{1}{2}$}({\bf w}_{i_1}+\epsilon_{i_2}{\bf w}_{i_2}+\epsilon_{i_3}{\bf w}_{i_3}+\epsilon_{i_4}{\bf w}_{i_4})\in M_0$$
and the sum of the squared lengths is $4\Big(2-\frac{\mu(\mathcal{B}^{\small\bullet})}{4}\Big)$. Since $\mu(\mathcal{B}^{\small\bullet})\geq2$, we have
$$4\Big(2-\frac{\mu(\mathcal{B}^{\small\bullet})}{4}\Big)\leq6.$$
Combining with (6.10) and Lemma 6.5, we have one of these four elements which belong to $M_0$ is ${\bf o}$ and
$$6\leq3m(M_0)\leq4\Big(2-\frac{\mu(\mathcal{B}^{\small\bullet})}{4}\Big)\leq6,$$
which yields the other three have squared lengths $m(M_0)$ and
$$m(M_0)=2,\qquad \mu(\mathcal{B}^{\small\bullet})=2.\eqno(6.13)$$
Therefore, we have $Q({\bf k}^{\small\bullet})=\mu(\mathcal{B}^{\small\bullet})=2$.

By choosing the signs of ${\bf w}_{i_1},{\bf w}_{i_2},{\bf w}_{i_3}$ and ${\bf w}_{i_4}$, we assume
$${\bf w}_{i_1}+{\bf w}_{i_2}+{\bf w}_{i_3}+{\bf w}_{i_4}={\bf o}.\eqno(6.14)$$
Define 
$${\bf m}_1={\bf w}_{i_1}+{\bf w}_{i_2},\quad {\bf m}_2={\bf w}_{i_1}+{\bf w}_{i_3},\quad {\bf m}_3={\bf w}_{i_1}+{\bf w}_{i_4}$$
and
$${\bf m}_4=\mbox{$\frac{1}{2}({\bf m}_1+{\bf m}_2+{\bf m}_3+{\bf k}^{\small\bullet})$}.$$
Define 
$$\Lambda=\mathbb{Z}{\bf m}_1+\mathbb{Z}{\bf m}_2+\mathbb{Z}{\bf m}_3+\mathbb{Z}{\bf m}_4$$
and
$${\bf v}_1=\mbox{$\frac{{\bf m}_1+{\bf m}_2}{2}$},\quad {\bf v}_2=\mbox{$\frac{{\bf m}_1-{\bf m}_2}{2}$},\quad {\bf v}_3=\mbox{$\frac{{\bf m}_3+{\bf k}^{\small\bullet}}{2}$},\quad {\bf v}_4=\mbox{$\frac{{\bf m}_3-{\bf k}^{\small\bullet}}{2}$}.$$
By Lemma 6.2, (6.7) and (6.13), we have $\{{\bf m}_1,{\bf m}_2,{\bf m}_3\}$ are pairwise orthogonal and
$$Q({\bf m}_1)+Q({\bf m}_2)+Q({\bf m}_3)=4\cdot Q({\bf w}_i)=6.\eqno(6.15)$$
Combining with (6.6), we have $\{{\bf m}_1,{\bf m}_2,{\bf m}_3,{\bf k}^{\small\bullet}\}$ are pairwise orthogonal. By the definition of $M_0$, we have ${\bf m}_1,{\bf m}_2,{\bf m}_3\in M_0\setminus\{{\bf o}\}$. Combining with (6.13) and (6.15), we have
$$Q({\bf m}_1)=Q({\bf m}_2)=Q({\bf m}_3)=2.\eqno(6.16)$$
By the definition of ${\bf k}^{\small\bullet}$, ${\bf w}_i$ and (6.14), we have
\begin{eqnarray*}
{\bf m}_4\hspace{-0.2cm} &= \hspace{-0.2cm}&\mbox{$\frac{1}{2}$}(3{\bf w}_{i_1}+{\bf w}_{i_2}+{\bf w}_{i_3}+{\bf w}_{i_4}+{\bf k}^{\small\bullet})\\
\hspace{-0.2cm} &= \hspace{-0.2cm}&\mbox{$\frac{1}{2}$}(2{\bf w}_{i_1}+{\bf k}^{\small\bullet})\in L.
\end{eqnarray*}
Therefore, we have
$$Q({\bf v}_1)=Q({\bf v}_2)=Q({\bf v}_3)=Q({\bf v}_4)=1,$$
$\{{\bf v}_1,{\bf v}_2,{\bf v}_3,{\bf v}_4\}$ are pairwise orthogonal and
$$\big\{\pm{\bf v}_i\pm{\bf v}_j:\ \{i,j\}\subset\{1,2,3,4\}\big\}\subset\Lambda,$$
which yields $\Lambda$ is equivalent to $D_4$ and ${\bf k}^{\small\bullet}\in\Lambda$.

On the other hand, suppose there exist a sublattice $\Lambda\subset L$ which equivalent to $D_4$ and ${\bf k}^{\small\bullet}\in\Lambda$. Without loss of generality, we assume $\Lambda=D_4$ and ${\bf k}^{\small\bullet}={\bf e}_1+{\bf e}_2$. Clearly, there are exactly four pairs of $\{{\bf u}_i,{\bf v}_i\}\subset{\rm Min}(\Lambda)$ such that
$${\bf u}_i+{\bf v}_i={\bf k}^{\small\bullet},$$
which are
$${\bf u}_1={\bf e}_1+{\bf e}_3,\qquad {\bf v}_1={\bf e}_2-{\bf e}_3,$$
$${\bf u}_2={\bf e}_1-{\bf e}_3,\qquad {\bf v}_2={\bf e}_2+{\bf e}_3,$$
$${\bf u}_3={\bf e}_1+{\bf e}_4,\qquad {\bf v}_3={\bf e}_2-{\bf e}_4,$$
$${\bf u}_4={\bf e}_1-{\bf e}_4,\qquad {\bf v}_4={\bf e}_2+{\bf e}_4.$$
By the definition of ${\bf w}_i$, we have
$${\bf w}_1={\bf u}_1-\mbox{$\frac{1}{2}$}{\bf k}^{\small\bullet}=\mbox{$\frac{1}{2}$}({\bf e}_1-{\bf e}_2)+{\bf e}_3,$$
$${\bf w}_2={\bf u}_2-\mbox{$\frac{1}{2}$}{\bf k}^{\small\bullet}=\mbox{$\frac{1}{2}$}({\bf e}_1-{\bf e}_2)-{\bf e}_3,$$
$${\bf w}_3={\bf u}_3-\mbox{$\frac{1}{2}$}{\bf k}^{\small\bullet}=\mbox{$\frac{1}{2}$}({\bf e}_1-{\bf e}_2)+{\bf e}_4,$$
$${\bf w}_4={\bf u}_4-\mbox{$\frac{1}{2}$}{\bf k}^{\small\bullet}=\mbox{$\frac{1}{2}$}({\bf e}_1-{\bf e}_2)-{\bf e}_4.$$
It is clear that
$${\bf w}_1+{\bf w}_2={\bf w}_3+{\bf w}_4.$$
By Lemma 6.4, we have
$${\bf w}_1,\ldots,{\bf w}_4\in{\rm Min}(M).$$
Combining with Lemma 2.7, we have $[{\bf w}_1]_M,\ldots,[{\bf w}_4]_M$ are four different classes and
$$[{\bf w}_1]_M+\ldots+[{\bf w}_4]_M={\bf o}.$$
Therefore, if $\mu(\mathcal{B}^{\small\bullet})=2$, then by the definition of $n_{\scriptscriptstyle L}({\bf k}^{\small\bullet})$, we have
\begin{eqnarray*}
{\rm card}\big\{\{[{\bf w}_{i_1}]_M,[{\bf w}_{i_2}]_M,[{\bf w}_{i_3}]_M,[{\bf w}_{i_4}]_M\}:\hspace{-0.30cm} &[ \hspace{-0.42cm}&{\bf w}_{i_1}]_M+[{\bf w}_{i_2}]_M+[{\bf w}_{i_3}]_M+[{\bf w}_{i_4}]_M={\bf o},\\
\hspace{-0.42cm} &\{ \hspace{-0.35cm}&i_1,\ldots,i_4\}\subset\{1,\ldots,h_{\mathcal{B}^{\small\bullet}}\}\big\}=n_{\scriptscriptstyle L}({\bf k}^{\small\bullet}).
\end{eqnarray*}

As a conclusion, Lemma 6.6 is proved.
\end{proof}

\medskip
\noindent
{\bf Lemma 6.7.} {\it For a set $B\subset\mathbb{F}^m_2$ with $m\leq9$, if there exists a nonzero linear map $\phi$ from $\mathbb{F}^m_2$ to $\mathbb{F}_2$ such that
$$\phi({\bf b})=1$$
holds for all elements ${\bf b}\in B$, then we have
$${\rm card}\{B\}\leq18+n(B),$$
where $n(B)={\rm card}\big\{\{{\bf b}_{i_1},{\bf b}_{i_2},{\bf b}_{i_3},{\bf b}_{i_4}\}\subset B: {\bf b}_{i_1}\oplus{\bf b}_{i_2}\oplus{\bf b}_{i_3}\oplus{\bf b}_{i_4}={\bf o}\big\}$.}
\begin{proof}
Choose an element ${\bf b}_0\in B$ and define
$$B_0=\{{\bf b}\oplus{\bf b}_0:\ {\bf b}\in B\}.$$
Clearly, for all the elements ${\bf b}\oplus{\bf b}_0\in B_0$, we have
$$\phi({\bf b}\oplus{\bf b}_0)=0.$$
Thus, we have
$$B_0\subset {\rm ker}\phi\equiv\mathbb{F}_2^{m-1}.$$
If $n(B)=0$, then for arbitrary four different elements $({\bf b}+{\bf b}_0),({\bf b}'+{\bf b}_0),({\bf b}''+{\bf b}_0),({\bf b}'''+{\bf b}_0)\in B_0$, we have
$$({\bf b}+{\bf b}_0)+({\bf b}'+{\bf b}_0)+({\bf b}''+{\bf b}_0)+({\bf b}'''+{\bf b}_0)\neq{\bf o},$$
which yields $B_0$ is a {\it Sidon set} in $\mathbb{F}_2^8$. By \cite[Table 2]{Cz01}, we have
$${\rm card}\{B\}={\rm card}\{B_0\}\leq18.$$

If $n(B)\neq0$, then there exist $n(B)$ numbers of set
$$\{{\bf b}_{i_1},{\bf b}_{j_1},{\bf b}_{k_1},{\bf b}_{l_1}\},\ldots,\{{\bf b}_{i_{n(B)}},{\bf b}_{j_{n(B)}},{\bf b}_{k_{n(B)}},{\bf b}_{l_{n(B)}}\}\subset B$$
such that
$${\bf b}_{i_1}+{\bf b}_{j_1}+{\bf b}_{k_1}+{\bf b}_{l_1},\ldots,{\bf b}_{i_{n(B)}}+{\bf b}_{j_{n(B)}}+{\bf b}_{k_{n(B)}}+{\bf b}_{l_{n(B)}}={\bf o}.$$
Define $B'_0=B_0\setminus(\{{\bf b}_{i_1}+{\bf b}_0\}\cup\ldots\cup\{{\bf b}_{i_{n(B)}}+{\bf b}_0\})$. For arbitrary
four different elements $({\bf b}+{\bf b}_0),({\bf b}'+{\bf b}_0),({\bf b}''+{\bf b}_0),({\bf b}'''+{\bf b}_0)\in B'_0$, we have
$$({\bf b}+{\bf b}_0)+({\bf b}'+{\bf b}_0)+({\bf b}''+{\bf b}_0)+({\bf b}'''+{\bf b}_0)\neq{\bf o},$$
which yields $B'_0$ is a Sidon set in $\mathbb{F}_2^8$. By \cite{Cz01}, we have
$${\rm card}\{B'_0\}\leq18,$$
which yields
$${\rm card}\{B\}={\rm card}\{B_0\}\leq{\rm card}\{B'_0\}+n(B)\leq18+n(B).$$

As a conclusion, Lemma 6.7 is proved.
\end{proof}

\medskip
\noindent
{\bf Lemma 6.8.} {\it For the class $\mathcal{B}^{\small\bullet}$, we have
$$h_{\mathcal{B}^{\small\bullet}}\ {\leq}\left\{
\begin{aligned}
&18+n_{\scriptscriptstyle L}({\bf k}^{\small\bullet}),\quad & {\rm if}&\ \mu(\mathcal{B}^{\small\bullet})=2,\\
&18,\quad & {\rm if}&\ 2< \mu(\mathcal{B}^{\small\bullet})\leq3,\\
&10,\quad & {\rm if}&\ 3<\mu(\mathcal{B}^{\small\bullet})<4.
\end{aligned}
\right .$$}
\begin{proof}
For the lattice $M$, assume ${\rm dim}(M)=m$. By (6.8), we have
$$m\leq{\rm dim}(L)-1=9.$$
By Lemma 2.7 and Lemma 6.4, we have
$$[{\bf w}_1]_M,\ldots,[{\bf w}_{h_{\mathcal{B}^{\small\bullet}}}]_M\in M/2M\cong\mathbb{F}^m_2$$
are pairwise different classes. Define a nonzero linear map $\phi$ from $M/2M$ to $\mathbb{F}_2$ by
$$\phi([{\bf w}]_M)=\sum_{i}z_i\ ({\rm mod}\ 2),$$
where the lattice point ${\bf w}=\sum_{i}z_i{\bf w}_i\in M$. It is clear that $\phi$ is well defined and 
$$\phi([{\bf w}_i]_M)=1,\qquad 1\leq i\leq h_{\mathcal{B}^{\small\bullet}}.$$
Therefore, combining with Lemma 6.6 and Lemma 6.7, we have
$$h_{\mathcal{B}^{\small\bullet}}\ {\leq}\left\{
\begin{aligned}
&18+n_{\scriptscriptstyle L}({\bf k}^{\small\bullet}),\quad & {\rm if}&\ \mu(\mathcal{B}^{\small\bullet})=2,\\
&18,\quad & {\rm if}&\ 2< \mu(\mathcal{B}^{\small\bullet})<4.
\end{aligned}
\right .\eqno(6.17)$$

If $3<\mu(\mathcal{B}^{\small\bullet})<4$, then for arbitrary six different classes $[{\bf w}_{i_1}]_M$, $[{\bf w}_{i_2}]_M$, $[{\bf w}_{i_3}]_M$, $[{\bf w}_{i_4}]_M$, $[{\bf w}_{i_5}]_M$ and $[{\bf w}_{i_6}]_M$, we have
$$[{\bf w}_{i_1}]_M+[{\bf w}_{i_2}]_M+[{\bf w}_{i_3}]_M+[{\bf w}_{i_4}]_M+[{\bf w}_{i_5}]_M+[{\bf w}_{i_6}]_M\neq{\bf o}.\eqno(6.18)$$
Otherwise, by Lemma 6.5, there exist $2^{6-1}=32$ numbers of
$$\frac{1}{2}\sum_{j=1}^{6}\epsilon_{i_j}{\bf w}_{i_j},\qquad (\epsilon_{i_1},\ldots,\epsilon_{i_6})\in\{-1,1\}^6$$
belonging to $M_0$ and the sum of the squared lengths of these thirty-two vectors is
$$2^{6-3}\cdot6\cdot\Big(2-\frac{\mu(\mathcal{B}^{\small\bullet})}{4}\Big)<8\cdot6\cdot\frac{5}{4}=60.$$
However, by Lemma 6.5 and Lemma 6.6, there are at most one pair of these thirty-two vectors are ${\bf o}$. Combining with (6.10), the sum of the squared lengths of these thirty-two vectors is at least
$$(32-2)\cdot m(M_0)\geq60,$$
which is a contradiction.

For $r$ numbers of different classes $[{\bf w}_{i_1}]_M,\ldots,[{\bf w}_{i_r}]_M$, if
$$[{\bf w}_{i_1}]_M+\ldots+[{\bf w}_{i_r}]_M={\bf o},$$
then we have
$${\bf w}_{i_1}+\ldots+{\bf w}_{i_r}\in2M\subset M_0.$$
Thus, by the definition of $M_0$, $r$ is an even number. Combining with Lemma 6.6 and (6.18), we have 
$$r\geq8.$$

Suppose $h_{\mathcal{B}^{\small\bullet}}\geq11$. Since $m\leq9$, there exist two different points 
$${\bf b}=(b_1,\ldots,b_{11}),\ {\bf b}'=(b'_1,\ldots,b'_{11})\in\mathbb{F}^{11}_2\setminus\{{\bf o}\}$$ 
such that
$$\sum_{i=1}^{11}b_i[{\bf w}_i]_M=\sum_{i=1}^{11}b'_i[{\bf w}_i]_M={\bf o}.$$
Thus, we have
$$\sum_{i=1}^{11}(b_i+b'_i)[{\bf w}_i]_M={\bf o}$$
and
$${\rm wt}({\bf b}),\ {\rm wt}({\bf b}'),\ {\rm wt}({\bf b}\oplus{\bf b}')\geq8.$$
However, since $b_i, b'_i$ and $b_i+b'_i$ cannot be odd simultaneously, we have
$${\rm wt}({\bf b})+{\rm wt}({\bf b}')+{\rm wt}({\bf b}\oplus{\bf b}')\leq2\cdot11=22,$$
which is a contradiction. Therefore, if $3<\mu(\mathcal{B}^{\small\bullet})<4$, then we have
$$h_{\mathcal{B}^{\small\bullet}}\leq10.$$
Combining with (6.17), we have
$$h_{\mathcal{B}^{\small\bullet}}\ {\leq}\left\{
\begin{aligned}
&18+n_{\scriptscriptstyle L}({\bf k}^{\small\bullet}),\quad & {\rm if}&\ \mu(\mathcal{B}^{\small\bullet})=2,\\
&18,\quad & {\rm if}&\ 2< \mu(\mathcal{B}^{\small\bullet})\leq3,\\
&10,\quad & {\rm if}&\ 3<\mu(\mathcal{B}^{\small\bullet})<4.
\end{aligned}
\right .$$
Lemma 6.8 is proved.
\end{proof}

\medskip
\noindent
{\bf Lemma 6.9.} {\it If $L$ does not contain $D_5$, then for a class $\mathcal{B}\in(L/2L)\setminus\{{\bf o}\}$ such that $\mu(\mathcal{B})=4$, we have
$$h_\mathcal{B}\leq3\quad {\rm or}\quad h_\mathcal{B}=6$$
and
$${\rm card}\{\mathcal{B}\in(L/2L)\setminus\{{\bf o}\}:\ \mu(\mathcal{B})=4,\ h_\mathcal{B}=6\}=3\cdot n_{\scriptscriptstyle L}.$$}
\begin{proof}
Assume the set of shortest vectors of $\mathcal{B}$ is
$$S(\mathcal{B})=\{\pm{\bf k}_1,\ldots,\pm{\bf k}_b\}.$$
For each pair of number $\{i,j\}\subset\{1,\ldots,b\}$, since 
$$Q({\bf k}_i)+Q({\bf k}_j)=2\mu(\mathcal{B})=4\cdot m(L),$$
by Lemma 2.7, we have
$$\mbox{$\frac{1}{2}$}({\bf k}_i\pm{\bf k}_j)\in{\rm Min}(L)$$
and
$$\langle{\bf k}_i,{\bf k}_j\rangle=0.$$

If $b\geq5$, then we have
$$Q(\mbox{$\frac{{\bf k}_1}{2}$})=\ldots=Q(\mbox{$\frac{{\bf k}_5}{2}$})=1$$
and they are pairwise orthogonal. Combining with
$$\big\{\mbox{$\pm\frac{1}{2}$}{\bf k}_i\pm\mbox{$\frac{1}{2}$}{\bf k}_j:\ \{i,j\}\subset\{1,\ldots,5\}\big\}\subset L,$$
we have $L$ contains a lattice which equivalent to $D_5$, a contradiction. Thus, we have 
$$b\leq4.\eqno(6.19)$$

On the one hand, for each pair of numbers $\{i,j\}\subset\{1,\ldots,b\}$, the pair of classes $\big\{\big[\frac{{\bf k}_i+{\bf k}_j}{2}\big]_L,\big[\frac{{\bf k}_i-{\bf k}_j}{2}\big]_L\big\}\subset [{\rm Min}(L)]$ satisfies
$$\big[\mbox{$\frac{{\bf k}_i+{\bf k}_j}{2}$}\big]_L+\big[\mbox{$\frac{{\bf k}_i-{\bf k}_j}{2}$}\big]_L=\mathcal{B}.$$
On the other hand, for each pair of classes $\{[{\bf u}]_L,[{\bf v}]_L\}\subset [{\rm Min}(L)]$ such that
$$[{\bf u}]_L+[{\bf v}]_L=\mathcal{B},$$
where ${\bf u},{\bf v}\in{\rm Min}(L)$, by $\mu(\mathcal{B})=4$ and Lemma 6.1, we have $\langle{\bf u},{\bf v}\rangle=0$ and
$$Q({\bf u}+{\bf v})=Q({\bf u}-{\bf v})=4,$$
which yields
$${\bf u}\pm{\bf v}\in S(\mathcal{B}).$$
Thus, there exists a pair of numbers $\{i,j\}\subset\{1,\ldots,b\}$ such that, by choosing the signs of ${\bf u}$ and ${\bf v}$ we have
$${\bf u}+{\bf v}={\bf k}_i,\quad {\bf u}-{\bf v}={\bf k}_j,$$
which yields
$${\bf u}=\mbox{$\frac{1}{2}$}({\bf k}_i+{\bf k}_j),\quad {\bf v}=\mbox{$\frac{1}{2}$}({\bf k}_i-{\bf k}_j).$$
Therefore, by the definition of $h_\mathcal{B}$, we have
$$h_\mathcal{B}=\binom{b}{2}.$$
Combining with $b\leq4$, we have
$$h_\mathcal{B}\leq3\quad {\rm or}\quad h_\mathcal{B}=6.$$

For a sublattice $\Lambda\subset L$ which equivalent to $D_4$, by Table 8, there exist exactly three different classes $[{\bf k}_1]_{\Lambda}$, $[{\bf k}'_1]_{\Lambda}$ and $[{\bf k}''_1]_{\Lambda}$ such that
$$\mu([{\bf k}_1]_{\Lambda}),\ \mu([{\bf k}'_1]_{\Lambda}),\mu([{\bf k}''_1]_{\Lambda})=4\eqno(6.20)$$
and
$$\mbox{$\frac{1}{2}$}{\rm card}\{S([{\bf k}_1]_{\Lambda})\},\ \mbox{$\frac{1}{2}$}{\rm card}\{S([{\bf k}'_1]_{\Lambda})\},\ \mbox{$\frac{1}{2}$}{\rm card}\{S([{\bf k}''_1]_{\Lambda})\}=4,\eqno(6.21)$$
where ${\bf k}_1,{\bf k}'_1,{\bf k}''_1\in\Lambda$ are three different points. By Lemma 2.7 and (6.20), we have
$$\mu([{\bf k}_1]_{L}),\ \mu([{\bf k}'_1]_{L}),\mu([{\bf k}''_1]_{L})=4.$$
By (6.19) and (6.21), we have
$$\mbox{$\frac{1}{2}$}{\rm card}\{S([{\bf k}_1]_{L})\},\ \mbox{$\frac{1}{2}$}{\rm card}\{S([{\bf k}'_1]_{L})\},\ \mbox{$\frac{1}{2}$}{\rm card}\{S([{\bf k}''_1]_{L})\}=4.$$
Thus, we have
$$h_{[{\bf k}_1]_{L}},\ h_{[{\bf k}'_1]_{L}},\ h_{[{\bf k}''_1]_{L}}=6.$$
On the other hand, for each class $\mathcal{B}\in(L/2L)\setminus\{{\bf o}\}$ such that
$$\mu(\mathcal{B})=4$$
and
$$S(\mathcal{B})=\{\pm{\bf k}_1,\ldots,\pm{\bf k}_4\},$$
by the same deduction which we obtained (6.19), we have $L$ contains a lattice $\Lambda$ which equivalent to $D_4$ and $\Lambda$ contains $S(\mathcal{B})$. Therefore, we have
$${\rm card}\{\mathcal{B}\in(L/2L)\setminus\{{\bf o}\}:\ \mu(\mathcal{B})=4,\ h_\mathcal{B}=6\}=3\cdot n_{\scriptscriptstyle L}.$$

As a conclusion, Lemma 6.9 is proved.
\end{proof}

\medskip
\noindent
{\bf Lemma 6.10.} {\it Let $P(t)=\frac{1}{33}(56t^4-24t^2+1)$. We have
$$s(L)+2\cdot\sum_{\mathcal{B}\in(L/2L)\setminus\{{\bf o}\}}h_\mathcal{B}\cdot P\Big(1-\frac{\mu(\mathcal{B})}{4}\Big)\geq0.$$}
\begin{proof}
For a unit vector ${\bf x}=(x_1,\ldots,x_{10})\in\mathbb{E}^{10}$, define
$$\begin{aligned}
T_{i,j,k,l}({\bf x})&=x_ix_jx_kx_l-\mbox{$\frac{1}{14}$}(\delta_{ij}x_kx_l+\delta_{ik}x_jx_l+\delta_{il}x_jx_k+\delta_{jk}x_ix_l+\delta_{jl}x_ix_k+\delta_{kl}x_ix_j)\\
&\quad
+\mbox{$\frac{1}{168}$}(\delta_{ij}\delta_{kl}+\delta_{ik}\delta_{jl}+\delta_{il}\delta_{jk}),
\end{aligned}$$
where $i,j,k,l\in\{1,\ldots,10\}$ and 
$$\delta_{ij}\ {=}\left\{
\begin{aligned}
&1,\quad & {\rm if}&\ i=j,\\
&0,\quad & {\rm if}&\ i\neq j.\\
\end{aligned}
\right .$$

By the definition of $T_{i,j,k,l}({\bf x})$, we have
$$\begin{aligned}
\sum_{i=1}^{10}T_{i,i,k,l}({\bf x})&=x_kx_l-\mbox{$\frac{1}{14}$}(10x_kx_l+x_kx_l+x_kx_l+x_kx_l+x_kx_l+\delta_{kl})\\[-8pt]
&\quad
+\mbox{$\frac{1}{168}$}(10\delta_{kl}+\delta_{kl}+\delta_{kl})\\[3pt]
& =0.
\end{aligned}$$
Therefore, for two unit vectors 
$${\bf x}=(x_1,\ldots,x_{10}),\ {\bf y}=(y_1,\ldots,y_{10})\in\mathbb{E}^{10},$$
we have
\begin{eqnarray*}
\sum_{i,j,k,l}T_{i,j,k,l}({\bf x})\delta_{ij}y_ky_l\hspace{-0.2cm} &= \hspace{-0.2cm}
&\sum_{k,l}\Big(\sum_{i=j}T_{i,j,k,l}({\bf x})\Big)y_ky_l\\\hspace{-0.2cm} &= \hspace{-0.2cm}
&\sum_{k,l}\Big(\sum_{i=1}^{10}T_{i,i,k,l}({\bf x})\Big)y_ky_l\\
\hspace{-0.2cm} &= \hspace{-0.2cm}&0
\end{eqnarray*}
and
\begin{eqnarray*}
\sum_{i,j,k,l}T_{i,j,k,l}({\bf x})\delta_{ij}\delta_{kl}\hspace{-0.2cm} &= \hspace{-0.2cm}
&\sum_{k,l}\Big(\sum_{i=j}T_{i,j,k,l}({\bf x})\Big)\delta_{kl}\\\hspace{-0.2cm} &= \hspace{-0.2cm}
&\sum_{k,l}\Big(\sum_{i=1}^{10}T_{i,i,k,l}({\bf x})\Big)\delta_{kl}\\
\hspace{-0.2cm} &= \hspace{-0.2cm}&0.
\end{eqnarray*}
Thus, by the definition of $T_{i,j,k,l}({\bf x})$, $T_{i,j,k,l}({\bf y})$ and $P(t)$, we have
\begin{eqnarray*}
\sum_{i,j,k,l}T_{i,j,k,l}({\bf x})T_{i,j,k,l}({\bf y})\hspace{-0.2cm} &= \hspace{-0.2cm}
&\sum_{i,j,k,l}T_{i,j,k,l}({\bf x})y_iy_jy_ky_l\\
\hspace{-0.2cm} &= \hspace{-0.2cm}&\Big(\sum_{i=1}^{10}x_iy_i\Big)^4-\frac{6}{14}\Big(\sum_{i=1}^{10}y_i^2\Big)\Big(\sum_{k=1}^{10}x_ky_k\Big)^2+\frac{3}{168}\Big(\sum_{i=1}^{10}y_i^2\Big)\Big(\sum_{k=1}^{10}y_k^2\Big)\\
\hspace{-0.2cm} &= \hspace{-0.2cm}&\langle{\bf x},{\bf y}\rangle^4-\mbox{$\frac{6}{14}$}\langle{\bf x},{\bf y}\rangle^2+\mbox{$\frac{3}{168}$}\\
\hspace{-0.2cm} &= \hspace{-0.2cm}&\mbox{$\frac{33}{56}$}P(\langle{\bf x},{\bf y}\rangle).
\end{eqnarray*}

Assume ${\rm Min}(L)=\{\pm{\bf u}_1,\ldots,\pm{\bf u}_{s(L)}\}$ and let 
$${\bf u}'_i=\mbox{$\frac{1}{\sqrt2}$}{\bf u}_i,\qquad 1\leq i\leq s(L).$$
On the one hand, since all the ${\bf u}'_i$ are unit vectors in $\mathbb{E}^{10}$, we have
\begin{eqnarray*}
\sum_{m,n\in\{1,\ldots,s(L)\}}P(\langle{\bf u}'_m,{\bf u}'_n\rangle)\hspace{-0.2cm} &= \hspace{-0.2cm}
&\frac{56}{33}\sum_{i,j,k,l}\sum_{m,n\in\{1,\ldots,s(L)\}}T_{i,j,k,l}({\bf u}'_m)T_{i,j,k,l}({\bf u}'_n)\\
\hspace{-0.2cm} &= \hspace{-0.2cm}&\frac{56}{33}\sum_{i,j,k,l}\Big(\sum_{m=1}^{s(L)}T_{i,j,k,l}({\bf u}'_m)\Big)^2\\
\hspace{-0.2cm} &\geq \hspace{-0.2cm}&0.
\end{eqnarray*}
On the other hand, for arbitrary two different points ${\bf u}'_m$ and ${\bf u}'_n$, by Lemma 6.1, we have
$$|\langle{\bf u}'_m,{\bf u}'_n\rangle|=\mbox{$\frac{1}{2}$}|\langle{\bf u}_m,{\bf u}_n\rangle|=1-\mbox{$\frac{1}{4}$}\mu([{\bf u}_m+{\bf u}_n]_L).$$
Combining with the definition of $h_\mathcal{B}$ and $P(t)$, we have
\begin{eqnarray*}
\sum_{m,n\in\{1,\ldots,s(L)\}}P(\langle{\bf u}'_m,{\bf u}'_n\rangle)\hspace{-0.2cm} &= \hspace{-0.2cm}
&\sum_{m=1}^{s(L)}P(1)+2\cdot\sum_{1\leq m<n\leq s(L)}P(\langle{\bf u}'_m,{\bf u}'_n\rangle)\\
\hspace{-0.2cm} &= \hspace{-0.2cm}&s(L)+2\cdot\sum_{\mathcal{B}\in(L/2L)\setminus\{{\bf o}\}}h_\mathcal{B}\cdot P\Big(1-\frac{\mu(\mathcal{B})}{4}\Big).
\end{eqnarray*}

As a conclusion, we have
$$s(L)+2\cdot\sum_{\mathcal{B}\in(L/2L)\setminus\{{\bf o}\}}h_\mathcal{B}\cdot P\Big(1-\frac{\mu(\mathcal{B})}{4}\Big)\geq0,$$
Lemma 6.10 is proved.
\end{proof}

\medskip
\noindent
{\bf Lemma 6.11.} {\it If $\mu(\mathcal{B}^{\small\bullet})=2$, then we have
$$\binom{h_{{B}^{\small\bullet}}}{2}\leq255+3\cdot n_L({\bf k}^{\small\bullet}).$$}
\begin{proof}
By Lemma 2.7 and Lemma 6.4, we have
$$[{\bf w}_1]_M,\ldots,[{\bf w}_{h_{{B}^{\small\bullet}}}]_M$$
are different classes. Define a nonzero linear map $\phi$ from $M/2M$ to $\mathbb{F}_2$ by
$$\phi([{\bf w}]_M)=\sum_i z_i\ ({\rm mod}\ 2),$$
where the lattice point ${\bf w}=\sum_i z_i{\bf w}_i\in M$. Then we have
$$\phi([{\bf w}_i]_M)=1,\qquad 1\leq i\leq h_{{B}^{\small\bullet}},$$
which yields
$$\phi([{\bf w}_i]_M+[{\bf w}_j]_M)=0,\qquad \{i,j\}\subset\{1,\ldots,h_{{B}^{\small\bullet}}\}.$$
Define ${B}^{\small\bullet}(M)=\big\{[{\bf w}_i]_M+[{\bf w}_j]_M:\ \{i,j\}\subset\{1,\ldots,h_{{B}^{\small\bullet}}\}\big\}$. Since ${\rm dim}(M)\leq9$, we have
$${\rm card}\{{B}^{\small\bullet}(M)\}\leq2^8-1=255.\eqno(6.22)$$

For arbitrary class $\mathcal{A}\in{B}^{\small\bullet}(M)$, define
$$r_{\mathcal{A}}={\rm card}\big\{\{[{\bf w}_i]_M,[{\bf w}_j]_M\}:\ [{\bf w}_i]_M+[{\bf w}_j]_M=\mathcal{A},\ \{i,j\}\subset\{1,\ldots,h_{{B}^{\small\bullet}}\}\big\}.$$
Clearly, we have
$$\sum_{\mathcal{A}\in{B}^{\small\bullet}(M)}r_{\mathcal{A}}=\binom{h_{{B}^{\small\bullet}}}{2}.\eqno(6.23)$$
For the class $\mathcal{A}\in{B}^{\small\bullet}(M)$ and arbitrary two elements $\{[{\bf w}_{i_1}]_M,[{\bf w}_{i_2}]_M\}$, $\{[{\bf w}_{i_3}]_M,[{\bf w}_{i_4}]_M\}$ such that
$$[{\bf w}_{i_1}]_M+[{\bf w}_{i_2}]_M=[{\bf w}_{i_3}]_M+[{\bf w}_{i_4}]_M=\mathcal{A},$$
clearly we have
$$[{\bf w}_{i_1}]_M+[{\bf w}_{i_2}]_M+[{\bf w}_{i_3}]_M+[{\bf w}_{i_4}]_M={\bf o}.$$
On the other hand, if there exist four different classes $[{\bf w}_{i_1}]_M,[{\bf w}_{i_2}]_M,[{\bf w}_{i_3}]_M$ and $[{\bf w}_{i_4}]_M$ such that
$$[{\bf w}_{i_1}]_M+[{\bf w}_{i_2}]_M+[{\bf w}_{i_3}]_M+[{\bf w}_{i_4}]_M={\bf o},$$
then
$$[{\bf w}_{i_1}]_M+[{\bf w}_{i_2}]_M=[{\bf w}_{i_3}]_M+[{\bf w}_{i_4}]_M,$$
$$[{\bf w}_{i_1}]_M+[{\bf w}_{i_3}]_M=[{\bf w}_{i_2}]_M+[{\bf w}_{i_4}]_M$$
and
$$[{\bf w}_{i_1}]_M+[{\bf w}_{i_4}]_M=[{\bf w}_{i_2}]_M+[{\bf w}_{i_3}]_M$$
are three different classes. Therefore, we have
\begin{eqnarray*}
\sum_{\mathcal{A}\in{B}^{\small\bullet}(M)}\binom{r_{\mathcal{A}}}{2}=3\cdot{\rm card}\big\{\{[{\bf w}_{i_1}]_M,\ldots,[{\bf w}_{i_4}]_M\}:\hspace{-0.30cm} &[ \hspace{-0.42cm}&{\bf w}_{i_1}]_M+\ldots+[{\bf w}_{i_4}]_M={\bf o},\\
\hspace{-0.42cm} &\{ \hspace{-0.35cm}&i_1,\ldots,i_4\}\subset\{1,\ldots,h_{\mathcal{B}^{\small\bullet}}\}\big\}.
\end{eqnarray*}
Thus, by Lemma 6.6, we have
$$\sum_{\mathcal{A}\in{B}^{\small\bullet}(M)}\binom{r_{\mathcal{A}}}{2}=3\cdot n_L({\bf k}^{\small\bullet}).\eqno(6.24)$$
Since $z\leq1+\binom{z}{2}$ holds for all positive integer $z$, combining with (6.22), (6.23) and (6.24), we have
$$\binom{h_{{B}^{\small\bullet}}}{2}\leq255+3\cdot n_L({\bf k}^{\small\bullet}),$$
Lemma 6.11 is proved.
\end{proof}

\medskip
For a nonnegative integer $h$, define
$$d(h)=\max\big\{0,h-18,\mbox{$\frac{1}{3}\big(\binom{h}{2}-255\big)$}\big\}.$$
By Lemma 6.8 and Lemma 6.11, if $\mu({B}^{\small\bullet})=2$, then we have
$$d(h_{{B}^{\small\bullet}})\leq n_L({\bf k}^{\small\bullet}).\eqno(6.25)$$

For a nonnegative integer $h$ and a real number $\mu$, define 
$$F_h(\mu)=\frac{539}{50}-h+\frac{1137}{10000}\Big(\mu-\frac{8}{3}\Big)\binom{h}{2}-23h\cdot P\Big(1-\frac{\mu}{4}\Big).$$ 
Define
$$G_h(\mu)\ {=}F_h(\mu)+\left\{
\begin{aligned}
&5+\mbox{$\frac{3}{5}$}d(h),\quad \hspace{-0.8cm}& {\rm if}&\ \mu=2,\\
&-\mbox{$\frac{7137}{2500}$},\quad \hspace{-0.8cm}& {\rm if}&\ \mu=4\ {\rm and}\ h=6,\\
&0,\quad \hspace{-0.8cm}& \text{\hphantom{{\rm otherwise}}\llap{\rlap{{\rm otherwise.}}\hphantom{if}}}&.
\end{aligned}
\right .$$
By routine analysis, one can verify that
$$G_6(4)>0,\qquad G_h(2)>0\eqno(6.26)$$
and when $0\leq h\leq18$ and $2\leq\mu\leq3$, or $0\leq h\leq10$ and $3\leq\mu\leq4$, we have
$$G_h(\mu)>0.\eqno(6.27)$$

\medskip
\noindent
{\bf Theorem 1.4.} {\it If $L$ does not contain $D_5$, then
$$s(L)\leq166.$$}
\begin{proof}
It is clear that
$${\rm card}\{\mathcal{B}\in(L/2L)\setminus\{{\bf o}\}:\ \mu(\mathcal{B})=2\}=s(L).\eqno(6.28)$$
Therefore, by (6.25), we have
$$\sum_{\mu(\mathcal{B})=2}d(h_{\mathcal{B}})\leq\sum_{\{\pm{\bf k}\}\subset{\rm Min}(L)}n_L({\bf k}).$$
Since $D_4$ has exactly twelve pairs of shortest vectors, by the definition of $n_L$ and $n_L({\bf k})$, we have
$$\sum_{\{\pm{\bf k}\}\subset{\rm Min}(L)}n_L({\bf k})=12n_L.$$
Thus, we have
$$\sum_{\mu(\mathcal{B})=2}d(h_{\mathcal{B}})\leq12n_L.\eqno(6.29)$$
By Lemma 6.9, we have
$${\rm card}\{\mathcal{B}\in(L/2L)\setminus\{{\bf o}\}:\ \mu(\mathcal{B})=4,\ h_{\mathcal{B}}=6\}=3n_L.\eqno(6.30)$$

For a class $\mathcal{B}\in(L/2L)\setminus\{{\bf o}\}$, if $h_{\mathcal{B}}=0$, then by the definition of $G_h(\mu)$, we have
$$G_{h_{\mathcal{B}}}\big(\mu(\mathcal{B})\big)>0.$$
If $h_{\mathcal{B}}>0$, then by Lemma 6.1, Lemma 6.8, Lemma 6.9, (6.26) and (6.27), we have
$$G_{h_{\mathcal{B}}}\big(\mu(\mathcal{B})\big)>0.$$
Therefore, we have
$$\sum_{\mathcal{B}\in(L/2L)\setminus\{{\bf o}\}}G_{h_{\mathcal{B}}}\big(\mu(\mathcal{B})\big)>0.\eqno(6.31)$$

On the other hand, by (6.1), Lemma 6.3, (6.28), (6.29), (6.30), Lemma 6.10 and the definition of $G_h(\mu)$, we have
\begin{eqnarray*}
\scalebox{0.85}{$\displaystyle \sum_{\mathcal{B}\in(L/2L)\setminus\{{\bf o}\}}G_{h_{\mathcal{B}}}\big(\mu(\mathcal{B})\big)$}&\hspace{-0.25cm}\scalebox{0.85}{$\displaystyle =$}&\hspace{-0.25cm}
\scalebox{0.85}{$\displaystyle\frac{539}{50}\cdot(2^{10}-1)-\sum_{\mathcal{B}\in(L/2L)\setminus\{{\bf o}\}}h_\mathcal{B}+\frac{1137}{10000}\sum_{\mathcal{B}\in(L/2L)\setminus\{{\bf o}\}}\Big(\mu(\mathcal{B})-\frac{8}{3}\Big)\binom{h_\mathcal{B}}{2}$}\\
&\hspace{-0.25cm}\scalebox{0.85}{$\displaystyle -$}&\hspace{-0.25cm}
\scalebox{0.85}{$\displaystyle23\cdot\sum_{\mathcal{B}\in(L/2L)\setminus\{{\bf o}\}}h_\mathcal{B}\cdot P\Big(1-\frac{\mu(\mathcal{B})}{4}\Big)+5s(L)+\frac{3}{5}\sum_{\mu(\mathcal{B})=2}d(h_{\mathcal{B}})-\sum_{\mu(\mathcal{B})=4,h_{\mathcal{B}}=6}\frac{7137}{2500}$}\\
&\hspace{-0.25cm}\scalebox{0.85}{$\displaystyle \leq$}&\hspace{-0.25cm}
\scalebox{0.85}{$\displaystyle\mbox{$\frac{539}{50}$}\cdot(2^{10}-1)-\binom{s(L)}{2}+\mbox{$\frac{1137}{10000}$}\cdot12n_L+\mbox{$\frac{23}{2}$}s(L)+5s(L)+\mbox{$\frac{3}{5}$}\cdot12n_L-\mbox{$\frac{7137}{2500}$}\cdot3n_L$}\\
&\hspace{-0.25cm}\scalebox{0.85}{$\displaystyle =$}&\hspace{-0.25cm}
\scalebox{0.85}{$\displaystyle\frac{539}{50}\cdot1023+\frac{33}{2}s(L)-\binom{s(L)}{2}.$}
\end{eqnarray*}
Combining with (6.31), we have
$$\binom{s(L)}{2}<\frac{539}{50}\cdot1023+\frac{33}{2}s(L).$$
By routine computation, this yields
$$s(L)\leq166,$$
Theorem 1.4 is proved.
\end{proof}

\bigskip
Combining Theorems 1.1-1.4 and (2.2), we have the following theorem.

\medskip
\noindent
{\bf Theorem 1.} {\it For the ten-dimensional unit ball $B^{10}$, we have
$$\kappa^*(B^{10})=336,$$
and it can be attained if and only if the corresponding lattice is equivalent to the laminated lattice $\sqrt2\Lambda_{10}$.}

\vfill\eject
\centerline{\Large\bf Funding}

\medskip
This work is supported by the National Natural Science Foundation of China (NSFC122- 26006, NSFC11921001) and the Natural Key Research and Development Program of China (2018YFA0704701).

\bigskip
\centerline{\Large\bf Acknowledgements}

\medskip
We have not applied AI in this work. However, we believe that the current result can be extended by AI to higher dimensions.

\end{document}